\documentclass[]{amsart}

\usepackage{amsmath}
\usepackage{amsthm}
\usepackage{amsfonts}
\usepackage{amssymb}
\usepackage[shortlabels]{enumitem}
\usepackage{todonotes}
\usepackage{float}
\usepackage{mathtools}
\usepackage{csquotes}
\usepackage{changes}
\usepackage{comment}
\usepackage{tikz-cd}
\tikzcdset{every label/.append style = {font = \normalsize}}

\usepackage[style=numeric,sorting=nyt,backend=bibtex8, maxbibnames=99]{biblatex}
\usepackage{hyperref}
\hypersetup{colorlinks=true, citecolor=blue,urlcolor=black, linkcolor=blue}
\usepackage{graphicx}

\makeatletter
\newcommand{\mtree@glyph}[1]{%
  \tikz[baseline={(0,-0.25em*#1)}, x=#1em, y=#1em, line width=#1*0.4pt, line cap=round]{%
    \draw (0,0) -- (0.62,0);
    \draw (0.54,0.255) .. controls (0.78,0.27) and (0.80,0.03) .. (0.62,0);
    \draw (0.62,0) .. controls (0.82,-0.03) and (0.80,-0.27) .. (0.54,-0.255);
  }}
\newcommand{\mtree}{\mathrel{\mathchoice{\mtree@glyph{1}}{\mtree@glyph{1}}{\mtree@glyph{0.7}}{\mtree@glyph{0.5}}}}
\newcommand{\mfig@glyph}[1]{%
  \tikz[baseline={(0,-0.25em*#1)}, x=#1em, y=#1em, line width=#1*0.4pt, line cap=round]{%
    \draw (0,0) -- (0.62,0);
    \draw (0.62,0.255) -- (0.62,-0.255);
  }}
\newcommand{\mfig}{\mathrel{\mathchoice{\mfig@glyph{1}}{\mfig@glyph{1}}{\mfig@glyph{0.7}}{\mfig@glyph{0.5}}}}
\newcommand{\mtreeeq@glyph}[1]{%
  \tikz[baseline={(0,-0.25em*#1)}, x=#1em, y=#1em, line width=#1*0.4pt, line cap=round]{%
    \draw (0,0.06) -- (0.62,0.06);
    \draw (0.54,0.315) .. controls (0.78,0.33) and (0.80,0.09) .. (0.62,0.06);
    \draw (0.62,0.06) .. controls (0.82,0.03) and (0.80,-0.21) .. (0.54,-0.195);
    \draw (0,-0.29) -- (0.76,-0.29);
  }}
\newcommand{\mtreeeq}{\mathrel{\mathchoice{\mtreeeq@glyph{1}}{\mtreeeq@glyph{1}}{\mtreeeq@glyph{0.7}}{\mtreeeq@glyph{0.5}}}}
\makeatother

\newcommand{\upupharpoonright}{%
  \upharpoonright
  \mathrel{\mkern-4.5mu}%
  \upharpoonright
}

\DeclareMathOperator*{\argmin}{arg\,min}
\DeclareMathOperator{\ssup}{ssup}

\makeatletter
\newcommand{\oast}{\mathbin{\mathpalette\make@circled\ast}}
\newcommand{\make@circled}[2]{%
  \ooalign{$\m@th#1\smallbigcirc{#1}$\cr\hidewidth$\m@th#1#2$\hidewidth\cr}%
}
\newcommand{\smallbigcirc}[1]{%
  \vcenter{\hbox{\scalebox{0.77778}{$\m@th#1\bigcirc$}}}%
}
\makeatother

\newtheorem{theorem}{Theorem}[section]
\newtheorem*{maintheorem}{Main Theorem}
\newtheorem*{theorem*}{Theorem}
\newtheorem{proposition}[theorem]{Proposition}
\newtheorem{corollary}[theorem]{Corollary}
\newtheorem{lemma}[theorem]{Lemma}
\newtheorem{claim}{Claim}[theorem]
\newtheorem*{claim*}{Claim}
\newtheorem*{subclaim*}{Subclaim}
\theoremstyle{definition}

\newtheorem*{question*}{Question}
\newtheorem{definition}[theorem]{Definition}

\theoremstyle{remark}
\newtheorem{remark}[theorem]{Remark}

\begin{document}

\title{Minimal and definable failure of CH}

\author{Lorenzo Notaro}
\address{University of Vienna, Institute of Mathematics, Kurt G\"{o}del Research Center, Kolingasse 14-16, 1090 Vienna, Austria}
\curraddr{}
\email{lorenzo.notaro@univie.ac.at}

\begin{abstract}
We prove that, under $\mathsf{V=L}$, there is a ccc forcing whose generic extension is a minimal model of $\neg\mathsf{CH}$ in which the constructibility real degrees are well-ordered and there is a $\Pi^1_2$ transversal for the equiconstructibility relation on the reals. In particular, there is a $\Delta^1_3$ well-ordering of the reals. This answers a question of Abraham. 
\end{abstract}

\thanks{This research was funded in whole or in part by the Austrian Science Fund (FWF) \href{https://www.fwf.ac.at/en/research-radar/10.55776/ESP1829225}{10.55776/ESP1829225}. For open access purposes, the author has applied a CC BY public copyright license to any author accepted manuscript version arising from this submission.}

\maketitle

\section{Introduction}

Let $\mathsf{V} \subseteq \mathsf{W}$ be two transitive models of $\mathsf{ZFC}$. We say that $\mathsf{W}$ is a \emph{minimal model of $\neg\mathsf{CH}$ over $\mathsf{V}$} if $\mathsf{W}$ satisfies $\neg \mathsf{CH}$ and every transitive model $M$ of $\mathsf{ZFC}$ with $\mathsf{V} \subseteq M \subsetneq \mathsf{W}$ satisfies $\mathsf{CH}$. If $\mathsf{V}$ is not specified, it is understood that $\mathsf{V = L}$. 

The first minimal model of $\neg\mathsf{CH}$ was constructed by Groszek \cite{MR2940963, MR949754}. Groszek's forcing is a countable support iteration of length $\omega_2$ whose iterands are forced to be either Sacks forcing $\mathbb{S}$ or the product $\mathbb{S} \times \mathbb{S}$, where the choice at each stage depends on the generic sequence added so far. In the resulting generic extension over $\mathsf{L}$, the  constructibility real degrees are well-ordered, except that each stage at which $\mathbb{S} \times \mathbb{S}$ is used contributes a pair of incomparable degrees.

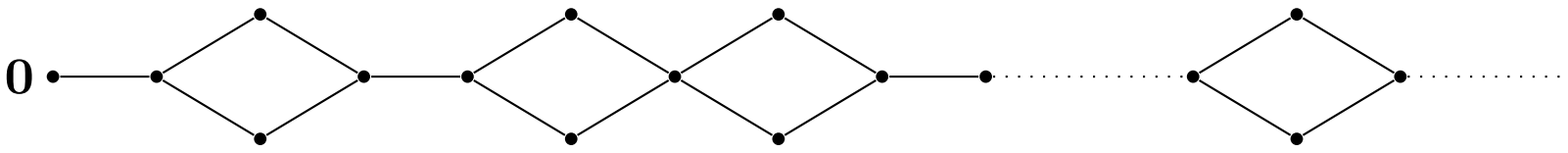
\begin{figure}[ht]
\centering
\begin{tikzpicture}[x=7mm, y=7mm, thin,
    pt/.style={circle, fill, inner sep=0pt, minimum size=2.4pt}]
  \foreach \i/\x in {0/0, 1/1, 2/3, 3/4, 4/6, 5/8, 6/9, 7/11, 8/13}
    \node[pt] (c\i) at (\x,0) {};
  \foreach \l/\r/\x in {1/2/2, 3/4/5, 4/5/7, 7/8/12} {
    \node[pt] (u\x) at (\x, .6) {};
    \node[pt] (d\x) at (\x,-.6) {};
    \draw (c\l) -- (u\x) -- (c\r) -- (d\x) -- (c\l);
  }
  \draw (c0) -- (c1) (c2) -- (c3) (c5) -- (c6);
  \draw[dotted] (c6) -- (c7) (c8) -- ++(1.6,0);
  \node[left, inner sep=2pt] at (c0.west) {$\mathbf{0}$};
\end{tikzpicture}
\caption{Constructibility real degrees in Groszek's model.}
\label{fig:groszek}
\end{figure}

The choice between $\mathbb{S}$ and $\mathbb{S} \times \mathbb{S}$ at each stage is made so that the structure of the constructibility real degrees in the generic extension naturally codes the generic sequence of reals added by the iteration. Now, let $G$ be $\mathsf{L}$-generic for Groszek's forcing. Then, in $\mathsf{L}[G]$ the continuum is $\aleph_2$ and if $M \subseteq \mathsf{L}[G]$ is an inner model of $\mathsf{ZFC}$, there are two cases: either some real of $\mathsf{L}[G]$ does not belong to $M$, in which case, by the structure of the degrees, all reals of $M$ belong to an initial stage $\mathsf{L}[G_\beta]$ of the iteration, with $\beta < \omega_2$, and hence $M$ satisfies $\mathsf{CH}$; or $M$ contains every real of $\mathsf{L}[G]$, in which case it can decode $G$ from the structure of the constructibility real degrees, and hence $M = \mathsf{L}[G]$.

Later, Abraham proposed a different construction in \cite{MR722767} that yields a minimal model of $\neg\mathsf{CH}$ in which the constructibility real degrees are well-ordered with order-type $\omega_2$, a property that does not hold in Groszek's model, precisely because the constructibility real degrees in the latter model are rich enough to encode the generic sequence. Abraham's main idea was to iterate Jensen's forcing. Since Jensen's forcing also plays a crucial role in our main result, let us briefly recall what it is.

Jensen's forcing $\mathbb{J}$ was introduced in \cite{MR306002} to answer the following question: is it consistent that there exists a non-constructible $\Delta_3^1$ real of minimal degree of constructibility? This complexity is optimal, since, by Shoenfield absoluteness, every $\Sigma^1_2$ or $\Pi^1_2$ real is constructible. Jensen answered this question in the affirmative by constructing, under $\mathsf{V=L}$, the forcing $\mathbb{J}$, whose generic real has the above properties. The forcing $\mathbb{J}$ is defined as the union of a chain of length $\omega_1$ of carefully chosen countable subposets of $\mathbb{S}$, and its construction has to accomplish three tasks:
\begin{itemize}
\item to guess and seal potential uncountable antichains via $\diamondsuit$, so that $\mathbb{J}$ is ccc;
\item to include enough fusions to guarantee that the $\mathbb{J}$-generic real has minimal degree;
\item to make $\mathbb{J}$ sufficiently rigid to ensure the definability of the $\mathbb{J}$-generic real.
\end{itemize}
More precisely, $\mathbb{J}$ is an uncountable ccc subposet of $\mathbb{S}$ whose generic real $r$ satisfies the following properties: the singleton $\{r\}$ is $\Pi_2^1$ in $\mathsf{L}[r]$, and hence $r$ is $\Delta_3^1$; $r$ has minimal degree of constructibility; and $r$ is the unique $\mathbb{J}$-generic real over $\mathsf{L}$ in $\mathsf{L}[r]$.  

Let us go back to Abraham's iteration. It is a countable support iteration, defined under $\mathsf{V=L}$, whose iterands behave like Jensen's poset. More precisely, if we let $\langle \mathbb{P}_\alpha, \dot{\mathbb{Q}}_\alpha : \alpha < \omega_2\rangle$ be Abraham's iteration and $\langle r_\alpha : \alpha < \omega_2\rangle$ the $\mathsf{L}$-generic sequence of reals added by $\mathbb{P}_{\omega_2}$, then, for each $\alpha$, $r_\alpha$ is the unique $\mathbb{Q}_\alpha$-generic real over $\mathsf{L}[\langle r_\beta : \beta < \alpha\rangle]$ in $\mathsf{L}[\langle r_\beta : \beta \leq \alpha\rangle]$ and, overall, the constructibility real degrees of the generic extension are well-ordered with order-type $\omega_2$. These two properties imply that $\mathsf{L}[G]$ is a minimal model of $\neg\mathsf{CH}$: an inner model of $\mathsf{L}[G]$ satisfying $\neg\mathsf{CH}$ contains $\aleph_2$ many reals, hence, as the degrees are well-ordered with order-type $\omega_2$, every real of $\mathsf{L}[G]$; by the uniqueness of the generic reals, it can then correctly compute the generic sequence $\langle r_\alpha : \alpha < \omega_2\rangle$.

Two aspects of Abraham's construction motivate the present work. First, while Jensen's real is a $\Pi^1_2$ singleton, it is not clear whether Abraham's model has a $\Pi^1_2$ transversal for the equiconstructibility relation $\equiv_c$ on the reals, i.e., a $\Pi^1_2$ set of reals containing, for every real $a$, exactly one $b$ with $\mathsf{L}[a] = \mathsf{L}[b]$. This is the natural analogue of Jensen's property in models with many constructibility degrees: if $r$ is $\mathbb{J}$-generic over $\mathsf{L}$, then $\{0, r\}$ is such a transversal in $\mathsf{L}[r]$. This led Abraham to ask the following question in \cite{MR722767}:
\begin{question*}[Abraham]
Is it consistent that the constructibility real degrees are well-ordered with order-type $\omega_2$ and there exists a $\Pi_2^1$ transversal for the equiconstructibility relation $\equiv_c$ on the reals?
\end{question*}
Second, as noted by Groszek in \cite{MR949754}, the construction of Abraham's iteration employs many condensation arguments under $\mathsf{V=L}$, and it is not clear whether the construction can be carried out assuming only some of the known combinatorial principles that hold under $\mathsf{V=L}$ (e.g., $\diamondsuit$, $\square$, or morasses). In contrast, Jensen's forcing can be constructed assuming only $\diamondsuit$, even though in general we may lose the projective definability of its generic real.

In this work we introduce a new way of forcing a minimal model of $\neg\mathsf{CH}$ that addresses both points above and, in particular, answers Abraham's question in the positive. Here, for reals $x,y$ in a generic extension of $\mathsf{V}$, we write $x \le_{\mathsf{V}} y$ if $x \in \mathsf{V}[y]$, and $x \equiv_{\mathsf{V}} y$ if $x \le_{\mathsf{V}} y$ and $y \le_{\mathsf{V}} x$. The real $\mathsf{V}$-degrees are the $\equiv_{\mathsf{V}}$-classes, ordered by $\le_{\mathsf{V}}$. If $\mathsf{V=L}$, these are the constructibility real degrees  and $ \le_\mathsf{V}, \equiv_{\mathsf{V}}$ are just $\le_c$ and $\equiv_c$.

\begin{maintheorem}
Assume $\diamondsuit$ and that there is a simplified $(\omega_1,1)$-morass. Then there is a ccc forcing $\mathbb{P}$ and a set $A \subseteq \omega_1$ such that, for every $\mathsf{V}$-generic filter $G \subseteq \mathbb{P}$, the following hold:
\begin{enumerate}[label={\upshape (\arabic*)}]
\item $\mathsf{V}[G]$ is a minimal model of $\neg \mathsf{CH}$ over $\mathsf{V}$,
\item in $\mathsf{V}[G]$, the real $\mathsf{V}$-degrees are well-ordered with order-type $\omega_2$,
\item in $\mathsf{V}[G]$, there is a transversal for the relation $\equiv_\mathsf{V}$ on the reals that is $\Pi_1$-definable over $\langle H(\aleph_1), \in, A\rangle$.
\end{enumerate}
Moreover, if $\mathsf{V=L}$, then $A$ can be taken to be empty. In particular, in $\mathsf{L}[G]$, there is a $\Pi_2^1$ transversal for the equiconstructibility relation on the reals.
\end{maintheorem}

Let us note that the well-ordering of the constructibility real degrees together with the existence of a $\Pi_2^1$ transversal $\mathbf{T}$ for $\equiv_c$ on the reals quickly implies the existence of a $\Delta_3^1$ well-ordering of the reals. Indeed, we can define the following binary relation $\prec$ on $\mathbb{R}$: for every $x,y \in \mathbb{R}$, let
\[
x \prec y \Leftrightarrow \exists s,t \in \mathbf{T} \ \big(x \equiv_c s \text{ and } y \equiv_c t \text{ and } (s <_c t \text{ or } (s \equiv_c t \text{ and } x <_{\mathsf{L}[s]} y))\big),
\]
where $<_{\mathsf{L}[s]}$ is the canonical well-ordering of $\mathsf{L}[s]$. Then, $\prec$ is a well-ordering of the reals and it is $\Delta_3^1$. The consistency of a $\Delta^1_3$ well-ordering of the reals with $\neg\mathsf{CH}$ has been studied in a long line of work going back to Harrington \cite{MR465866} (see, e.g., \cite{MR2601019}). In these models, the well-ordering is usually explicitly coded by the forcing, whereas in our model it follows directly from the well-ordering of the constructibility degrees and the existence of a $\Pi^1_2$ transversal.

As in Abraham's approach, our construction builds on Jensen's forcing. But while Abraham is concerned with iterating Jensen's forcing, we are concerned with a specular question: can we find a Jensen-like subposet of $\mathbb{S}_{\omega_2}$, i.e., of the countable support iteration of $\omega_2$-many Sacks forcings? 
\[
\frac{\mathbb{J}}{\mathbb{S}} \;=\; \frac{?}{\mathbb{S}_{\omega_2}}
\]
We find it using a simplified $(\omega_1, 1)$-morass: just as $\mathbb{J}$ is the union of a chain of length $\omega_1$ of carefully chosen countable subposets of $\mathbb{S}$, our forcing is the direct limit, along the morass maps, of carefully chosen countable subposets of $\mathbb{S}_{\omega_1}$. 

Let us briefly hint at the ``Moreover'' part of our main result. Besides the uniqueness of the generic real, the definability of Jensen's real relies on the fact that the canonical $\diamondsuit$-sequence of $\mathsf{L}$ (employed in the construction of Jensen's poset) is $\Delta_1$-definable over $\mathsf{L}_{\omega_1}$. Similarly, under $\mathsf{V = L}$, the set $A$ of our theorem can be taken to be empty by working with a simplified $(\omega_1, 1)$-morass $\mathfrak{M}$ whose countable levels are $\Delta_1$-definable over $\mathsf{L}_{\omega_1}$. The existence of such a simplified gap-1 morass under $\mathsf{V=L}$ does not follow directly from the constructions available in the literature, so we have to modify Donder's construction of a simplified $(\omega_1,1)$-morass from Jensen's non-simplified one so as to ensure this definability property (Theorem~\ref{thm:definablemorass}).

\subsection*{Related work} Iterations of Jensen's forcing along trees of height $\omega$ were studied in~\cite{MR3960895, kanovei2025} in order to separate choice and comprehension principles in set theory and second-order arithmetic; products of Jensen's forcing have been used for similar purposes~\cite{MR2099601, MR3691702}. A Jensen-like subposet of a forcing notion other than Sacks forcing was constructed by Abraham~\cite{MR772071}. In all these constructions at most $\aleph_1$ many generic reals are added, whereas we need to add $\aleph_2$ many; this is where the morass enters.

 Forcing notions constructed along simplified morasses were studied by Irrgang~\cite{MR2457452, MR2895388}, who develops a morass analogue of finite support iterations; our construction is of a different nature.

\subsection*{Organization of the paper} In Section~\ref{sec:prel}, we fix some notation and recall the notion of $M$-complete embedding. In Section~\ref{sec:morass}, we recall simplified $(\omega_1,1)$-morasses. We state their basic properties, and discuss their definability.

Section~\ref{sec:geometric} recalls the geometric presentation of the countable support iteration of Sacks forcing. We fix notation, prove some basic properties and briefly discuss the hereditarily countable codes.

In Section~\ref{sec:construction}, we define our Jensen-like subposet of $\mathbb{S}_{\omega_2}$ and then, in Section~\ref{sec:main}, we prove that this forcing satisfies the desired properties, thereby proving our main theorem. 

Appendix~\ref{app:morass} contains the proof of Theorem~\ref{thm:definablemorass}, stated in Section~\ref{sec:morass}, which asserts that under $\mathsf{V=L}$ there is a simplified $(\omega_1,1)$-morass whose countable part is $\Delta_1$-definable over $\mathsf{L}_{\omega_1}$. Finally, Appendix~\ref{app:Q} contains the fusion argument needed to prove Proposition~\ref{prop:Q} in Section~\ref{sec:construction}.

\subsection*{Use of AI} During the preparation of this paper, the author used Claude Opus for language checking and typesetting, and to produce a first draft of the proof of Proposition~\ref{prop:Q}, which the author subsequently rewrote in its entirety. The author takes full responsibility for the content of the paper.

\section{Preliminaries}\label{sec:prel}

Our notation is mostly standard (see, e.g., \cite{MR1940513, MR756630}). Following set-theoretic practice, we identify $\mathcal{P}(\omega)$ with the Cantor space, here denoted by $\mathfrak{C}$, and refer to their members as ``reals".  $\mathsf{ZFC}^-$ denotes $\mathsf{ZFC}$ without the Power Set axiom. For a set $A$, $<_{\mathsf{L}[A]}$ denotes the canonical well-ordering of $\mathsf{L}[A]$. For a set $X$ of ordinals, we denote $\sup\{\alpha+1 : \alpha \in X\}$ by $\ssup(X)$. For a set $I$, we equip $\mathfrak{C}^I$ with the product topology, and we identify each $x \in \mathfrak{C}^I$ with the function $I \times \omega \to 2$, $(\xi, n) \mapsto x(\xi)(n)$. For sets $J \subseteq I$, we let $\pi_J \colon \mathfrak{C}^I \to \mathfrak{C}^J$ be the projection $x \mapsto x \upharpoonright J$; the domain of $\pi_J$ will always be clear from the context.

\subsection{$M$-complete embeddings}\label{subsec:Mcomplete}

Let $M$ be a transitive set. Following \cite{MR3118397}, a map $i \colon \mathbb{P} \to \mathbb{Q}$ between forcing notions is an \emph{$M$-complete embedding} if it preserves $\le$ and $\perp$, and $i[D]$ is predense in $\mathbb{Q}$ for every predense $D \subseteq \mathbb{P}$ with $D \in M$. If $\mathbb{P} \subseteq \mathbb{Q}$ and the inclusion map is $M$-complete, then $\mathbb{P}$ is an \emph{$M$-complete subforcing} of $\mathbb{Q}$.

Recall that a map $i \colon \mathbb{P} \to \mathbb{Q}$ induces a map from $\mathbb{P}$-names to $\mathbb{Q}$-names, also denoted by $i$:
\[
i(\dot{x}) = \big\{(i(\dot{y}), i(p)) : (\dot{y}, p) \in \dot{x}\big\}.
\]
The following lemma is routine (cf.~\cite[Ch.~VII, Lemma~7.13]{MR756630}); its hypotheses are not optimal, but they suffice for our purposes.

\begin{lemma}\label{lemma:Mcomplete}
Let $M$ be a transitive model of $\mathsf{ZFC}^-$, let $\mathbb{P}$ be a forcing notion that belongs to $M$, and let $i \colon \mathbb{P} \to \mathbb{Q}$ be an $M$-complete embedding. Then, for every $\Delta_0$ formula $\varphi$, every $p \in \mathbb{P}$ and all $\mathbb{P}$-names $\dot{x}_1, \dots, \dot{x}_n \in M$,
\[
p \Vdash_{\mathbb{P}} \varphi(\dot{x}_1, \dots, \dot{x}_n) \iff i(p) \Vdash_{\mathbb{Q}} \varphi(i(\dot{x}_1), \dots, i(\dot{x}_n)).
\]
\end{lemma}

\section{Simplified morasses}\label{sec:morass}

In this section we focus on simplified $(\omega_1, 1)$-morasses, but all the definitions and results of this section quickly generalize to all uncountable regular cardinals.  A simplified $(\omega_1, 1)$-morass is a structure 
\[
\mathfrak{M} = (\langle \theta_\alpha : \alpha \le \omega_1\rangle, \langle \mathcal{F}_{\alpha, \beta} : \alpha < \beta \le \omega_1\rangle)
\]
 satisfying the following properties:
\begin{enumerate}[start=0, label=(P\arabic*)]
\item \begin{enumerate}
\item $\theta_0 = 1$, $\theta_{\omega_1} = \omega_2$, and $\theta_\alpha < \omega_1$ for every $\alpha < \omega_1$,
\item $\mathcal{F}_{\alpha, \beta}$ is a set of order-preserving functions $f: \theta_\alpha \rightarrow \theta_\beta$.
\end{enumerate}
\item $|\mathcal{F}_{\alpha, \beta}| < \omega_1$ for all $\alpha < \beta < \omega_1$.
\item If $\alpha < \beta < \gamma$, then $\mathcal{F}_{\alpha, \gamma} = \{f \circ g : f \in \mathcal{F}_{\beta, \gamma} \text{ and } g \in \mathcal{F}_{\alpha, 	\beta}\}$.
\item If $\alpha < \omega_1$, then $\mathcal{F}_{\alpha, \alpha+1} = \{\mathrm{id} \upharpoonright \theta_\alpha, h_\alpha\}$, where $h_\alpha$ is such that $h_\alpha \upharpoonright \tau_\alpha = \mathrm{id} \upharpoonright \tau_\alpha$ and $h_\alpha(\tau_\alpha) \ge \theta_\alpha$ for some $\tau_\alpha < \theta_\alpha$.
\item If $\alpha \le \omega_1$ is a limit ordinal, $\beta_0, \beta_1 < \alpha$, and $f_0 \in \mathcal{F}_{\beta_0, \alpha}$, $f_1 \in \mathcal{F}_{\beta_1, \alpha}$, then there are $\gamma < \alpha$ with $\beta_0, \beta_1 < \gamma$, $g \in \mathcal{F}_{\gamma, \alpha}$ and $f'_0 \in \mathcal{F}_{\beta_0, \gamma}$, $f'_1 \in \mathcal{F}_{\beta_1, \gamma}$ such that $f_0 = g \circ f'_0$ and $f_1 = g \circ f'_1$. 
\item For all $\alpha > 0$, $\theta_\alpha = \bigcup_{\beta < \alpha} \bigcup_{f \in \mathcal{F}_{\beta, \alpha}} f[\theta_\beta]$.
\end{enumerate}

Simplified morasses were introduced by Velleman \cite{MR736620} as a simpler, more tractable version of Jensen's original morasses that retains all of their combinatorial power. Indeed, Velleman showed that the existence of his simplified morasses is equivalent to the existence of non-simplified ones.

Let us fix a simplified $(\omega_1, 1)$-morass $\mathfrak{M}$ so as to introduce some basic morass-theoretic notions and results. First, $\mathfrak{M}$ canonically defines the following tree $(T, \prec)$: let \[
T = \{(\alpha, \nu) : \alpha \le \omega_1 \text{ and } \nu < \theta_\alpha\};
\]
for $t = (\alpha, \nu) \in T$, let $\alpha(t) = \alpha$ and $\nu(t) = \nu$; finally, let
\[
t \prec s \iff \alpha(t) < \alpha(s) \text{ and } \exists f \in \mathcal{F}_{\alpha(t), \alpha(s)} \ (f(\nu(t)) = \nu(s)).
\]

The following two lemmas are standard, see, e.g., \cite[Lemma 3.2, Theorems 3.1 and 3.3]{MR736620}.

\begin{lemma}\label{lemma:basicmorass}
Given $\alpha < \beta \le \omega_1$, $\nu_0, \nu_1 \le \theta_\alpha$ and $f_0, f_1 \in \mathcal{F}_{\alpha, \beta}$, if $\ssup(f_0[\nu_0]) = \ssup(f_1[\nu_1])$, then $\nu_0 = \nu_1$ and $f_0 \upharpoonright \nu_0 = f_1 \upharpoonright \nu_1$.
\end{lemma}

In particular, if $t \prec u$ is witnessed by both $f_0, f_1 \in \mathcal{F}_{\alpha(t), \alpha(u)}$, then 
\[
\ssup(f_0[\nu(t)+1]) = \nu(u)+1 = \ssup(f_1[\nu(t)+1]),
\]
 and hence $f_0 \upharpoonright \nu(t) = f_1 \upharpoonright \nu(t)$. In other words, the map $f_0 \upharpoonright \nu(t)$ is uniquely determined: it does not depend on the choice of $f_0$, as long as $f_0(\nu(t)) = \nu(u)$. We denote this map by $\rho_{t,u}$.

\begin{lemma}\label{lemma:morasstree}
The following hold:
\begin{enumerate}[label={\upshape (\arabic*)}]
\item $(T, \prec)$ is a tree.
\item If $t_0 \prec t_1 \prec t_2$, then $\rho_{t_0, t_2} = \rho_{t_1, t_2} \circ \rho_{t_0, t_1}$.
\item Let $s \prec t$ and $\mu < \nu(s)$. If we let $s' = (\alpha(s), \mu)$ and $t' = (\alpha(t), \rho_{s,t}(\mu))$, then $s' \prec t'$ and $\rho_{s,t} \upharpoonright \mu = \rho_{s', t'}$.
\item If $t \in T$ and $\alpha(t)$ is limit, then $\nu(t) = \bigcup_{s \prec t} \mathrm{ran}(\rho_{s, t})$.
\end{enumerate}
\end{lemma}

A quick consequence of the previous lemma is that $(T, \prec)$ is a Kurepa tree and that the $\alpha$-th level of $T$ is $\{\alpha\} \times \theta_\alpha$.

The following lemma is also well known; see, e.g., \cite[Lemma 2.4]{MR890600}. We nevertheless include a proof, both because it is less routine than the previous lemmas and because we could not find a direct proof of it in the literature: the cited lemma of Velleman concerns gap-2 morasses, and our argument closely follows its proof.  Throughout, we use the useful convention $\mathcal{F}_{\alpha, \alpha} = \{\mathrm{id} \upharpoonright \theta_\alpha\}$ for every $\alpha \le \omega_1$.

\begin{lemma}\label{lemma:morassidentity}
For every $\alpha < \beta \le \omega_1$, $\nu < \theta_\alpha$ and $f \in \mathcal{F}_{\alpha, \beta}$, there is $f' \in \mathcal{F}_{\alpha, \beta}$ such that:
\begin{enumerate}[label={\upshape (\arabic*)}]
\item $f \upharpoonright \nu = f' \upharpoonright \nu$,
\item for every $\iota$ with $\nu + \iota < \theta_\alpha$, 
$f'(\nu + \iota) = \ssup(f[\nu])+\iota$.
\end{enumerate}
In particular, $\mathrm{id} \upharpoonright \theta_\alpha \in \mathcal{F}_{\alpha, \beta}$.
\end{lemma}
\begin{proof}
The proof is by induction on $\beta$. First suppose that $\beta$ is a successor ordinal. Then, by (P2), there are $g \in \mathcal{F}_{\alpha, \beta-1}$ and $h \in \mathcal{F}_{\beta-1, \beta}$ such that $f = h \circ g$. By the induction hypothesis (or trivially if $\beta = \alpha+1$), there exists $g' \in \mathcal{F}_{\alpha, \beta-1}$ witnessing (1) and (2) for $g$ and $\nu$. If either $h = \mathrm{id} \upharpoonright \theta_{\beta-1}$ or $\ssup(g[\nu]) \le \tau_{\beta-1}$, then $f' = (\mathrm{id} \upharpoonright \theta_{\beta-1}) \circ g'$ satisfies (1) and (2) for $f$ and $\nu$; otherwise, $f' = h_{\beta-1} \circ g'$ does---note that, by (P3) and (P5), $h_{\beta-1}(\tau_{\beta-1}+\iota) = \theta_{\beta-1}+\iota$ for every $\iota$ such that $\tau_{\beta-1} + \iota < \theta_{\beta-1}$.

Now suppose that $\beta$ is limit. Fix
\begin{equation}\label{eq:minimalf}
f' \in \argmin \big\{\sup(g[\theta_\alpha]) : g \in \mathcal{F}_{\alpha, \beta} \text{ and } g \upharpoonright \nu = f \upharpoonright \nu\big\}. 
\end{equation}
Clearly, $f'$ satisfies (1). We now show that it also satisfies (2). Suppose otherwise towards a contradiction. Denote $\ssup(f[\nu])$ by $\bar{\mu}$. Then, the failure of (2) is equivalent to the existence of $\eta, \iota$ with $\bar{\mu} \le \eta <  f'(\nu + \iota)$ such that $\eta \not\in f'[\theta_\alpha]$.

By (P4) and (P5), there exists $\gamma$ with $\alpha \le \gamma < \beta$, $g \in \mathcal{F}_{\alpha, \gamma}$, $h \in \mathcal{F}_{\gamma, \beta}$ such that $f' = h \circ g$ and $\eta \in \mathrm{ran}(h)$. The least such $\gamma$ must be greater than $\alpha$, by the way we chose $\eta$, and moreover, by (P4) and (P5) again, it must be successor ordinal, say $\delta + 1$.  Let $g' \in \mathcal{F}_{\alpha, \delta}$ and $h' \in \mathcal{F}_{\delta, \delta+1}$ be such that $g = h' \circ g'$. 

\begin{claim}
The following hold:
\begin{enumerate}[label={ \upshape (\alph*)}]
\item $h' = h_{\delta}$,
\item $g'(\nu+\iota) \ge \tau_{\delta}$,
\item $\tau_{\delta} \le h^{-1}(\eta) < \theta_{\delta}$,
\item $\ssup(g'[\nu]) \le \tau_{\delta}$.
\end{enumerate}
\end{claim}
\begin{proof}
If (a) were false, then, by (P3), $h' = \mathrm{id} \upharpoonright \theta_{\delta}$, and hence, since $\eta < f'(\nu+\iota)$, we would have $\eta \in \mathrm{ran}(h \circ h')$, contradicting the minimality of $\delta+1$. Exactly the same argument also implies $\tau_\delta \le h^{-1}(\eta)$. But then, if (b) were false, we would have 
\[
h^{-1}(\eta) < h^{-1}(f'(\nu+\iota)) = (h' \circ g')(\nu+ \iota) = g'(\nu+ \iota) < \tau_\delta.
\]
Hence, also (b) holds.

To show (c), we just need to prove that $h^{-1}(\eta) < \theta_\delta$. By (P2), (P3) and (P5), $\theta_{\delta+1} = \theta_\delta \cup \mathrm{ran}(h_\delta)$. Hence, $h^{-1}(\eta) \in \theta_\delta \cup \mathrm{ran}(h_\delta)$. Now, certainly, by the minimality of $\delta+1$, $h^{-1}(\eta) \not\in \mathrm{ran}(h') = \mathrm{ran}(h_\delta)$, where the equality follows from (a). Hence, $h^{-1}(\eta) \in \theta_\delta$.

(d) follows quickly from (c). Indeed, if we had $\ssup(g'[\nu]) > \tau_{\delta}$, then $g'(\mu) \ge \tau_\delta$ for some $\mu < \nu$. Since $f'(\mu) < \bar{\mu} \le \eta$, we would then conclude that
\[
h^{-1}(\eta) \ge h^{-1}(f'(\mu)) = (h' \circ g')(\mu) = (h_\delta \circ g')(\mu) \ge \theta_\delta,
\]
contradicting (c).
\end{proof}

Let $f'' = h \circ (\mathrm{id} \upharpoonright \theta_{\delta}) \circ g'$. Then $f'' \upharpoonright \nu = f \upharpoonright \nu$ by (d) and 
\[
f''[\theta_\alpha] \subseteq h[\theta_{\delta}] \subseteq h(\theta_\delta) \le f'(\nu+ \iota)
\]
 by (a) and (b). In particular, $\sup(f''[\theta_\alpha]) < \sup(f'[\theta_\alpha])$, contradicting \eqref{eq:minimalf}.

The last assertion of the lemma follows by taking $\nu = 0$.
\end{proof}

Given a simplified $(\omega_1, 1)$-morass $\mathfrak{M}$, we let its \emph{countable part} be
\[
\overline{\mathfrak{M}} = (\langle \theta_\alpha : \alpha < \omega_1\rangle, \langle \mathcal{F}_{\alpha, \beta} : \alpha < \beta < \omega_1\rangle)
\]
i.e., we let $\overline{\mathfrak{M}} $ be the structure $\mathfrak{M}$ without the top level. Clearly, $\overline{\mathfrak{M}} $ is a pair of subsets of $H(\aleph_1)$. How definable can it be over $H(\aleph_1)$? Ideally, under $\mathsf{V=L}$, there should be a simplified $(\omega_1, 1)$-morass $\mathfrak{M}$ such that $\overline{\mathfrak{M}} $ is $\Delta_1$-definable over $\mathsf{L}_{\omega_1}$. The only direct\footnote{Velleman \cite{MR736620} obtains a simplified morass from a non-simplified one only indirectly, via a forcing axiom that holds in the presence of a morass.} construction of a simplified $(\omega_1,1)$-morass under $\mathsf{V=L}$ we are aware of is due to Donder \cite{MR791060}. Unfortunately, it is not clear to us whether Donder's construction satisfies the desired definability property. However, our next result shows that his construction can be modified so as to achieve it. Since its proof is quite technical, we postpone it to Appendix~\ref{app:morass}. The reader may take this result as a black box: it is used only in the proof of Theorem~\ref{thm:final}, to show that $A$ can be taken to be empty under $\mathsf{V=L}$.

\begin{theorem}\label{thm:definablemorass}
Under $\mathsf{V = L}$, there exists a simplified $(\omega_1, 1)$-morass $\mathfrak{M}$ such that $\overline{\mathfrak{M}} $ is $\Delta_1$-definable over $\mathsf{L}_{\omega_1}$.
\end{theorem}

\section{Geometric iteration of Sacks forcing}\label{sec:geometric}

Sacks forcing, denoted by $\mathbb{S}$ was introduced by Gerald Sacks in \cite{MR276079}, and consists of nonempty perfect closed sets of $\mathfrak{C}$ (equivalently, of any uncountable perfect Polish space) ordered by inclusion. Sacks forcing is known to add a particularly tame generic real of minimal degree of constructibility. Baumgartner and Laver in \cite{MR556894} were the first to study the countable support iteration of $\omega_2$-many Sacks forcings (over a model of $\mathsf{CH}$) and the resulting generic extension, known as the \emph{Sacks model}. This model has been the subject of intensive study, mainly due to its rich combinatorial theory, well enucleated by Pawlikowski and Ciesielski's \emph{Covering Property Axiom} ($\mathsf{CPA}$) \cite{MR2176267}. 

The countable support iteration of Sacks forcing has many equivalent presentations. Here we use the \emph{geometric iteration} framework from \cite{MR2176267}, originally introduced by Kanovei in \cite{MR1777770}. See also \cite{MR2391923}. So let us introduce the relevant notions. 

Let $I$ be a countable set of ordinals, and let $\Phi_\text{prism}(I)$ be the family of all continuous injections $\varphi: \mathfrak{C}^I \rightarrow \mathfrak{C}^I$ such that
\[
\varphi(x) \upharpoonright \xi =  \varphi(y) \upharpoonright \xi \Leftrightarrow x \upharpoonright \xi = y \upharpoonright \xi \quad \text{for all } \xi \in I \text{ and } x,y \in \mathfrak{C}^I,
\]
or, equivalently, such that, for every $\xi \in I$,
\[
\varphi \upupharpoonright \xi \coloneqq \big\{(x \upharpoonright \xi, y \upharpoonright \xi) : \varphi(x) = y\big\}
\] 
is an injective function from $\mathfrak{C}^{I \cap \xi}$ to  $\mathfrak{C}^{I \cap \xi}$. In \cite{MR1777770}, these maps are called \emph{projection-keeping homeomorphisms}. Now, for every ordinal $\alpha$, let
\[
\mathbb{S}_\alpha = \big\{\pi_{I}^{-1}(\mathrm{ran}(\varphi)) : I \in [\alpha]^{\le \omega} \text{ and } \varphi \in \Phi_\text{prism}(I)\big\}
\]
ordered by inclusion.  Note that $\mathbb{S}_1$ is just Sacks forcing. Note also that, when $\alpha$ is countable,
\[
\mathbb{S}_\alpha = \{\mathrm{ran}(\varphi) : \varphi \in \Phi_\text{prism}(\alpha)\}.
\]

Every $p \in \mathbb{S}_\alpha$ has the following property, which follows directly from the definition of $\mathbb{S}_\alpha$:
\begin{equation}\tag*{$(\ast)$}
\begin{minipage}{0.9\linewidth}
For every $x \in p$ and every $\xi < \alpha$, the set $\{y(\xi) : y \in p \text{ and } x \upharpoonright \xi = y \upharpoonright \xi\}$ is an uncountable perfect set.
\end{minipage}
\end{equation}

The forcing $\mathbb{S}_\alpha$ is forcing-equivalent to the classical presentation of the countable support iteration of $\alpha$-many Sacks forcings---where by classical we mean Baumgartner and Laver's original presentation \cite{MR556894}. Let us denote the latter poset by $\mathbb{S}^{\mathrm{cs}}_\alpha$, to distinguish it from the poset $\mathbb{S}_\alpha$ defined above. We now briefly describe a natural dense embedding from $\mathbb{S}_\alpha$ to $\mathbb{S}_\alpha^{\mathrm{cs}}$. Let $\dot{c}$ be the canonical $\mathbb{S}_\alpha^{\mathrm{cs}}$-name for the generic sequence of Sacks reals. We treat $\dot{c}$ as a name for an element of $\mathfrak{C}^\alpha$. Given $p \in \mathbb{S}_\alpha$, we can associate to it the map $e(p)$ with domain $\alpha$ such that, for every $\beta < \alpha$, $e(p)(\beta)$ is the canonical $\mathbb{S}^\mathrm{cs}_\beta$-name for the fiber
\[
\{x(\beta) : x \in p \text{ and } x\upharpoonright \beta = \dot{c} \upharpoonright \beta\}
\] 
where we identify $p$ with its closure in the generic extension (see Section~\ref{sec:coding}). Then, $e(p) \in \mathbb{S}^\mathrm{cs}_\alpha$ and the map $e : \mathbb{S}_\alpha \rightarrow \mathbb{S}_\alpha^\mathrm{cs}$ is a dense embedding (see, e.g., \cite[Fact~7.1.2]{MR2176267}).

We now fix some notation for $\mathfrak{C}^\alpha$ and recall some basic properties of $\mathbb{S}_\alpha$. Let $\mathrm{Fn}(\alpha)$ be the set of all finite partial functions from $\alpha \times \omega$ to $2$. Given an $s \in \mathrm{Fn}(\alpha)$, we let
\[
N_s = \big\{x \in \mathfrak{C}^\alpha : x(\xi)(n) = s(\xi, n) \text{ for every } (\xi, n) \in \mathrm{dom}(s)\big\}.
\]
These sets form a clopen basis of $\mathfrak{C}^\alpha$, and we call them \emph{basic} clopen sets. Note that every nonempty clopen subset of $\mathfrak{C}^\alpha$ is a finite union of basic clopen subsets and it belongs to $\mathbb{S}_\alpha$.

For a closed $K \subseteq \mathfrak{C}^\alpha$, we call the $\subseteq$-least $I \subseteq \alpha$ such that $K = \pi_I^{-1}(\pi_I[K])$ the \emph{support} of $K$, and we denote it by $\mathrm{s}(K)$. It is easy to see that $\mathrm{s}(K)$ is well-defined, since $K$ is closed. Note that $\mathrm{s}(U)$ is finite for every clopen $U \subseteq \mathfrak{C}^\alpha$, and $\mathrm{s}(p)$ is countable for every $p \in \mathbb{S}_\alpha$. 

\begin{lemma}[{\cite[p.~53]{MR2176267}}]\label{lemma:basicforcing}
The following hold for every $p \in \mathbb{S}_\alpha$:
\begin{enumerate}[label={\upshape (\arabic*)}]
\item Given a clopen $U \subseteq \mathfrak{C}^\alpha$, if $p \cap U \neq \emptyset$, then $p \cap U \in \mathbb{S}_\alpha$.
\item $\pi_\beta[p] \in \mathbb{S}_\beta$ for every $\beta < \alpha$.
\item Given $q \in \mathbb{S}_\beta$ with $\beta < \alpha$, if $q \subseteq \pi_\beta[p]$, then $p \cap \pi_{\beta}^{-1}(q) \in \mathbb{S}_\alpha$.
\end{enumerate}
\end{lemma}

The next lemma was essentially proved by Kanovei in \cite{MR1777770}.

\begin{lemma}\label{lem:clopen-shadow}
Let $r \in \mathbb{S}_\alpha$, let $U \subseteq \mathfrak{C}^\alpha$ be clopen and let $\beta \le \alpha$. Then there is a clopen $W \subseteq \mathfrak{C}^\beta$ such that $\pi_\beta[r \cap U] = \pi_\beta[r] \cap W$.
\end{lemma}
\begin{proof}
We can assume without loss of generality that $\alpha$ is countable. Let $r = \mathrm{ran}(\varphi)$ for some $\varphi \in \Phi_\text{prism}(\alpha)$. By compactness, $\varphi \upupharpoonright \beta$ is a homeomorphism onto $\pi_\beta[r]$. Since $\pi_\beta \circ \varphi = (\varphi \upupharpoonright \beta) \circ \pi_\beta$, the map
\[
\pi_\beta \upharpoonright r = (\varphi \upupharpoonright \beta) \circ \pi_\beta \circ \varphi^{-1},
\]
in which $\varphi^{-1} \colon r \to \mathfrak{C}^\alpha$, is an open map from $r$ onto $\pi_\beta[r]$. Hence $K = \pi_\beta[r \cap U]$ is open in $\pi_\beta[r]$. It is also compact. So $K$ and $L = \pi_\beta[r] \setminus K$, being disjoint closed subsets of $\mathfrak{C}^\beta$, are separated by a clopen $W$---i.e., there exists a clopen $W \subseteq \mathfrak{C}^\beta$ such that  $\pi_\beta[r] \cap W = K$.
\end{proof}

Next, we associate to each order-preserving map $f \colon \alpha \to \beta$ between ordinals a map $\hat{f} \colon \mathbb{S}_\alpha \to \mathbb{S}_\beta$. Let $f_\star \colon \mathfrak{C}^\alpha \to \mathfrak{C}^{f[\alpha]}$ map each $x \in \mathfrak{C}^\alpha$ to $x \circ f^{-1}$, and, for every $p \in \mathbb{S}_\alpha$, let
\[
\hat{f}(p) \coloneqq \pi_{f[\alpha]}^{-1}(f_\star[p]) = \{x \in \mathfrak{C}^\beta : x \circ f \in p\}.
\]
Note that in general $\hat{f}$ is not a complete embedding. For instance, let $f \colon 1 \to 2$ map $0$ to $1$; if $\hat{f}$ were complete, then, for every $\mathbb{S}_2$-generic pair of reals $(x_0, x_1)$, $x_1$ would be a Sacks real over the ground model, which is false.
 
The map $\hat{f}$ commutes with intersections, and $\widehat{g \circ f} = \hat{g} \circ \hat{f}$ for every order-preserving $g \colon \beta \to \gamma$.

\begin{lemma}\label{lem:transfer}
Let $f \colon \alpha \to \beta$ be an order-preserving map, let $\nu \le \beta$, and let $\mu = f^{-1}[\nu]$.
\begin{enumerate}[label={\upshape (\alph*)}]
\item For every $Y \subseteq \mathfrak{C}^{\beta}$, $\pi_\mu[\{x \circ f : x \in Y\}] = \{y \circ (f \upharpoonright \mu) : y \in \pi_\nu[Y]\}$. 
\item For every $X \subseteq \mathfrak{C}^\alpha$, $\pi_\nu^{-1}(\pi_\nu[\hat{f}(X)]) = \hat{f}(\pi_\mu^{-1}(\pi_\mu[X]))$.
\end{enumerate}
\end{lemma}
\begin{proof}
Since $f$ is order-preserving, $\mu$ is an ordinal, $f[\mu] \subseteq \nu$ and $f[\alpha \setminus \mu] \cap \nu = \emptyset$. Then (a) is immediate, as $(x \circ f) \upharpoonright \mu = (x \upharpoonright \nu) \circ (f \upharpoonright \mu)$.

(b) If $x \upharpoonright \nu = x' \upharpoonright \nu$ and $x' \circ f \in X$, then $(x \circ f) \upharpoonright \mu = (x' \circ f) \upharpoonright \mu \in \pi_\mu[X]$. Conversely, if $(x \circ f) \upharpoonright \mu = z \upharpoonright \mu$ for some $z \in X$, let $x'$ agree with $z \circ f^{-1}$ on $f[\alpha \setminus \mu]$ and with $x$ elsewhere. Then $x' \circ f = z \in X$ and $x' \upharpoonright \nu = x \upharpoonright \nu$.
\end{proof}

\subsection{Everything is countable}\label{sec:coding}
 
In the construction below, we will abuse the notation and, when $\alpha$ is countable, treat elements of $\mathbb{S}_\alpha$, countable subsets of $\mathbb{S}_\alpha$, continuous maps $\varphi:\mathfrak{C}^\alpha \rightarrow \mathfrak{C}$, and countable $\mathbb{S}_\alpha$-names as hereditarily countable sets. For example, we will often write $p \in M$ where $p \in \mathbb{S}_\alpha$ for some ordinal $\alpha < \omega_1$ and $M$ is a countable transitive set with $\alpha \in M$.  What we are doing is conflating these sets with their hereditarily countable codes. Such an identification is harmless, provided that $M$ is a model of a sufficiently large fragment of $\mathsf{ZFC}^-$, which will always be the case in this work. Indeed, the relations and operations on closed sets that we use, as well as the statements we use that quantify over reals (such as the injectivity of a continuous map on a closed set), are $\Delta_1^{\mathsf{ZFC}^-}$ in the codes. Consequently, every transitive model $M$ of $\mathsf{ZFC}^-$ containing the relevant parameters is closed under these operations and computes these relations and statements correctly. Finally, if $M$ is a transitive model containing the code of a closed set $r \subseteq \mathfrak{C}^I$ (e.g., a generic extension), we keep writing $r$ for the closed set that the same code defines in $M$.

\section{The construction}\label{sec:construction}

From now on, $\mathfrak{M} = (\langle \theta_\alpha : \alpha \le \omega_1\rangle$, $\langle \mathcal{F}_{\alpha, \beta} : \alpha < \beta \le \omega_1\rangle)$ is a simplified $(\omega_1, 1)$-morass, and $\langle S_\alpha : \alpha < \omega_1\rangle$ is a $\diamondsuit$-sequence. The binary relation $\prec$ is the tree ordering induced by $\mathfrak{M}$ as described in Section~\ref{sec:morass}. 

Fix $A \subseteq \omega_1$ such that $\mathsf{L}_{\omega_1}[A] = H(\aleph_1)$ and such that both $\overline{\mathfrak{M}} $ and $\langle S_\alpha : \alpha<\omega_1\rangle$ are $\Delta_1$-definable over  $\langle \mathsf{L}_{\omega_1}[A], \in, A\rangle$. In particular, $\omega_1^{\mathsf{L}[A]} = \omega_1$. Fix also a surjection $\sigma: \omega_1 \rightarrow \mathsf{L}_{\omega_1}[A]$ that is $\Delta_1$-definable over $\langle \mathsf{L}_{\omega_1}[A], \in, A\rangle$.

We define a sequence $\langle \mathbb{P}_ \alpha : \alpha \le \omega_1\rangle$ such that, for every $\alpha \le \omega_1$, the following hold:
\begin{enumerate}[label=(C\arabic*)]
\itemsep0.1em
\item $\mathbb{P}_\alpha \subseteq \mathbb{S}_{\theta_\alpha}$,
\item if $\alpha < \omega_1$, then $\mathbb{P}_\alpha$ is countable,
\item  $\mathfrak{C}^{\theta_\alpha} \in  \mathbb{P}_\alpha$,
\item for every $p, q \in \mathbb{P}_\alpha$ and $\nu \le \theta_\alpha$, if $\pi_\nu[q] \subseteq \pi_\nu[p]$, then $p \cap \pi_{\nu}^{-1}(\pi_\nu[q])  \in  \mathbb{P}_\alpha$,
\item for every $p \in \mathbb{P}_\alpha$ and basic clopen $U \subseteq \mathfrak{C}^{\theta_\alpha}$ with $p \cap U \neq \emptyset$, $p \cap U \in \mathbb{P}_\alpha$,
\item for every $\beta < \alpha$, for every $f \in \mathcal{F}_{\beta, \alpha}$, $\hat{f}[\mathbb{P}_\beta] \subseteq \mathbb{P}_\alpha$.
\end{enumerate}
Now, by induction on  $\alpha < \omega_1$, let $\delta_\alpha$ be the least ordinal $\delta$  such that:
\begin{enumerate}[label=(\roman*)]
\item $\langle \mathsf{L}_\delta[A], \in, A \cap \delta\rangle \vDash \mathsf{ZFC}^- + \text{``every set is countable''}$,
\item $\mathbb{P}_\alpha$, $\sigma[S_\alpha]$, $\langle \theta_\beta : \beta \le \alpha+1\rangle$, $\langle \mathcal{F}_{\beta,\gamma} : \beta < \gamma \le \alpha+1\rangle \in \mathsf{L}_\delta[A]$,
\item $\delta > \delta_\beta$ for every $\beta < \alpha$.
\end{enumerate}
Then, we also require

\begin{enumerate}
\item[(C7)] for every $\beta < \alpha$, for every $f \in \mathcal{F}_{\beta, \alpha}$, the map $\hat{f}: \mathbb{P}_\beta \rightarrow \mathbb{P}_\alpha$ is an $\mathsf{L}_{\delta_\beta}[A]$-complete embedding. 
\end{enumerate}

The remainder of this section is devoted to the definition of the sequence $\langle \mathbb{P}_\alpha : \alpha \le \omega_1\rangle$ by induction on $\alpha$. Then, in the next section, we prove that the forcing $\mathbb{P}_{\omega_1}$, together with the set $A$, satisfies the desired properties. We start by setting 
\[
\mathbb{P}_0 = \big\{U : U \subseteq \mathfrak{C} \text{ is basic clopen and nonempty}\big\}.
\]
Then, (C1)--(C5) hold trivially, while (C6) and (C7) hold vacuously.   
Now assume that $\langle \mathbb{P}_\gamma : \gamma < \beta\rangle$ is defined and satisfies (C1)--(C7), towards defining $\mathbb{P}_\beta$. We split the construction of $\mathbb{P}_\beta$ into two cases: when $\beta = \alpha+1$ for some $\alpha$, and when $\beta$ is a limit ordinal. The successor case is treated in the following Section~\ref{sec:successor}; the limit case is treated in Section~\ref{sec:limit}.

\subsection{Successor step}\label{sec:successor}  Suppose we have defined $\mathbb{P}_\alpha$ towards defining $\mathbb{P}_{\alpha+1}$. First let
\[
\hat{\mathbb{P}}_{\alpha+1} = \big\{\hat{\mathrm{id}}(p) \cap \hat{h}_\alpha(q) : p,q \in \mathbb{P}_\alpha \text{ and } \pi_{\tau_\alpha}[p] = \pi_{\tau_\alpha}[q] \big\},
\]
where, to lighten notation, $\mathrm{id}$ stands for $\mathrm{id} \upharpoonright \theta_\alpha \in \mathcal{F}_{\alpha, \alpha+1}$.
The poset $\hat{\mathbb{P}}_{\alpha+1}$ is, in some sense, the lifting of $\mathbb{P}_{\alpha}$ up to level $\alpha+1$. In it, we amalgamate the liftings of the conditions in $\mathbb{P}_\alpha$ via $\mathcal{F}_{\alpha, \alpha+1}$. As we prove in Lemma~\ref{lemma:basicemb}, both maps $\hat{\mathrm{id}}$ and $\hat{h}_\alpha$ are complete embeddings from $\mathbb{P}_\alpha$ to $\hat{\mathbb{P}}_{\alpha+1}$.

\begin{figure}[ht]
\centering
\begin{tikzpicture}[x=0.9cm, y=1cm, line width=0.4pt, font=\small]
  \def\t{2} \def\a{5.5} \def\b{9} \def\h{1.1}
  \definecolor{pcol}{RGB}{38,84,140}
  \definecolor{qcol}{RGB}{166,64,48}
  \fill[black!6] (0,-\h) rectangle (\t,\h);
  \draw (0,\h) -- (\t,\h) (0,0) -- (\t,0) (0,-\h) -- (\t,-\h);
  \draw[pcol] (\t,\h) -- (\a,\h) (\t,0) -- (\a,0);
  \draw[qcol] (\t,-\h) -- (\a,-\h) (\a,0) -- (\b,0);
  \draw (\t,\h-0.07) -- (\t,\h+0.07) (\t,-\h-0.07) -- (\t,-\h+0.07);
  \draw (\t,-0.07) -- (\t,0.07) (\a,-0.07) -- (\a,0.07);
  \draw[pcol, densely dotted] (\a,\h) -- (\a,0);
  \draw[qcol, densely dotted] (\t,-\h) -- (\a,0) (\a,-\h) -- (\b,0);
  \node[pcol] at ({(\t+\a)/2},\h/2) {$\mathrm{id}$};
  \node[qcol] at (\a,-0.6) {$h_\alpha$};
  \node[above] at (\t,\h) {$\tau_\alpha$};
  \node[above] at (\a,\h) {$\theta_\alpha$};
  \node[below] at (\t,-\h) {$\tau_\alpha$};
  \node[below] at (\a,-\h) {$\theta_\alpha$};
  \node[right] at (\b,0) {$\theta_{\alpha+1}$};
  \node[left, pcol] at (-0.15,\h) {$p$};
  \node[left] at (-0.15,0) {$\textcolor{pcol}{\hat{\mathrm{id}}(p)} \cap \textcolor{qcol}{\hat{h}_\alpha(q)}$};
  \node[left, qcol] at (-0.15,-\h) {$q$};
\end{tikzpicture}
\caption{Amalgamation of $p$ and $q$.}
\end{figure}
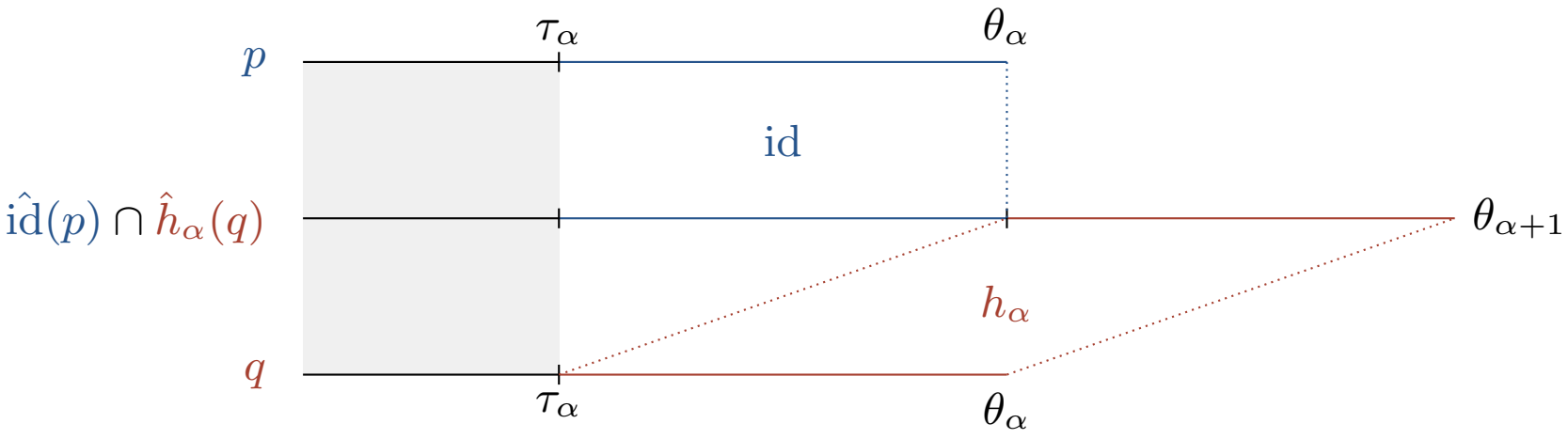
Clearly, $\hat{\mathbb{P}}_{\alpha+1} \in \mathsf{L}_{\delta_\alpha}[A]$. Note that, given $r \in \hat{\mathbb{P}}_{\alpha+1}$ with witnesses $p,q \in \mathbb{P}_{\alpha}$, the following hold:
\begin{align*}
p &= \pi_{\theta_\alpha}[r],\\ q &= \{x \circ h_\alpha : x \in r\}.
\end{align*}

We first show that $\hat{\mathbb{P}}_{\alpha+1}$ satisfies (C1)--(C5), and then we obtain $\mathbb{P}_{\alpha+1}$ by adding to $\hat{\mathbb{P}}_{\alpha+1}$ a countable set of carefully chosen new conditions and closing under (C4) and (C5). Before proving that $\hat{\mathbb{P}}_{\alpha+1}$ satisfies (C1)--(C5), we need the following lemma, which amounts to saying that, for every condition $r \in \hat{\mathbb{P}}_{\alpha+1}$ and every $\nu \le \theta_{\alpha+1}$, the condition $\pi_\nu^{-1}(\pi_\nu[r])$ also belongs to $\hat{\mathbb{P}}_{\alpha+1}$.

\begin{lemma}\label{lem:two-maps}
Let $p, q \subseteq \mathfrak{C}^{\theta_\alpha}$ be such that $\pi_{\tau_\alpha}[p] = \pi_{\tau_\alpha}[q]$, let $\nu \le \theta_{\alpha+1}$, and let $\mu_0 = \min\{\nu, \theta_\alpha\}$ and $\mu_1 = h_\alpha^{-1}[\nu]$. Then
\[
\pi_\nu^{-1}(\pi_\nu[\hat{\mathrm{id}}(p) \cap \hat{h}_\alpha(q)]) = \hat{\mathrm{id}}(\pi_{\mu_0}^{-1}(\pi_{\mu_0}[p])) \cap \hat{h}_\alpha(\pi_{\mu_1}^{-1}(\pi_{\mu_1}[q])).
\]
\end{lemma}
\begin{proof}
The inclusion $\subseteq$ directly follows from Lemma~\ref{lem:transfer}(b). Conversely, let $x$ belong to the right-hand side. We can pick $y \in p$ and $z \in q$ such that $y \upharpoonright \mu_0 = x \upharpoonright \mu_0$, $z \upharpoonright \mu_1 = (x \circ h_\alpha) \upharpoonright \mu_1$ and $y \upharpoonright \tau_\alpha = z \upharpoonright \tau_\alpha$: if $\tau_\alpha \le \nu$, then $\tau_\alpha \le \mu_0, \mu_1$, so, as $h_\alpha \upharpoonright \tau_\alpha = \mathrm{id} \upharpoonright \tau_\alpha$, any $y$ and $z$ satisfying the first two conditions satisfy the third; if instead $\nu < \tau_\alpha$, then $\mu_0 = \mu_1 = \nu$, and we first pick $y$, and then, as $\pi_{\tau_\alpha}[p] = \pi_{\tau_\alpha}[q]$, we pick $z$ with $z \upharpoonright \tau_\alpha = y \upharpoonright \tau_\alpha$.

 Since $\theta_\alpha \cap \mathrm{ran}(h_\alpha) = \tau_\alpha$, there is $x' \in \mathfrak{C}^{\theta_{\alpha+1}}$ such that $x' \upharpoonright \theta_\alpha = y$ and $x' \circ h_\alpha = z$. Then $x' \in \hat{\mathrm{id}}(p) \cap \hat{h}_\alpha(q)$, and 
\begin{align*}
x \upharpoonright \nu &= (x \upharpoonright \mu_0) \cup (x \upharpoonright h_\alpha[\mu_1])\\&= (y \upharpoonright \mu_0) \cup ((h_\alpha \upharpoonright \mu_1)_\star (z \upharpoonright \mu_1))\\&= (x' \upharpoonright \mu_0) \cup (x' \upharpoonright h_\alpha[\mu_1]) = x' \upharpoonright \nu,
\end{align*}
where the first and last equalities follow from $\theta_{\alpha+1} = \theta_\alpha \cup h_\alpha[\theta_\alpha]$, which holds by (P2), (P3) and (P5); the second equality holds by the choice of $y,z$; the third one follows directly from the definition of $x'$.
\end{proof}

\begin{proposition}\label{prop:hat-properties}
$\hat{\mathbb{P}}_{\alpha+1}$ satisfies \upshape (C1)--(C5).
\end{proposition}
\begin{proof}
Let $\tau$ denote $\tau_\alpha$. Fix $r \in \hat{\mathbb{P}}_{\alpha+1}$ with witnesses $p,q$. As 
\[
\pi_{\theta_\alpha}[\hat{h}_\alpha(q)] = \pi_{\tau}^{-1}(\pi_\tau[q])
\]
and $\pi_\tau[p] = \pi_\tau[q]$, we have $p \subseteq \pi_{\theta_\alpha}[\hat{h}_\alpha(q)]$. Hence, by Lemma~\ref{lemma:basicforcing}(3), $r \in \mathbb{S}_{\theta_{\alpha+1}}$ and (C1) holds. Furthermore, (C2) and (C3) are clear. So it remains to prove that (C4) and (C5) hold.

Let us prove (C4). Fix $r_0, r_1 \in \hat{\mathbb{P}}_{\alpha+1}$ and $\nu \le \theta_{\alpha+1}$ such that $\pi_\nu[r_1] \subseteq \pi_\nu[r_0]$. For $i = 0,1$, let $p_i$, $q_i$ witness that $r_i \in \hat{\mathbb{P}}_{\alpha+1}$. Let $\mu_0 = \min\{\nu, \theta_\alpha\}$ and $\mu_1 = h_\alpha^{-1}[\nu]$. By Lemma~\ref{lem:transfer}(a) we have $\pi_{\mu_0}[p_1] \subseteq \pi_{\mu_0}[p_0]$ and $\pi_{\mu_1}[q_1] \subseteq \pi_{\mu_1}[q_0]$, so
\[
p' = p_0 \cap \pi_{\mu_0}^{-1}(\pi_{\mu_0}[p_1]) \quad \text{and} \quad q' = q_0 \cap \pi_{\mu_1}^{-1}(\pi_{\mu_1}[q_1])
\]
belong to $\mathbb{P}_\alpha$ by (C4). Moreover, it is easy to check that $\pi_\tau[p'] = \pi_\tau[q']$. Hence, by Lemma~\ref{lem:two-maps},
\[
r_0 \cap \pi_\nu^{-1}(\pi_\nu[r_1]) = \hat{\mathrm{id}}(p') \cap \hat{h}_\alpha(q'),
\]
which belongs to $\hat{\mathbb{P}}_{\alpha+1}$ by definition.

Finally, let us prove (C5). Fix $r\in \hat{\mathbb{P}}_{\alpha+1}$ with witnesses $p,q \in \mathbb{P}_\alpha$ and fix also $s \in \mathrm{Fn}(\theta_{\alpha+1})$ with $r \cap N_s \neq \emptyset$. Let $s_0 = s \upharpoonright (\theta_\alpha \times \omega)$, and let $s_1 \in \mathrm{Fn}(\theta_\alpha)$ be defined by $s_1(\xi, n) = s(h_\alpha(\xi), n)$ for every $(\xi, n)$ such that $\xi \ge \tau$ and $(h_\alpha(\xi), n) \in \mathrm{dom}(s)$. Since $\theta_{\alpha+1} = \theta_\alpha \cup \mathrm{ran}(h_\alpha)$ by (P5), we have $N_s = \hat{\mathrm{id}}(N_{s_0}) \cap \hat{h}_\alpha(N_{s_1})$. Let
\begin{align*}
p_1 &= p \cap N_{s_0}, & q_1 &= q \cap \pi_\tau^{-1}(\pi_\tau[p_1]),\\
q_2 &= q_1 \cap N_{s_1}, & p_2 &= p_1 \cap \pi_\tau^{-1}(\pi_\tau[q_2]).
\end{align*}
For every $y \in r \cap N_s$, we have $y \upharpoonright \theta_\alpha \in p_1$; hence $y \circ h_\alpha \in q_2$, as $(y \circ h_\alpha) \upharpoonright \tau = y \upharpoonright \tau$; hence $y \upharpoonright \theta_\alpha \in p_2$. In particular, the four sets above are nonempty, and so, as $\pi_\tau[p_1] \subseteq \pi_\tau[p] = \pi_\tau[q]$ and $\pi_\tau[q_2] \subseteq \pi_\tau[q_1] = \pi_\tau[p_1]$, they belong to $\mathbb{P}_\alpha$ by (C4) and (C5). Moreover, $\pi_\tau[p_2] = \pi_\tau[q_2]$. We have shown that $r \cap N_s \subseteq \hat{\mathrm{id}}(p_2) \cap \hat{h}_\alpha(q_2)$; the reverse inclusion holds as $p_2 \subseteq p \cap N_{s_0}$ and $q_2 \subseteq q \cap N_{s_1}$. Hence, 
\[
r \cap N_s = \hat{\mathrm{id}}(p_2) \cap \hat{h}_\alpha(q_2) \in \hat{\mathbb{P}}_{\alpha+1}.\qedhere
\]
\end{proof}
\begin{lemma}\label{lemma:basicemb}
$\hat{\mathrm{id}}$ and $\hat{h}_\alpha$ are complete embeddings from $\mathbb{P}_\alpha$ to $\hat{\mathbb{P}}_{\alpha+1}$.
\end{lemma}
\begin{proof}
Let $\tau$ denote $\tau_\alpha$. Both maps take values in $\hat{\mathbb{P}}_{\alpha+1}$: if $p \in \mathbb{P}_\alpha$, then $q = \mathfrak{C}^{\theta_\alpha} \cap \pi_\tau^{-1}(\pi_\tau[p])$ belongs to $\mathbb{P}_\alpha$ by (C3) and (C4), $\pi_\tau[q] = \pi_\tau[p]$, and $\hat{\mathrm{id}}(p) = \hat{\mathrm{id}}(p) \cap \hat{h}_\alpha(q)$, since $h_\alpha \upharpoonright \tau = \mathrm{id} \upharpoonright \tau$; analogously, $\mathrm{ran}(\hat{h}_\alpha) \subseteq \hat{\mathbb{P}}_{\alpha+1}$.

Until the end of the proof, fix $r \in \hat{\mathbb{P}}_{\alpha+1}$ with witnesses $p, q \in \mathbb{P}_\alpha$. If $p_0, p_1 \in \mathbb{P}_\alpha$ and $r \subseteq \hat{\mathrm{id}}(p_0) \cap \hat{\mathrm{id}}(p_1)$, then $p = \pi_{\theta_\alpha}[r] \subseteq p_0 \cap p_1$. Likewise, if $r \subseteq \hat{h}_\alpha(q_0) \cap \hat{h}_\alpha(q_1)$, then $q = \{x \circ h_\alpha : x \in r\} \subseteq q_0 \cap q_1$. Hence both maps preserve incompatibility.

Now fix an open dense $D \subseteq \mathbb{P}_\alpha$, towards showing that $r$ is compatible with some element of $\hat{\mathrm{id}}[D]$. Let $p' \in D$ with $p' \subseteq p$. As $\pi_\tau[p'] \subseteq \pi_\tau[q]$, the set $q' = q \cap \pi_\tau^{-1}(\pi_\tau[p'])$ belongs to $\mathbb{P}_\alpha$ by (C4), and $\pi_\tau[q'] = \pi_\tau[p']$. Since $h_\alpha \upharpoonright \tau = \mathrm{id} \upharpoonright \tau$, 
\[
r \cap \hat{\mathrm{id}}(p') = \hat{\mathrm{id}}(p') \cap \hat{h}_\alpha(q') ,
\]
which is nonempty as $p' \subseteq p = \pi_{\theta_\alpha}[r]$. Hence it belongs to $\hat{\mathbb{P}}_{\alpha+1}$, and witnesses the compatibility of $r$ with $\hat{\mathrm{id}}(p') \in \hat{\mathrm{id}}[D]$. Showing that $r$ is compatible with some element of $\hat{h}_\alpha[D]$ is analogous. Replace $p$ by $q$, let $q' \in D$ with $q' \subseteq q$, and use
\[
r \cap \hat{h}_\alpha(q') = \hat{\mathrm{id}}(p') \cap \hat{h}_\alpha(q'),
\]
where $p' = p \cap \pi_\tau^{-1}(\pi_\tau[q'])$.
\end{proof}

Now we can move on to the definition of $\mathbb{P}_{\alpha+1}$. The forcing $\mathbb{P}_{\alpha+1}$ is obtained by adding to $\hat{\mathbb{P}}_{\alpha+1}$ a countable family $Q_{\alpha+1}$ of fusions that are, in some sense, generic over $\mathsf{L}_{\delta_\alpha}[A]$. The role of $Q_{\alpha+1}$ is essentially the same as that of the set denoted in the same way in Jech's account of Jensen's forcing \cite[proof of Theorem 28.1]{MR1940513}; in this sense, it may be useful for the reader to compare Propositions~\ref{prop:Qdense} and~\ref{prop:hat-complete} below with \cite[Lemmas 28.2 and 28.3]{MR1940513}. 

The next proposition lists the properties the $Q_{\alpha+1}$ must satisfy: (Q2) ensures that $\hat{\mathbb{P}}_{\alpha+1}$ is an $\mathsf{L}_{\delta_\alpha}[A]$-complete subforcing of $\mathbb{P}_{\alpha+1}$ (Proposition~\ref{prop:hat-complete}); (Q1), (Q3) and (Q4) guarantee that the family $Q_{\alpha+1}$ is dense in $\mathbb{P}_{\alpha+1}$ (Proposition~\ref{prop:Qdense}); (Q5) and (Q6) are used in the next section, in the proofs of Proposition~\ref{prop:injectivity} and Theorem~\ref{thm:mainT}, respectively; the latter yields the definability of the transversal and, in turn, the minimality of the generic extension.

The construction of such a $Q$ requires a rather long and technical fusion argument, so we postpone it to Appendix~\ref{app:Q}. For the notation involved we refer to Section~\ref{sec:geometric}.

\begin{proposition}\label{prop:Q}
There exists a countable set $Q \subseteq \mathbb{S}_{\theta_{\alpha+1}}$ satisfying the following properties:
\begin{enumerate}[label={\upshape (Q\arabic*)}]
\item If $q \in Q$ and $U \subseteq \mathfrak{C}^{\theta_{\alpha+1}}$ is clopen with $q \cap U \neq \emptyset$, then $q \cap U \in Q$.
\item For every $q \in Q$ and every predense $D \subseteq \hat{\mathbb{P}}_{\alpha+1}$ with $D \in \mathsf{L}_{\delta_\alpha}[A]$, there is a clopen partition of $q$ each of whose pieces is included in some element of $D$.
\item For every $q, q' \in Q$ and every $\nu \le \theta_{\alpha+1}$, there is a clopen $W \subseteq \mathfrak{C}^\nu$ such that $\pi_\nu[q] \cap \pi_\nu[q'] = \pi_\nu[q] \cap W$.
\item For every $q \in Q$, every $r \in \hat{\mathbb{P}}_{\alpha+1}$ and every $\nu \le \theta_{\alpha+1}$ with $\pi_\nu[q] \subseteq \pi_\nu[r]$, there is $q' \in Q$ such that $q' \subseteq r$ and $\pi_\nu[q'] \subseteq \pi_\nu[q]$.
\item For every $r \in \hat{\mathbb{P}}_{\alpha+1}$ and every continuous map $\varphi \colon \mathfrak{C}^{\theta_{\alpha+1}} \rightarrow \mathfrak{C}$ with $\varphi \in \mathsf{L}_{\delta_\alpha}[A]$, if we let $\nu_\varphi$ be the least ordinal $\nu \le \theta_{\alpha+1}$ for which there is $r' \in \hat{\mathbb{P}}_{\alpha+1}$ with $r' \subseteq r$ such that
\[
\forall x,y \in r' \ (\pi_\nu(x) = \pi_\nu(y) \Rightarrow \varphi(x) = \varphi(y)),
\]
then there is $q \in Q$ with $q \subseteq r$ such that
\[
\forall x,y \in q \ (\varphi(x) = \varphi(y) \Rightarrow \pi_{\nu_\varphi}(x) = \pi_{\nu_\varphi}(y)).
\]
\item For every $q_0, q_1 \in Q$, every $r_0, r_1 \in \hat{\mathbb{P}}_{\alpha+1}$ with $r_0 \subseteq r_1$ and every pair of continuous functions $\varphi_0, \varphi_1 \colon \mathfrak{C}^{\theta_{\alpha+1}} \rightarrow \mathfrak{C}$, if\vspace{0.1em}
\begin{enumerate}[label={\upshape (\roman*)}]
\item $\varphi_0, \varphi_1 \in \mathsf{L}_{\delta_\alpha}[A]$,
\item there is $I\subseteq \theta_{\alpha+1}$ such that, for every $x, y \in r_1$,
\[
\pi_{I}(x) = \pi_{I}(y) \iff \varphi_1(x) = \varphi_1(y),
\]
\item $\varphi_0 \upharpoonright p \neq \varphi_1 \upharpoonright p$ for every $p \in \hat{\mathbb{P}}_{\alpha+1}$ with $p \subseteq r_0$,\vspace{0.1em}
\end{enumerate}
then 
\[
\varphi_0[q_0 \cap r_0] \cap \varphi_1[q_1 \cap r_1] = \emptyset.
\]
\end{enumerate}
\end{proposition}

Let $Q_{\alpha+1}$ be the $<_{\mathsf{L}[A]}$-least set $Q$ as in Proposition~\ref{prop:Q}. We define $\mathbb{P}_{\alpha+1}$ as the $\subseteq$-least subset of $\mathbb{S}_{\theta_{\alpha+1}}$ containing $\hat{\mathbb{P}}_{\alpha + 1} \cup Q_{\alpha+1}$ and satisfying (C4) and (C5).

\begin{remark}\label{rmk:Q}
The proof of Proposition~\ref{prop:Q} contained in Appendix~\ref{app:Q} requires only $\delta_\alpha$ to be countable and a fragment of $\mathsf{ZFC}^-$. Therefore,   $Q_{\alpha+1}$ already belongs to $\mathsf{L}_{\delta_{\alpha+1}}[A]$. 
\end{remark}

Let us check that $\mathbb{P}_{\alpha+1}$ satisfies (C1)--(C7). Properties (C1) and (C3) are clear; (C2) follows from the countability of $\hat{\mathbb{P}}_{\alpha+1}$ and $Q_{\alpha+1}$; (C4) and (C5) hold by definition. So it remains to prove (C6) and (C7). But before doing so, let us first show that the conditions in $Q_{\alpha+1}$ have maximal support. It will be useful in the next section (in the proofs of Propositions~\ref{prop:continuousreading} and \ref{prop:injectivity}). 

\begin{lemma}\label{lemma:fullsupport}
$\mathrm{s}(q) = \theta_{\alpha+1}$ for every $q \in Q_{\alpha+1}$.
\end{lemma}
\begin{proof}
Fix $q \in Q_{\alpha+1}$ and $\xi < \theta_{\alpha+1}$, and let $D$ be the set of all $p \in \hat{\mathbb{P}}_{\alpha+1}$ such that
$p \subseteq N_{\{((\xi,m),1)\}}$ for some $m \in \omega$. Clearly, $D$ is open and belongs to
$\mathsf{L}_{\delta_\alpha}[A]$. It is also dense: given $p \in \hat{\mathbb{P}}_{\alpha+1}$, by ($\ast$)
there is $y \in p$ such that, for some $m\in\omega$, $y(\xi)(m) = 1$. Then $p \cap N_{\{((\xi,m),1)\}}$ belongs to $D$ by (C5).

By (Q2), $q$ is included in the union of finitely many elements of $D$. Hence $x(\xi)$ is not the constant zero sequence for any
$x \in q$. Pick $x \in q$, and let $y \in \mathfrak{C}^{\theta_{\alpha+1}}$ be such that $y(\zeta) = x(\zeta)$ for every $\zeta \neq \xi$ and $y(\xi)$ is the constant zero sequence.
Then $y \notin q$, while $x \in q$ and $x$, $y$ differ only at $\xi$. Thus $\xi \in \mathrm{s}(q)$.
\end{proof}

From now until the end of this subsection we prove that $\mathbb{P}_{\alpha+1}$ satisfies (C6) and (C7). We start by showing that $Q_{\alpha+1}$ is a dense subset of $\mathbb{P}_{\alpha+1}$.
\begin{proposition}\label{prop:Qdense}
$Q_{\alpha+1}$ is dense in $\mathbb{P}_{\alpha+1}$.
\end{proposition}
\begin{proof}
Denote $\theta_{\alpha+1}$ by $\theta$. Given $p \in \mathbb{P}_{\alpha+1}$, let $\Phi(p)$ be the following statement:
\begin{equation}\tag*{$\Phi(p)$}\label{eq:Phi}
\begin{minipage}{\dimexpr\linewidth-8em\relax}
For all $q \in Q_{\alpha+1}$, all $\mu \le \theta$ and all basic clopen $U \subseteq \mathfrak{C}^{\theta}$, 
if $\pi_\mu[q] \subseteq \pi_\mu[p]$ and $p \cap \pi_\mu^{-1}(\pi_\mu[q]) \cap U \neq \emptyset$,
then $p \cap \pi_\mu^{-1}(\pi_\mu[q]) \cap U$ includes an element of $Q_{\alpha+1}$.
\end{minipage}
\end{equation}
For every $p \in \mathbb{P}_{\alpha+1}$, $\Phi(p)$ implies that $p$ includes an element of $Q_{\alpha+1}$: just apply $\Phi(p)$ to any element $q$ of $Q_{\alpha+1}$ (which is nonempty), $\mu = 0$ and $U = \mathfrak{C}^\theta$. Hence, the density of $Q_{\alpha+1}$ follows from $\Phi(p)$ holding for every $p \in \mathbb{P}_{\alpha+1}$.

Let
\[
\mathbb{P}' = \big\{p \in \mathbb{P}_{\alpha+1} : \Phi(p)\big\}.
\]
We want to prove that $\mathbb{P}_{\alpha+1} = \mathbb{P}'$. By definition of $\mathbb{P}_{\alpha+1}$, it suffices to show that $\mathbb{P}'$ includes $\hat{\mathbb{P}}_{\alpha+1} \cup Q_{\alpha+1}$ and satisfies (C4) and (C5). Throughout the proof, we fix $p \in \mathbb{P}_{\alpha+1}$ and $q$, $\mu$ and $U$ satisfying the hypothesis of $\Phi(p)$.

\smallskip\noindent\textit{$\mathbb{P}'$ includes $Q_{\alpha+1}$.} Suppose that $p \in Q_{\alpha+1}$. By (Q3), there is a clopen $W \subseteq \mathfrak{C}^\mu$ such that $\pi_\mu[p] \cap \pi_\mu[q] = \pi_\mu[p] \cap W$. Then $p \cap \pi_\mu^{-1}(\pi_\mu[q]) \cap U = p \cap \pi_\mu^{-1}(W) \cap U$, which belongs to $Q_{\alpha+1}$ by (Q1).

\smallskip\noindent\textit{$\mathbb{P}'$ includes $\hat{\mathbb{P}}_{\alpha+1}$.} Suppose that $p \in \hat{\mathbb{P}}_{\alpha+1}$. By Lemma~\ref{lem:clopen-shadow}, there is a clopen $W \subseteq \mathfrak{C}^\mu$ such that $\pi_\mu[p \cap U] = \pi_\mu[p] \cap W$. If $x \in p \cap \pi_\mu^{-1}(\pi_\mu[q]) \cap U$, then $x \upharpoonright \mu \in \pi_\mu[q] \cap W$. Hence $q' = q \cap \pi_\mu^{-1}(W)$ is nonempty, so it belongs to $Q_{\alpha+1}$ by (Q1), and
\[
\pi_\mu[q'] \subseteq \pi_\mu[p] \cap W = \pi_\mu[p \cap U].
\]
As $p \cap U \in \hat{\mathbb{P}}_{\alpha+1}$ by (C5), we can apply (Q4) to $q'$, $p \cap U$ and $\mu$, and obtain $q'' \in Q_{\alpha+1}$ such that $q'' \subseteq p \cap U$ and $\pi_\mu[q''] \subseteq \pi_\mu[q'] \subseteq \pi_\mu[q]$. In particular, $q'' \subseteq p \cap \pi_\mu^{-1}(\pi_\mu[q]) \cap U$.

\smallskip\noindent\textit{$\mathbb{P}'$ satisfies \upshape (C5).} Suppose that there are $p' \in \mathbb{P}'$ and a basic clopen $V \subseteq \mathfrak{C}^\theta$ such that $p = p' \cap V$. As $p \subseteq p'$,  $\pi_\mu[q] \subseteq \pi_\mu[p']$. Since
\[
(p' \cap V) \cap \pi_\mu^{-1}(\pi_\mu[q]) \cap U = p' \cap \pi_\mu^{-1}(\pi_\mu[q]) \cap (V \cap U),
\]
it follows from $\Phi(p')$ that this set includes an element of $Q_{\alpha+1}$. 

\smallskip\noindent\textit{$\mathbb{P}'$ satisfies \upshape (C4).} Suppose that there are $p_0, p_1 \in \mathbb{P}'$ and $\nu \le \theta$ with $\pi_\nu[p_1] \subseteq \pi_\nu[p_0]$ such that $p = p_0 \cap \pi_\nu^{-1}(\pi_\nu[p_1])$.  Let  $p' = p \cap \pi_\mu^{-1}(\pi_\mu[q]) \cap U$. We must show that $p'$ includes an element of $Q_{\alpha+1}$.

Suppose first that $\nu < \mu$. Then $x \upharpoonright \nu \in \pi_\nu[p] = \pi_\nu[p_1]$ for every $x \in \pi_\mu^{-1}(\pi_\mu[q])$. Therefore, $p' = p_0 \cap \pi_\mu^{-1}(\pi_\mu[q]) \cap U$. In this case, the claim follows directly from $\Phi(p_0)$, as  $\pi_\mu[q] \subseteq \pi_\mu[p] \subseteq \pi_\mu[p_0]$.

Now suppose that $\mu \le \nu$. Then $\pi_\mu[q] \subseteq \pi_\mu[p] = \pi_\mu[p_1]$. Let $p'_1 = p_1 \cap \pi_\mu^{-1}(\pi_\mu[q])$. It quickly follows that
\[
p' = p_0 \cap \pi_\nu^{-1}(\pi_\nu[p'_1]) \cap U.
\]
By Lemma~\ref{lem:clopen-shadow}, there is a clopen $W \subseteq \mathfrak{C}^\nu$ such that $\pi_\nu[p_0 \cap U] = \pi_\nu[p_0] \cap W$. Pick $x \in p'$. Since $x \upharpoonright \nu \in W$, we can pick a basic clopen $W' \subseteq W$ with $x \upharpoonright \nu \in W'$. Note that $x \upharpoonright \nu = y \upharpoonright \nu$ for some $y \in p'_1$. So the set $p_1 \cap \pi_\mu^{-1}(\pi_\mu[q]) \cap \pi_\nu^{-1}(W')$ is nonempty, as it contains $y$. It follows from $\Phi(p_1)$ that it includes some $q' \in Q_{\alpha+1}$. Then
\[
\pi_\nu[q'] \subseteq \pi_\nu[p_1] \cap W' \subseteq \pi_\nu[p_0] \cap W = \pi_\nu[p_0 \cap U].
\]
In particular, $\pi_\nu[q'] \subseteq \pi_\nu[p_0]$, and $p_0 \cap \pi_\nu^{-1}(\pi_\nu[q']) \cap U \neq \emptyset$. By $\Phi(p_0)$, the latter set includes an element of $Q_{\alpha+1}$, which is included in $p'$, since $q' \subseteq p'_1$.
\end{proof}

We now use Proposition~\ref{prop:Qdense} to establish (C6) and (C7) for $\alpha+1$.

\begin{proposition}\label{prop:hat-complete}
$\hat{\mathbb{P}}_{\alpha+1}$ is an $\mathsf{L}_{\delta_\alpha}[A]$-complete subforcing of $\mathbb{P}_{\alpha+1}$.
\end{proposition}
\begin{proof}
We have to show that:
\begin{enumerate}[label={\upshape (\roman*)}]
\item any two elements of $\hat{\mathbb{P}}_{\alpha+1}$ that are incompatible in $\hat{\mathbb{P}}_{\alpha+1}$ remain incompatible in $\mathbb{P}_{\alpha+1}$, and
\item every predense subset of $\hat{\mathbb{P}}_{\alpha+1}$ that belongs to $\mathsf{L}_{\delta_\alpha}[A]$ is predense in $\mathbb{P}_{\alpha+1}$.
\end{enumerate}

Let us first prove (i). Let $r_0,r_1 \in \hat{\mathbb{P}}_{\alpha+1}$ be compatible in $\mathbb{P}_{\alpha+1}$. By Proposition~\ref{prop:Qdense}, there is $q \in Q_{\alpha+1}$ with $q \subseteq r_0 \cap r_1$. Let
\[
D = \{p \in \hat{\mathbb{P}}_{\alpha+1} : p \subseteq r_0 \cap r_1 \text{ or } p \cap r_0 = \emptyset \text{ or } p \cap r_1 = \emptyset\}.
\]
Clearly, $D \in \mathsf{L}_{\delta_\alpha}[A]$. It is also dense by (C5). By (Q2), there are a clopen $U$ and $p \in D$ such that $\emptyset \neq q \cap U \subseteq p$. Then $p \cap r_0 \cap r_1 \neq \emptyset$, so $p \subseteq r_0 \cap r_1$, as $p \in D$. Hence $p$ witnesses that $r_0$ and $r_1$ are compatible in $\hat{\mathbb{P}}_{\alpha+1}$.

We now prove (ii). Let $X \in \mathsf{L}_{\delta_\alpha}[A]$ be a predense subset of $\hat{\mathbb{P}}_{\alpha+1}$, and let $p \in \mathbb{P}_{\alpha+1}$. By Proposition~\ref{prop:Qdense}, there is $q \in Q_{\alpha+1}$ with $q \subseteq p$. By (Q2), there are a clopen $U$ and $r \in X$ such that $\emptyset \neq q \cap U \subseteq r$. By (Q1), $q \cap U \in Q_{\alpha+1}$, and it witnesses the compatibility of $p$ with $r \in X$.
\end{proof}

\begin{lemma}\label{lemma:completeness1}
For every $\beta \le \alpha$ and every $f \in \mathcal{F}_{\beta, \alpha+1}$, $\hat{f} : \mathbb{P}_\beta \rightarrow \mathbb{P}_{\alpha+1}$ is an $\mathsf{L}_{\delta_\beta}[A]$-complete embedding.
\end{lemma}
\begin{proof}
Let $g \in \mathcal{F}_{\beta, \alpha}$ and $h \in \mathcal{F}_{\alpha, \alpha + 1}$ be such that $f = h \circ g$---recall our convention $\mathcal{F}_{\alpha, \alpha} = \{\mathrm{id}\}$. By the induction hypothesis (or trivially if $\alpha = \beta$), $\hat{g}: \mathbb{P}_\beta \rightarrow \mathbb{P}_\alpha$ is an $\mathsf{L}_{\delta_\beta}[A]$-complete embedding. By Lemma~\ref{lemma:basicemb} and Proposition~\ref{prop:hat-complete}, $\hat{h}: \mathbb{P}_\alpha \rightarrow \mathbb{P}_{\alpha+1}$ is an $\mathsf{L}_{\delta_\alpha}[A]$-complete embedding. Overall, since $\delta_\beta \le \delta_\alpha$,  $\hat{f} = \hat{h} \circ \hat{g} : \mathbb{P}_\beta \rightarrow \mathbb{P}_{\alpha+1}$ is an $\mathsf{L}_{\delta_\beta}[A]$-complete embedding. 
\end{proof}

\subsection{Limit step}\label{sec:limit}
For a limit ordinal $\lambda \le \omega_1$, we let
\[
\mathbb{P}_\lambda = \bigcup_{\alpha < \lambda} \bigcup_{f \in \mathcal{F}_{\alpha, \lambda}} \hat{f}[\mathbb{P}_\alpha].
\] 

\begin{proposition}
$\mathbb{P}_\lambda$ satisfies \upshape{(C1)--(C6)}.
\end{proposition}
\begin{proof}
(C1) and (C6) are clear. (C3) holds as $\hat{f}(\mathfrak{C}^{\theta_\alpha}) = \mathfrak{C}^{\theta_\lambda}$ for $f \in \mathcal{F}_{\alpha, \lambda}$, and (C2) follows from the induction hypothesis and (P1).

We now prove (C4). Let $p, q \in \mathbb{P}_\lambda$ and $\nu \le \theta_\lambda$ be such that $\pi_\nu[q] \subseteq \pi_\nu[p]$. Let $\bar{p}$, $\bar{q}$, $f$, $g$ be such that  $p = \hat{f}(\bar{p})$ and $q = \hat{g}(\bar{q})$, with $\bar{p} \in \mathbb{P}_\alpha$, $\bar{q} \in \mathbb{P}_\beta$, $f \in \mathcal{F}_{\alpha, \lambda}$ and $g \in \mathcal{F}_{\beta, \lambda}$ for some $\alpha, \beta < \lambda$. By (P4), there are $\gamma < \lambda$ with $\alpha, \beta < \gamma$, and $h \in \mathcal{F}_{\gamma, \lambda}$, $f' \in \mathcal{F}_{\alpha, \gamma}$, $g' \in \mathcal{F}_{\beta, \gamma}$ such that $f = h \circ f'$ and $g = h \circ g'$. Hence $p = \hat{h}(p')$ and $q = \hat{h}(q')$, where $p' = \hat{f}'(\bar{p})$ and $q' = \hat{g}'(\bar{q})$ belong to $\mathbb{P}_\gamma$ by (C6). Let $\mu = h^{-1}[\nu]$. By Lemma~\ref{lem:transfer}(a),
\[
\pi_\mu[q'] = \{x \circ (h \upharpoonright \mu) : x \in \pi_\nu[q]\} \subseteq \{x \circ (h \upharpoonright \mu) : x \in \pi_\nu[p]\} = \pi_\mu[p']
\]
so $r = p' \cap \pi_\mu^{-1}(\pi_\mu[q'])$ belongs to $\mathbb{P}_\gamma$ by (C4). Then,
\begin{align*}
p \cap \pi_\nu^{-1}(\pi_\nu[q]) &= \hat{h}(p') \cap \hat{h}(\pi_\mu^{-1}(\pi_\mu[q'])) \\ &= \hat{h}(r)  \in \mathbb{P}_\lambda,
\end{align*}
where the first equality follows from Lemma~\ref{lem:transfer}(b).

Now let us prove that $\mathbb{P}_\lambda$ satisfies (C5). Fix $p \in \mathbb{P}_\lambda$ and a basic clopen $U \subseteq \mathfrak{C}^{\theta_\lambda}$ such that $p \cap U$ is nonempty. Let $\alpha < \lambda$, $\bar{p} \in \mathbb{P}_\alpha$ and $f \in \mathcal{F}_{\alpha, \lambda}$ be such that $p = \hat{f}(\bar{p})$. Since $\mathrm{s}(U)$ is finite, it follows from (P4) and (P5) that there are $\beta$ with $\alpha < \beta < \lambda$ and $g \in \mathcal{F}_{\alpha, \beta}$, $h \in \mathcal{F}_{\beta, \lambda}$ such that $f = h \circ g$ and $\mathrm{s}(U) \subseteq \mathrm{ran}(h)$. Let $p' = \hat{g}(\bar{p})$ and $V = \{x \circ h : x \in U\}$. Since $\mathrm{s}(U) \subseteq \mathrm{ran}(h)$,  $V$ is a basic clopen subset of $\mathfrak{C}^{\theta_\beta}$ and $U = \hat{h}(V)$. Hence, $p' \cap V$ is nonempty, belongs to $\mathbb{P}_\beta$ by (C5), and $p \cap U = \hat{h}(p' \cap V)$, which belongs to $\mathbb{P}_\lambda$ by definition.
\end{proof}

\begin{lemma}\label{lemma:completeness2}
For every $\alpha < \lambda$ and every $f \in \mathcal{F}_{\alpha, \lambda}$, $\hat{f} : \mathbb{P}_\alpha \rightarrow \mathbb{P}_{\lambda}$ is an $\mathsf{L}_{\delta_\alpha}[A]$-complete embedding.
\end{lemma}
\begin{proof}
First fix $p, q \in \mathbb{P}_\alpha$ and suppose that $\hat{f}(p), \hat{f}(q)$ are compatible in $\mathbb{P}_\lambda$. Fix $\beta < \lambda$ and $r \in \mathbb{P}_\beta$ and $g \in \mathcal{F}_{\beta, \lambda}$ such that $\hat{g}(r) \subseteq \hat{f}(p) \cap \hat{f}(q)$. By (P4), there are $\gamma$ with $\alpha, \beta < \gamma < \lambda$ and $h \in \mathcal{F}_{\gamma, \lambda}$ and $f' \in \mathcal{F}_{\alpha, \gamma}$, $g' \in \mathcal{F}_{\beta, \gamma}$ such that $f = h \circ f'$ and $g = h \circ g'$. Then, clearly $\hat{g}'(r) \subseteq \hat{f}'(p) \cap \hat{f}'(q)$. Hence, $\hat{f}'(p)$ and $\hat{f}'(q)$ are compatible in $\mathbb{P}_\gamma$.  Since, by the induction hypothesis, $\hat{f}'$ preserves incompatibility, we conclude that $p$ and $q$ are compatible in $\mathbb{P}_\alpha$. An analogous argument also shows that for every predense $D \subseteq \mathbb{P}_\alpha$ with $D \in \mathsf{L}_{\delta_\alpha}[A]$, $\hat{f}[D]$ is predense in $\mathbb{P}_\lambda$.
\end{proof}

\section{The main result}\label{sec:main}

Now that the sequence $\langle \mathbb{P}_{\alpha} : \alpha \le \omega_1\rangle$ is defined, we prove that $\mathbb{P}_{\omega_1}$ has the desired properties: it is ccc (Theorem~\ref{thm:ccc}); its generic extension is a minimal model of $\neg\mathsf{CH}$ over $\mathsf{V}$ (Theorem~\ref{thm:minimal}), in which the real $\mathsf{V}$-degrees are well-ordered with order-type $\omega_2$ (Corollary~\ref{cor:wellorder}) and there is a transversal for $\equiv_{\mathsf{V}}$ that is $\Pi_1$-definable over $\langle H(\aleph_1), \in, A\rangle$ (Corollary~\ref{cor:definability}); finally, $A$ can be taken to be empty under $\mathsf{V=L}$ (Theorem~\ref{thm:final}).

Let us start by introducing some notation.  For every $\alpha \le \omega_1$ and every $\nu < \theta_\alpha$, let 
\[
\mathbb{P}_{\alpha, \nu} \coloneqq \{\pi_\nu[p] : p \in \mathbb{P}_\alpha\}.
\]
It follows directly from (C1), (C3) and (C4) that $\mathbb{P}_{\alpha, \nu} \subseteq \mathbb{S}_\nu$ and that the map $\pi_\nu^{-1}:\mathbb{P}_{\alpha, \nu} \rightarrow \mathbb{P}_\alpha$ is a complete embedding. Accordingly, we effectively identify $\mathbb{P}_{\alpha, \nu}$ with the complete subforcing $\{p \in \mathbb{P}_\alpha : \mathrm{s}(p) \subseteq \nu\}$ of $\mathbb{P}_\alpha$.

Now recall the tree $(T, \prec)$ induced by our fixed $\mathfrak{M}$, the notation $\alpha(t), \nu(t)$, and the maps $\rho_{t,u}$ from Section~\ref{sec:morass}. For every $\alpha < \beta \le \omega_1$, $\mu \in \theta_\alpha$ and $\nu \in \theta_\beta$ such that $t = (\alpha, \mu) \prec (\beta, \nu) = u$, the order-embedding $\rho_{t, u} : \mu \rightarrow \nu$ induces the map $\hat{\rho}_{t, u} : \mathbb{S}_\mu \rightarrow \mathbb{S}_\nu$. Moreover, it quickly follows from (C6), (C7) and Lemma~\ref{lem:transfer}(b), that $\hat{\rho}_{t, u}[\mathbb{P}_{\alpha, \mu}] \subseteq \mathbb{P}_{\beta, \nu}$ and that $\hat{\rho}_{t, u}:\mathbb{P}_{\alpha, \mu} \rightarrow \mathbb{P}_{\beta, \nu}$ is an $\mathsf{L}_{\delta_\alpha}[A]$-complete embedding.

\begin{lemma}\label{lemma:rho-transfer}
For every $\nu < \omega_2$, letting $u = (\omega_1, \nu)$,
\[
\mathbb{P}_{\omega_1, \nu} = \bigcup_{t \prec u} \hat{\rho}_{t,u}[\mathbb{P}_{\alpha(t), \nu(t)}].
\]
\end{lemma}
\begin{proof}
The inclusion $\supseteq$ clearly holds by our remarks above. Now fix $p \in \mathbb{P}_{\omega_1}$ and $\nu < \omega_2$. By definition of $\mathbb{P}_{\omega_1}$, there exists $\alpha < \omega_1$ and $f \in \mathcal{F}_{\alpha, \omega_1}$ and $\bar{p} \in \mathbb{P}_\alpha$ such that $p = \hat{f}(\bar{p})$. By (P4), there exists $\beta$ with $\alpha < \beta < \omega_1$ and $g \in \mathcal{F}_{\alpha, \beta}$ and $h \in \mathcal{F}_{\beta, \omega_1}$ and $\mu < \theta_\beta$ such that $f = h \circ g$ and $h(\mu) = \nu$. Let $u = (\omega_1, \nu)$ and $t = (\beta, \mu)$, so that $h \upharpoonright \mu = \rho_{t,u}$.  Let $p' = \hat{g}(\bar{p}) \in \mathbb{P}_\beta$. Then,
\[
\pi_\nu[p] = \pi_\nu[\hat{h}(p')] = (\widehat{h \upharpoonright \mu})(\pi_\mu[p']) = \hat{\rho}_{t, u} (\pi_\mu[p']) \in \hat{\rho}_{t, u}[\mathbb{P}_{\beta, \mu}],
\]
where the second equality holds by Lemma~\ref{lem:transfer}(b).
\end{proof}
\begin{corollary}\label{cor:rho-transfer}
For every $\nu < \omega_2$, $\mathbb{P}_{\omega_1, \nu}$ has cardinality at most $\aleph_1$.
\end{corollary}
\begin{proof}
By Lemma~\ref{lemma:rho-transfer} and (C2).
\end{proof}
\begin{corollary}\label{cor:countable-lift}
For every countable $X \subseteq \mathbb{P}_{\omega_1}$ and every countable $J \subseteq \omega_2$, there are
$\alpha < \omega_1$ and $f \in \mathcal{F}_{\alpha, \omega_1}$ such that $X \subseteq \hat{f}[\mathbb{P}_\alpha]$
and $J \subseteq \mathrm{ran}(f)$.
\end{corollary}
\begin{proof}
Fix $\nu < \omega_2$ with $J \subseteq \nu$ and $\mathrm{s}(p) \subseteq \nu$ for every $p \in X$. Hence, we treat $X$ as a subset of $\mathbb{P}_{\omega_1, \nu}$. Let $u = (\omega_1, \nu)$. By Lemmas~\ref{lemma:morasstree} and \ref{lemma:rho-transfer} and
the countability of $X$ and $J$, there exists $t \prec u$ such that
$X \subseteq \hat{\rho}_{t, u}[\mathbb{P}_{\alpha(t), \nu(t)}]$ and
$J \subseteq \mathrm{ran}(\rho_{t, u})$. Then any $f \in \mathcal{F}_{\alpha(t), \omega_1}$ with
$f(\nu(t)) = \nu$ is as desired.
\end{proof}


\begin{theorem}\label{thm:ccc}
$\mathbb{P}_{\omega_1}$ is ccc.
\end{theorem}
\begin{proof}
Suppose otherwise towards a contradiction. Let $X \subseteq \mathbb{P}_{\omega_1}$ be an uncountable maximal antichain. Since, by Corollary~\ref{cor:rho-transfer}, $|\mathbb{P}_{\omega_1, \nu}| \le \aleph_1$ for every $\nu < \omega_2$, we have that $|X| = \aleph_1$.  Pick $\nu < \omega_2$ such that $\mathrm{s}(p) \subseteq \nu$ for every $p \in X$. From now on we consider $X$ to be a subset of $\mathbb{P}_{\omega_1, \nu}$.

For every $\alpha < \omega_1$, let $t_{\alpha}$ be such that $\alpha(t_{\alpha}) = \alpha$ and $t_\alpha \prec u = (\omega_1, \nu)$ and denote $\nu(t_\alpha)$ by $\nu_\alpha$. By Lemma~\ref{lemma:rho-transfer}, for every $p \in X$ we can fix $\alpha_p < \omega_1$ and $\bar{p} \in \mathbb{P}_{\alpha_p, \nu_{\alpha_p}}$ such that 
\[
\hat{\rho}_{t_{\alpha_p}, u}(\bar{p}) = p.
\]

For every $\alpha < \omega_1$, let $X \upharpoonright \alpha$ be the set $\{p \in X : \alpha_p < \alpha\}$. Note that $X \upharpoonright \alpha$ is countable for every $\alpha < \omega_1$. Consider the set
\[
C \coloneqq \{\alpha < \omega_1 : (\hat{\rho}_{t_\alpha, u})^{-1}(X \upharpoonright \alpha) \text{ is predense in } \mathbb{P}_\alpha \}.
\]

\begin{claim}
$C \subseteq \omega_1$ is a club.
\end{claim}
\begin{proof}
First let us prove that $C$ is closed. Fix a limit ordinal $\alpha < \omega_1$ such that $\sup(C \cap \alpha) = \alpha$, towards showing $\alpha \in C$. Fix $q \in \mathbb{P}_\alpha$. Then, by definition of $\mathbb{P}_\alpha$, there exist $\beta < \alpha$, $\bar{q} \in \mathbb{P}_\beta$, $f \in \mathcal{F}_{\beta, \alpha}$  such that $q = \hat{f}(\bar{q})$. By (P2) and (P4), we can fix $\gamma \in C$ with $\beta < \gamma < \alpha$, $g \in \mathcal{F}_{\beta, \gamma}$ and $h \in \mathcal{F}_{\gamma, \alpha}$ such that $f = h \circ g$ and $h(\nu_\gamma) = \nu_\alpha$; in particular, $h \upharpoonright \nu_\gamma = \rho_{t_\gamma, t_\alpha}$. 

Let $q' = \hat{g}(\bar{q}) \in \mathbb{P}_\gamma$. As $\gamma \in C$, there is $r \in \hat{\rho}_{t_\gamma, u}^{-1}(X \upharpoonright \gamma)$ compatible with $q'$ in $\mathbb{P}_\gamma$. Hence, $q = \hat{h}(q')$ is compatible with
\[
\hat{h}(r) = \hat{\rho}_{t_\gamma, t_\alpha}(r) \in \hat{\rho}_{t_\gamma, t_\alpha} [\hat{\rho}_{t_\gamma, u}^{-1}(X \upharpoonright \gamma)] = \hat{\rho}_{t_\alpha, u}^{-1}(X \upharpoonright \gamma) \subseteq \hat{\rho}_{t_\alpha, u}^{-1}(X \upharpoonright \alpha).
\]
Hence, $C$ is closed.

Now let us prove that $C$ is unbounded in $\omega_1$. Fix $\beta < \omega_1$, towards finding $\alpha \in C$ with $\alpha > \beta$. First let $\beta_0 = \beta$ and suppose we have defined $\beta_i$ towards defining $\beta_{i+1}$. Since $\mathbb{P}_{\beta_i}$ is countable and $X$ is a maximal antichain, we can let $\beta_{i+1} > \beta_i$ be such that every element of $\hat{\rho}_{t_{\beta_i}, u}[\mathbb{P}_{\beta_i, \nu_{\beta_i}}]$ is compatible with some element of $X \upharpoonright \beta_{i+1}$. Let $\alpha = \sup_i \beta_i$. We now show that $\alpha \in C$.

Fix $q \in \mathbb{P}_{\alpha, \nu_\alpha}$, towards showing that some element of  $(\hat{\rho}_{t_\alpha, u})^{-1}(X \upharpoonright \alpha)$ is compatible with $q$. There exist $\gamma < \alpha$, $\bar{q} \in \mathbb{P}_\gamma$, $f \in \mathcal{F}_{\gamma, \alpha}$ such that $q = \hat{f}(\bar{q})$. By (P2) and (P4), there are $i \in \omega$ with $\gamma < \beta_i$, $g \in \mathcal{F}_{\gamma, \beta_i}$ and $h \in \mathcal{F}_{\beta_i, \alpha}$ such that $f = h \circ g$ and $h(\nu_{\beta_i}) = \nu_\alpha$. Let $q' = \hat{g}(\bar{q}) \in \mathbb{P}_{\beta_i, \nu_{\beta_i}}$.

Let $g' \in \mathcal{F}_{\beta_i, \beta_{i+1}}$ and $h' \in \mathcal{F}_{\beta_{i+1}, \alpha}$ be such that $h = h' \circ g'$, so that $g'(\nu_{\beta_i}) = \nu_{\beta_{i+1}}$ and $h'(\nu_{\beta_{i+1}}) = \nu_\alpha$. By the way we chose $\beta_{i+1}$, there exists $p \in X$ with $\alpha_p < \beta_{i+1}$ such that $\hat{\rho}_{t_{\beta_i}, u}(q')$ is compatible with $p$ in $\mathbb{P}_{\omega_1}$. Since $\hat{\rho}_{t_{\beta_{i+1}}, u}$ preserves incompatibility and $\hat{\rho}_{t_{\beta_{i+1}}, u} \circ \hat{\rho}_{t_{\beta_{i}}, t_{\beta_{i+1}}} = \hat{\rho}_{t_{\beta_{i}}, u}$, the conditions $r = \hat{\rho}_{t_{\beta_{i+1}}, u}^{-1}(p)$ and $\hat{\rho}_{t_{\beta_{i}}, t_{\beta_{i+1}}}(q')$ are compatible in $\mathbb{P}_{\beta_{i+1}}$. 

Since $ \hat{\rho}_{t_{\beta_{i}}, t_{\beta_{i+1}}}(q') = \hat{g}'(q')$, we have in particular that $\hat{g}'(q')$ and $r$ are compatible in $\mathbb{P}_{\beta_{i+1}}$. Hence, we conclude that condition $q = \hat{h}(q') = (\hat{h}' \circ \hat{g}')(q')$ is compatible with
\[
\hat{\rho}_{t_{\beta_{i+1}}, t_\alpha}(r) = \hat{\rho}_{t_\alpha, u}^{-1}(p) \in \hat{\rho}_{t_\alpha, u}^{-1}(X \upharpoonright \beta_{i+1}) \subseteq \hat{\rho}_{t_\alpha, u}^{-1}(X \upharpoonright \alpha).
\]
Overall,  $\hat{\rho}_{t_\alpha, u}^{-1}(X \upharpoonright \alpha)$ is predense in $\mathbb{P}_\alpha$, and therefore  $\alpha \in C$.
\end{proof}

Now let $Y \subseteq \omega_1$ be the set of all the countable ordinals $\alpha$ such that $\sigma(\alpha) = (\alpha_p, (\hat{\rho}_{t_{\alpha_p}, u})^{-1}(p))$ for some $p \in X$---recall that we picked $\sigma:\omega_1 \rightarrow \mathsf{L}_{\omega_1}[A]$ at the beginning of Section~\ref{sec:construction}. It is easy to see that there exists a club $C' \subseteq \omega_1$ such that, for every $\alpha \in C'$, 
\[
\sigma[Y \cap \alpha] = \big\{(\alpha_p, (\hat{\rho}_{t_{\alpha_p}, u})^{-1}(p)) : p \in X \upharpoonright \alpha\big\}.
\]

By the properties of the diamond sequence, we can fix $\alpha \in C \cap C'$ such that $S_\alpha = Y \cap \alpha$.
Note that 
\[
(\hat{\rho}_{t_\alpha, u})^{-1}(X \upharpoonright \alpha) = \{\hat{\rho}_{t_{\alpha_p}, t_\alpha} \circ (\hat{\rho}_{t_{\alpha_p}, u})^{-1}(p) : p \in X \upharpoonright \alpha\}.
\]
As $\sigma[S_\alpha] \in \mathsf{L}_{\delta_\alpha}[A]$ by definition of $\delta_\alpha$, we conclude that the set $(\hat{\rho}_{t_\alpha, u})^{-1}(X \upharpoonright \alpha)$ also belongs to $\mathsf{L}_{\delta_\alpha}[A]$. Moreover, it is predense in $\mathbb{P}_\alpha$, since $\alpha \in C$.  As the map $\hat{\rho}_{t_\alpha, u}$ is an $\mathsf{L}_{\delta_\alpha}[A]$-complete embedding, we conclude that 
\[
X = \hat{\rho}_{t_\alpha, u}[(\hat{\rho}_{t_\alpha, u})^{-1}(X \upharpoonright \alpha)] = X \upharpoonright \alpha.
\]
In particular, $X$ is countable. Contradiction.
\end{proof}
From now on $G \subseteq \mathbb{P}_{\omega_1}$ is a $\mathsf{V}$-generic filter. We let $\{x_G\} = \bigcap G$. So $x_G \in \mathfrak{C}^{\omega_2}$ is the $\mathbb{P}_{\omega_1}$-generic sequence of reals. It quickly follows from (C5) holding for $\mathbb{P}_{\omega_1}$ that, in $\mathsf{V}[G]$,
\[
G = \{p \in \mathbb{P}_{\omega_1} : x_G \in p\},
\]
and, as such, $\mathsf{V}[G] = \mathsf{V}[x_G]$---recall the discussion in Section~\ref{sec:coding}. Now, for every $\alpha \le \omega_1$, let
\[
\dot{x}_\alpha \coloneqq \big\{(\check{t}, N_{\{t\}}) : t \in (\theta_\alpha \times \omega) \times 2\big\}.
\]
It quickly follows from (C3) and (C5) that $\dot{x}_\alpha$ is a simple $\mathbb{P}_\alpha$-name for an element of $\mathfrak{C}^{\theta_\alpha}$.
Moreover, it is clear that $x_G = \dot{x}_{\omega_1}^G$. The following is immediate from the definitions. Note that $\hat{f}(\dot{x}_\alpha)$ below is the (canonical) action of $\hat{f}$ on the $\mathbb{P}_\alpha$-name $\dot{x}_\alpha$, and as such it is a $\mathbb{P}_\beta$-name.
 
\begin{lemma}\label{lemma:canonicalnames}
For every $\alpha < \beta \le \omega_1$ and $f \in \mathcal{F}_{\alpha, \beta}$, 
\[
\Vdash_{\mathbb{P}_\beta} \hat{f}(\dot{x}_\alpha) = \dot{x}_\beta \circ f.
\]
\end{lemma}

\begin{lemma}\label{lemma:nonch}
In $\mathsf{V}[G]$, the following hold:
\begin{enumerate}[label={\upshape (\arabic*)}]
\item every real belongs to $\mathsf{V}[x_G \upharpoonright \nu]$ for some $\nu < \omega_2$;
\item $x_G(\nu) \notin \mathsf{V}[x_G \upharpoonright \nu]$ for every $\nu < \omega_2$;
\item $2^{\aleph_0} = \aleph_2$.
\end{enumerate}
\end{lemma}
\begin{proof}
(1) Let $y$ be a real in $\mathsf{V}[G]$, and fix a nice $\mathbb{P}_{\omega_1}$-name $\dot{y}$ for $y$. By the ccc, there is $\nu < \omega_2$ (of countable cofinality) such that $\mathrm{s}(p) \subseteq \nu$ for every condition $p \in \mathrm{ran}(\dot{y})$. For every such $p$ we have $p = \pi_\nu^{-1}(\pi_\nu[p])$, and hence $p \in G$ if and only if $x_G \upharpoonright \nu \in \pi_\nu[p]$. Therefore $y \in \mathsf{V}[x_G \upharpoonright \nu]$.

(2) Fix $\nu < \omega_2$. It suffices to show that, for every $\mathbb{P}_{\omega_1,\nu}$-name $\dot{y}$ for a real, the conditions forcing $\dot{x}_{\omega_1}(\nu) \neq \dot{y}$ are dense in $\mathbb{P}_{\omega_1}$. Fix $p \in \mathbb{P}_{\omega_1}$. By ($\ast$) (see Section~\ref{sec:geometric}), there is an $n \in \omega$ such that 
\[
\pi_\nu[p \cap N_{\{((\nu,n),0)\}}] \cap \pi_\nu[p \cap N_{\{((\nu,n),1)\}}] \neq \emptyset.
\]
 By Lemma~\ref{lem:clopen-shadow}, there are clopen $W_0, W_1 \subseteq \mathfrak{C}^\nu$ such that $\pi_\nu[p \cap N_{\{((\nu,n),i)\}}] = \pi_\nu[p] \cap W_i$ for $i = 0,1$. Fix a basic clopen $W \subseteq W_0 \cap W_1$ such that $W \cap \pi_\nu[p]$ is nonempty.  By (C5), the set $\pi_\nu[p] \cap W = \pi_\nu[p \cap \pi_\nu^{-1}(W)]$ belongs to $\mathbb{P}_{\omega_1,\nu}$. So there are $\bar{r} \in \mathbb{P}_{\omega_1,\nu}$ with $\bar{r} \subseteq \pi_\nu[p] \cap W$ and $j \in 2$ such that $\bar{r} \Vdash \dot{y}(n) = j$. As $\bar{r} \subseteq \pi_\nu[p \cap N_{\{((\nu,n),1-j)\}}]$, the condition
\[
q = p \cap N_{\{((\nu,n),1-j)\}} \cap \pi_\nu^{-1}(\bar{r})
\]
belongs to $\mathbb{P}_{\omega_1}$ by (C4) and (C5). Clearly, $q \subseteq p$ and
\[
q \Vdash \dot{x}_{\omega_1}(\nu)(n) = 1-j \neq \dot{y}(n).
\]

(3) Since $\mathsf{CH}$ holds in $\mathsf{V}$, $|\mathbb{P}_{\omega_1}| \le \aleph_2$ and $\mathbb{P}_{\omega_1}$ is ccc, we have $2^{\aleph_0} \le \aleph_2$ in $\mathsf{V}[G]$. The converse inequality follows from the map $\nu \mapsto x_G(\nu)$ being injective by (2).
\end{proof}

\begin{proposition}[Continuous reading of names]\label{prop:continuousreading}
Given $p \in \mathbb{P}_{\omega_1}$ and a $\mathbb{P}_{\omega_1}$-name $\dot{y}$ for an element of $\mathfrak{C}$, there exists $q \subseteq p$ and a continuous function $\varphi: \mathfrak{C}^{\mathrm{s}(q)} \rightarrow \mathfrak{C}$ such that \[
q \Vdash \varphi(\pi_{\mathrm{s}(q)}(\dot{x}_{\omega_1})) = \dot{y}.\]
\end{proposition}
\begin{proof}
We may suppose that $\dot{y}$ is a nice name. Since $\mathbb{P}_{\omega_1}$ is ccc, $\mathrm{ran}(\dot{y}) \subseteq \mathbb{P}_{\omega_1}$ is countable. By Corollary~\ref{cor:countable-lift},  there exists $\alpha < \omega_1$ and $f \in \mathcal{F}_{\alpha, \omega_1}$ and a $\mathbb{P}_\alpha$-name $\dot{\bar{y}}$ and a condition $\bar{p} \in \mathbb{P}_\alpha$ such that $p = \hat{f}(\bar{p})$ and $\dot{y} = \hat{f}(\dot{\bar{y}})$. Since $\dot{\bar{y}} \in H(\aleph_1)$, there exists $\beta < \omega_1$ with $\alpha < \beta$ such that $\dot{\bar{y}} \in \mathsf{L}_{\delta_\beta}[A]$. Let $g \in \mathcal{F}_{\alpha, \beta}$ and $h \in \mathcal{F}_{\beta, \beta+1}$ and $f' \in \mathcal{F}_{\beta+1, \omega_1}$ be such that $f = f' \circ h \circ g$. 

Since $(\hat{f'} \circ \hat{h} \circ \hat{g})(\dot{\bar{y}}) = \dot{y}$ and $\hat{g}(\dot{\bar{y}}) \in \mathsf{L}_{\delta_\beta}[A]$ and $\hat{f}' \circ \hat{h}$ is an  $\mathsf{L}_{\delta_\beta}[A]$-complete embedding from $\mathbb{P}_\beta$ to $\mathbb{P}_{\omega_1}$, we conclude by Lemma~\ref{lemma:Mcomplete} that $\hat{g}(\dot{\bar{y}})$ is a $\mathbb{P}_\beta$-name for a real. Hence, $(\hat{h} \circ \hat{g})(\dot{\bar{y}})$ is a $\hat{\mathbb{P}}_{\beta+1}$-name for a real by Lemma~\ref{lemma:basicemb}, and belongs to $\mathsf{L}_{\delta_\beta}[A]$. Let us denote $(\hat{h} \circ \hat{g})(\dot{\bar{y}})$ by $\dot{y}'$.

For every $m\in\omega$ consider the following family 
\[
D_m = \big\{r \in \hat{\mathbb{P}}_{\beta+1} : r \text{ decides } \dot{y}' \upharpoonright m\big\}.
\]
Clearly, each $D_m$ is an open dense subset of $\hat{\mathbb{P}}_{\beta+1}$ and belongs to $\mathsf{L}_{\delta_\beta}[A]$. 

By Proposition~\ref{prop:Qdense}, there is $q' \in Q_{\beta+1}$ with $q' \subseteq (\hat{h} \circ \hat{g})(\bar{p})$. By (Q2), for every $m \in \omega$ there is a (finite) clopen partition $\mathcal{V}_m$ of $q'$ whose elements are included in some element of $D_m$; we may assume that $\mathcal{V}_{m+1}$ refines $\mathcal{V}_m$ for every $m$, i.e., every element of $\mathcal{V}_{m+1}$ is included in a (unique) element of $\mathcal{V}_m$. Let $\langle \mathcal{V}_m : m\in\omega\rangle$ be the $<_{\mathsf{L}[A]}$-least such chain of clopen partitions of $q'$. 

For $x \in q'$ and $m \in \omega$, let $t_m^x \in {}^m 2$ be the value of $\dot{y}' \upharpoonright m$ decided by the (unique) element of $\mathcal{V}_m$ containing $x$. As $\mathcal{V}_{m+1}$ refines $\mathcal{V}_m$, we have $t^x_m \subseteq t^x_{m+1}$. Then, the map
\begin{align*}
\psi: q' &\longrightarrow \mathfrak{C} \\
x &\longmapsto \bigcup_{m\in\omega} t^x_m
\end{align*}
is well defined and continuous. We can continuously extend  the domain $\psi$ to $\mathfrak{C}^{\theta_{\beta+1}}$.\footnote{For a countable set $I$, every nonempty closed subset of $\mathfrak{C}^I$ is a retract of
$\mathfrak{C}^I$ \cite[Theorem~7.3]{MR1321597}.} Then,
\[
q' \Vdash_{\mathbb{P}_{\beta+1}} \psi(\dot{x}_{\beta+1}) = \dot{y}',
\]
since $\hat{\mathbb{P}}_{\beta+1}$ is an $\mathsf{L}_{\delta_\beta}[A]$-complete subforcing of $\mathbb{P}_{\beta+1}$ by Proposition~\ref{prop:hat-complete}. 
Moreover, note that $\psi$ belongs to $\mathsf{L}_{\delta_{\beta+1}}[A]$ since $q' \in \mathsf{L}_{\delta_{\beta+1}}[A]$ by Remark~\ref{rmk:Q} and, by its definition, the sequence $\langle \mathcal{V}_m : m\in\omega\rangle$ also belongs to $\mathsf{L}_{\delta_{\beta+1}}[A]$.  Since $\hat{f}'$ is an $\mathsf{L}_{\delta_{\beta+1}}[A]$-complete embedding, we have, by Lemma~\ref{lemma:Mcomplete},
\[
\hat{f}'(q') \Vdash_{\mathbb{P}_{\omega_1}} \psi(\hat{f}'(\dot{x}_{\beta+1}))  = \hat{f}'(\dot{y}').
\]
Since $\hat{f}'(\dot{y}') = \dot{y}$, we obtain by Lemma~\ref{lemma:canonicalnames}
\[
\hat{f}'(q') \Vdash_{\mathbb{P}_{\omega_1}} (\psi \circ (f'_\star)^{-1})(\pi_{\mathrm{ran}(f')}(\dot{x}_{\omega_1}))  = \dot{y}.
\]
Then $q = \hat{f}'(q')$ and $\varphi = \psi \circ (f'_\star)^{-1}$ satisfy the desired properties---note that $\mathrm{s}(q) = \mathrm{ran}(f')$ by Lemma~\ref{lemma:fullsupport}.
\end{proof}

The next proposition is crucial in proving that the real $\mathsf{V}$-degrees are well-ordered in $\mathsf{V}[G]$. 

\begin{proposition}\label{prop:injectivity}
Let $p \in \mathbb{P}_{\omega_1}$, let $I \subseteq \omega_2$ be countable, and let $\varphi : \mathfrak{C}^I \to \mathfrak{C}$ be continuous. Then there are $q \in \mathbb{P}_{\omega_1}$ with $q \subseteq p$ and $I \subseteq \mathrm{s}(q)$, an ordinal $\nu < \omega_2$ and a continuous function $\psi : \mathfrak{C}^{\mathrm{s}(q) \cap \nu} \rightarrow \mathfrak{C}$ such that 
\begin{enumerate}[label={\upshape (\arabic*)}]
\item $\psi \upharpoonright \pi_{\mathrm{s}(q) \cap \nu}[q]$ is injective, and
\item for every $x \in q$, $(\psi \circ \pi_{\mathrm{s}(q) \cap \nu})(x) = (\varphi \circ \pi_I)(x)$.
\end{enumerate}
\end{proposition}
\begin{proof}
Let $\nu < \omega_2$ be the least ordinal such that there is $r \in \mathbb{P}_{\omega_1}$ with $r \subseteq p$ such that, for every $x, y \in r$ 
\[
\pi_{\nu}(x) = \pi_{\nu}(y) \Longrightarrow (\varphi \circ \pi_I)(x) = (\varphi \circ \pi_I)(y).
\]
Fix $r \subseteq p$ witnessing that $\nu$ satisfies the above property.

By Corollary~\ref{cor:countable-lift}, we can fix $\alpha < \omega_1$ and $\bar{r} \in \mathbb{P}_\alpha$ and $f \in \mathcal{F}_{\alpha, \omega_1}$ such that $\hat{f}(\bar{r}) = r$ and $I \cup \{\nu\} \subseteq \mathrm{ran}(f)$. Let $\bar{I} = f^{-1}(I)$ and let $\bar{\nu} < \theta_\alpha$ be such that $f(\bar{\nu}) = \nu$. Let also $\bar{\varphi} = \varphi \circ (f \upharpoonright \bar{I})_\star: \mathfrak{C}^{\bar{I}} \rightarrow \mathfrak{C}$. Then, $\bar{\varphi}$ is continuous, and therefore there exists $\beta < \omega_1$ with $\alpha < \beta$ such that $\bar{I}, \bar{\varphi} \in \mathsf{L}_{\delta_\beta}[A]$.

Fix $g \in \mathcal{F}_{\alpha, \beta+1}$, $h \in \mathcal{F}_{\beta+1, \omega_1}$  such that $f = h \circ g$. Then, the map 
\[
\varphi' = \bar{\varphi} \circ (g \upharpoonright \bar{I})^{-1}_\star : \mathfrak{C}^{g[\bar{I}]} \rightarrow \mathfrak{C}
\]
 belongs to $\mathsf{L}_{\delta_\beta}[A]$.  Denote $g[\bar{I}]$, $g(\bar{\nu})$ and $\hat{g}(\bar{r})$ by $I'$, $\nu'$ and $r'$, respectively.

\begin{claim}\label{claim:injectivity}
There are no $\mu < \nu'$ and $q \in \hat{\mathbb{P}}_{\beta+1}$ with $q \subseteq r'$ such that, for every $x,y \in q$,
\[
\pi_\mu(x) = \pi_\mu(y) \Longrightarrow (\varphi' \circ \pi_{I'})(x) = (\varphi' \circ \pi_{I'})(y).
\]
\end{claim}
\begin{proof}
Suppose otherwise towards a contradiction and let $\mu < \nu'$ and $q$ be witnesses. Since $\hat{h}(r') = r$, we have that $\hat{h}(q) \subseteq r \subseteq p$. Pick $x,y \in \hat{h}(q)$ with $\pi_{h(\mu)}(x) = \pi_{h(\mu)}(y)$. Then, by Lemma~\ref{lem:transfer}, if we let $x' = x \circ h$ and $y' = y \circ h$, we have  $\pi_\mu(x') = \pi_\mu(y')$ and $x',y' \in q$. By our absurd assumption, this implies $(\varphi' \circ \pi_{I'})(x') = (\varphi' \circ \pi_{I'})(y')$. However, the following holds for every $w \in \mathfrak{C}^{\omega_2}$,
\begin{equation}\label{eq:injectivity}
\begin{split}
(\varphi' \circ \pi_{I'})(w \circ h) &= (\varphi \circ (f \upharpoonright \bar{I})_\star \circ (g \upharpoonright \bar{I})^{-1}_\star \circ \pi_{g[\bar{I}]})(w \circ h)\\
&= (\varphi \circ (f \upharpoonright \bar{I})_\star \circ (g \upharpoonright \bar{I})^{-1}_\star)(w \circ (h \upharpoonright g[\bar{I}]))\\
&= (\varphi \circ (f \upharpoonright \bar{I})_\star)(w \circ h \circ (g \upharpoonright \bar{I}))\\
&= (\varphi \circ (f \upharpoonright \bar{I})_\star)(w \circ (f \upharpoonright \bar{I}))\\
&= (\varphi \circ \pi_I)(w).
\end{split}
\end{equation}
In particular, we conclude that $(\varphi \circ \pi_I)(x) = (\varphi \circ \pi_I)(y)$. Since $h(\mu) < h(\nu') = \nu$, we have contradicted the minimality of $\nu$.
\end{proof}
Note that $\varphi' \circ \pi_{I'} \in \mathsf{L}_{\delta_\beta}[A]$ since both $\bar{\varphi}$ and $\bar{I}$ belong to $\mathsf{L}_{\delta_\beta}[A]$. Moreover, let $x, y \in r'$ be such that $\pi_{\nu'}(x) = \pi_{\nu'}(y)$, and let $\tilde{x}, \tilde{y} \in \mathfrak{C}^{\omega_2}$ be such that $\tilde{x} \circ h = x$, $\tilde{y} \circ h = y$, and $\tilde{x}$ and $\tilde{y}$ agree outside $\mathrm{ran}(h)$. Then $\tilde{x}, \tilde{y} \in \hat{h}(r') = r$ and, as $h(\nu') = \nu$, $\pi_\nu(\tilde{x}) = \pi_\nu(\tilde{y})$. Hence, by the choice of $r$ and by \eqref{eq:injectivity},
\[
(\varphi' \circ \pi_{I'})(x) = (\varphi \circ \pi_I)(\tilde{x}) = (\varphi \circ \pi_I)(\tilde{y}) = (\varphi' \circ \pi_{I'})(y).
\]
Together with Claim~\ref{claim:injectivity}, this shows that $\nu'$ is the ordinal $\nu_{\varphi' \circ \pi_{I'}}$ as defined in (Q5) for $r'$ and $\varphi' \circ \pi_{I'}$. Therefore, by (Q5), there is $q' \in Q_{\beta+1}$ with $q' \subseteq r'$ such that, for every $x,y \in q'$,
\[
(\varphi' \circ \pi_{I'})(x) = (\varphi' \circ \pi_{I'})(y) \iff \pi_{\nu'}(x) = \pi_{\nu'}(y).
\]
Let $\psi':\mathfrak{C}^{\nu'} \rightarrow \mathfrak{C}$ be continuous such that, for every $x \in q'$, $\psi'(x \upharpoonright \nu') = (\varphi' \circ \pi_{I'})(x)$. In particular, $\psi' \upharpoonright \pi_{\nu'}[q']$ is injective. Now let $q = \hat{h}(q')$ and let $\psi: \mathfrak{C}^{h[\nu']} \rightarrow \mathfrak{C}$ be defined by $x \mapsto \psi'((x \circ h) \upharpoonright \nu')$. Note that, by Lemma~\ref{lemma:fullsupport}, $h[\nu'] = \mathrm{s}(q) \cap h(\nu') = \mathrm{s}(q) \cap \nu$.

Now we are left to prove that $\nu$, $q$, and $\psi$ satisfy the desired properties. Property (1) directly follows from $\psi' \upharpoonright \pi_{\nu'}[q']$ being injective. Property (2) directly follows from our definition of $\psi'$ and from \eqref{eq:injectivity}.
\end{proof}

\begin{lemma}\label{lemma:minimality}
Given $x_0, x_1 \in \mathfrak{C}$ in $\mathsf{V}[G]$ and $\eta_0 \le \eta_1 < \omega_2$ such that, for $i = 0,1$,
\[
x_i \in \mathsf{V}[x_G \upharpoonright \eta_i] \setminus \bigcup_{\mu < \eta_i}\mathsf{V}[x_G \upharpoonright \mu],
\]
there exists a continuous function $\varphi: \mathfrak{C} \rightarrow \mathfrak{C}$ in $\mathsf{V}$ such that $x_0  = \varphi(x_1)$.
\end{lemma}
\begin{proof}
By Proposition~\ref{prop:continuousreading}, there is a countable $I_0 \subseteq \omega_2$, and a continuous $\varphi_0:\mathfrak{C}^{I_0} \rightarrow \mathfrak{C}$ in $\mathsf{V}$ such that $(\varphi_0 \circ \pi_{I_0})(x_G) = x_0$. We can assume without loss of generality that $\eta_0 \in I_0$. Let $\nu_0 < \omega_2$ and $q_0 \in G$ and $\psi_0$ witness Proposition~\ref{prop:injectivity} for $I_0$ and $\varphi_0$. We now show that $\nu_0 = \eta_0$. 

First note that $\nu_0 \ge \eta_0$, as we have
\[
x_0 = (\varphi_0 \circ \pi_{I_0})(x_G) = (\psi_0 \circ \pi_{\mathrm{s}(q_0) \cap \nu_0})(x_G) \in \mathsf{V}[x_G \upharpoonright \nu_0].
\]
 Moreover, if we had $\nu_0 > \eta_0$, then $\eta_0 \in I_0 \cap \nu_0 \subseteq \mathrm{s}(q_0) \cap \nu_0$ and hence \[
x_G(\eta_0) = ((\psi_0 \upharpoonright \pi_{\mathrm{s}(q_0) \cap \nu_0}[q_0])^{-1}(x_0))(\eta_0) \in \mathsf{V}[x_0] \subseteq \mathsf{V}[x_G \upharpoonright \eta_0],
\]
against Lemma~\ref{lemma:nonch}(2). Hence, $\nu_0 = \eta_0$.
 
Now apply again Proposition~\ref{prop:continuousreading} and fix a countable $I_1 \subseteq \omega_2$ and $\varphi_1:\mathfrak{C}^{I_1} \rightarrow \mathfrak{C}$ in $\mathsf{V}$ such that $x_1 = (\varphi_1 \circ \pi_{I_1})(x_G)$. We can assume without loss of generality that $\{\eta_1\} \cup \mathrm{s}(q_0) \subseteq I_1$.  Let $\nu_1 < \omega_2$, $q_1 \in G$, and $\psi_1$ witness Proposition~\ref{prop:injectivity} for $I_1$ and $\varphi_1$. As in the previous paragraph, we have $\nu_1 = \eta_1$.
 
Let $\varphi : \mathfrak{C} \rightarrow \mathfrak{C}$ be a continuous extension in the ground model of the map 
\[
\psi_0 \circ \pi_{\mathrm{s}(q_0) \cap \nu_0} \circ (\psi_1 \upharpoonright \pi_{\mathrm{s}(q_1) \cap \nu_1}[q_1])^{-1}: (\psi_1 \circ \pi_{\mathrm{s}(q_1) \cap \nu_1})[q_1] \rightarrow \mathfrak{C}.
\]
Then, $\varphi$ belongs to the ground model and $\varphi(x_1) = x_0$.
\end{proof}

\begin{corollary}\label{cor:wellorder}
In $\mathsf{V}[G]$, the $\mathsf{V}$-real degrees are well-ordered.
\end{corollary}
\begin{proof}
Note that, given $x_0, x_1 \in \mathfrak{C}$ as in the statement of Lemma~\ref{lemma:minimality}, $x_0 \le_\mathsf{V} x_1$, since there exists a continuous map $\varphi: \mathfrak{C} \rightarrow \mathfrak{C}$ in $\mathsf{V}$ with $x_0 = \varphi(x_1)$. Therefore, the map that associates to each real $x \in \mathfrak{C}$ in $\mathsf{V}[G]$ the unique ordinal $\eta < \omega_2$ such that 
\[
x \in \mathsf{V}[x_G \upharpoonright \eta] \setminus \bigcup_{\mu < \eta}\mathsf{V}[x_G \upharpoonright \mu],
\]
is an order-embedding from the preorder $(\mathfrak{C}, \le_\mathsf{V})$ to $\omega_2$. In particular, the range of this embedding is $E^{\omega_2}_{\le \omega} = \{\nu < \omega_2 : \mathrm{cof}(\nu) \le \omega\}$.
\end{proof}

\subsection{Defining the transversal}
Two problems need to be addressed in order to define a transversal for the equivalence relation $\equiv_\mathsf{V}$ over $\mathsf{V}[G]$---recall that $x \equiv_\mathsf{V} y$ if $x \in \mathsf{V}[y]$ and $y \in \mathsf{V}[x]$. The first natural step is to ask whether the set $\{x_G(\nu) : \nu < \omega_2\}$ of the $\mathbb{P}_{\omega_1}$-generic reals is definable in $\langle H(\aleph_1), \in, A\rangle$. But even if we  managed to answer this question in the affirmative, we would not be done, as the degrees of these reals do not exhaust the real $\mathsf{V}$-degrees of $\mathsf{V}[G]$: the degrees that are left out are those of the form $[\bigoplus_{n\in\omega} x_G(\nu_n)]_\mathsf{V}$, where $\{\nu_n : n\in\omega\}$ is a cofinal subset of some $\nu < \omega_2$ of cofinality $\omega$. Hence, in order to define a transversal for $\equiv_\mathsf{V}$ in $\langle H(\aleph_1), \in, A\rangle$, we need also to define, in a sufficiently canonical way, a ladder system over $E^{\omega_2}_\omega$, i.e., a sequence $\langle C_\nu : \nu < \omega_2 \text{ and } \mathrm{cof}(\nu) = \omega\rangle$ such that every $C_\nu$ is a countable cofinal subset of $\nu$. In what follows, we deal with both issues at once, with our underlying morass $\mathfrak{M}$ providing the required ladder system.

We employ the following terminology and notations from \cite{MR2731169}. Fix a recursive bijection $\langle\!\langle \cdot, \cdot \rangle\!\rangle : \omega\times \omega \rightarrow \omega$. For every real $x \in \mathfrak{C}$ and $n\in\omega$, let $(x)_n \in \mathfrak{C}$ be such that $(x)_n(k) = x(\langle\!\langle n, k\rangle\!\rangle)$. Moreover, for every such $x$, let
\[
E_x = \big\{(m, n) : x(\langle\!\langle m, n \rangle\!\rangle) = 1\big\}
\quad \text{and} \quad
D_x = \{n \in \omega : (n,n) \in E_x\}.
\]
If $E_x \subseteq D_x \times D_x$ is a (reflexive) well-order of $D_x$ of order-type $\alpha < \omega_1$, we let $c_x \colon D_x \to \alpha$ be the order-isomorphism between $(D_x, E_x)$ and $(\alpha, \le)$, and we denote $\alpha$ by $\lVert x \rVert$.

Now, for every $\nu < \omega_2$ with $\mathrm{cof}(\nu) \le \omega$, there exists $\alpha < \omega_1$ and  $\bar{\nu} < \theta_\alpha$ such that, for some map $f \in \mathcal{F}_{\alpha, \omega_1}$, $f(\bar{\nu}) = \ssup(f[\bar{\nu}]) = \nu$. Let $\alpha_\nu$ be the least such $\alpha$, with witness $\bar{\nu} < \theta_{\alpha_\nu}$ and $f_\nu \in \mathcal{F}_{\alpha_\nu, \omega_1}$. Let $l_\nu = (\alpha_\nu, \bar{\nu})$ and $u_\nu = (\omega_1, \nu)$. Clearly, $l_\nu \prec u_\nu$. Let also $o_\nu$ be the $<_{\mathsf{L}[A]}$-least $o \in \mathfrak{C}$ such that $E_o$ is a well-order of $D_o$ and $\lVert o\rVert = \bar{\nu}$. Finally, let $t_\nu$ be the real $t \in \mathfrak{C}$ such that $(t)_0 = o_\nu$ and, for every $n \in \omega$,
\[
(t)_{n+1} =
\begin{cases}
(x_G \circ \rho_{l_\nu, u_\nu} \circ c_{o_\nu})(n) & \text{if } n \in D_{o_\nu},\\
\bar{0} & \text{otherwise},
\end{cases}
\]
where $\bar{0}$ is the constant zero sequence.
Note that, for every $\nu < \omega_2$ with $\mathrm{cof}(\nu) \le \omega$, the (countable) set $ \{\rho_{l_\nu, u_\nu} \circ c_{o_\nu}(n) : n \in D_{o_\nu}\}$ is cofinal in $\nu$. Moreover, note that 
\[
t_\nu \equiv_\mathsf{V} \bigoplus_{n\in D_{o_\nu}} (x_G \circ \rho_{l_\nu, u_\nu} \circ c_{o_\nu})(n).
\] 

We are ready to define the transversal for $\equiv_\mathsf{V}$ as
\[
\mathbf{T} \coloneqq \big\{t_\nu : \nu < \omega_2 \text{ and } \mathrm{cof}(\nu)\le \omega\big\}.
\]
The fact that $\mathbf{T}$ is a transversal follows quickly from our remarks above and from Lemma~\ref{lemma:minimality}. Of course, the definition of $\mathbf{T}$ we gave above takes place in $H(\aleph_3)$, so we need to prove that, in $\mathsf{V}[G]$, the set $\mathbf{T}$ is definable over $\langle H(\aleph_1), \in, A\rangle$. Theorem~\ref{thm:mainT} does all the work. It may be useful for the reader to compare it with \cite[Lemma 7]{MR306002} or \cite[Lemma 28.5]{MR1940513}.

\begin{lemma}\label{lemma:lowerindex}
For every $\nu < \omega_2$ with $\mathrm{cof}(\nu) \le \omega$, $\alpha_\nu$ is the least $\alpha < \omega_1$ such that $\bar{\nu} < \theta_\alpha.$
\end{lemma}
\begin{proof}
Let $\alpha$ be the least countable ordinal such that $\bar{\nu} < \theta_\alpha$. Clearly, $\alpha \le \alpha_\nu$. If we had $\alpha < \alpha_\nu$, then the map $g = f_\nu \circ (\mathrm{id} \upharpoonright \theta_\alpha)$ would belong to $\mathcal{F}_{\alpha, \omega_1}$ by (P2), since $\mathrm{id} \upharpoonright \theta_\alpha \in \mathcal{F}_{\alpha, \alpha_\nu}$ by Lemma~\ref{lemma:morassidentity}. Moreover, we would have $g(\bar{\nu}) = f_\nu(\bar{\nu}) = \ssup (f_\nu[\bar{\nu}]) = \ssup (g[\bar{\nu}]) = \nu$, against the minimality of $\alpha_\nu$.  
\end{proof}

\begin{theorem}\label{thm:mainT}
In $\mathsf{V}[G]$, for every $x \in \mathfrak{C}$, $x \in \mathbf{T}$ if and only if:
\begin{enumerate}[label={\upshape (\arabic*)}]
\item $E_{(x)_0}$ is a well-order on $D_{(x)_0}$ and $(x)_{n+1} = \bar{0}$ for every $n\not\in D_{(x)_0}$; let $\mu = \lVert (x)_0 \rVert$,
\item $(x)_0$ is the $<_{\mathsf{L}[A]}$-least  $o \in \mathfrak{C} \cap \mathsf{V}$ such that $E_{o}$ is a well-order of $D_o$ with $\lVert o \rVert = \mu$,
\end{enumerate}
and, letting $\alpha_x$ be the least $\alpha < \omega_1$ such that $\mu < \theta_\alpha$,
\begin{enumerate}[label={\upshape (\arabic*)}, start=3]
\item  for every $\beta < \alpha_x$ and every $f \in \mathcal{F}_{\beta,\alpha_x}$, if $\mu \in f[\theta_\beta]$, then $\ssup(f[\theta_\beta] \cap \mu) < \mu$,
\item for every $\beta < \omega_1$ with $\alpha_x \le \beta$, there exists $f \in \mathcal{F}_{\alpha_x, \beta+1}$ and $q \in Q_{\beta+1}$ and $y\in q$ such that, for every $n\in D_{(x)_0}$, $(x)_{n+1} = (y  \circ f \circ c_{(x)_0})(n)$.
\end{enumerate}
\end{theorem}
\begin{proof}
Fix $\nu < \omega_2$ with $\mathrm{cof}(\nu) \le \omega$ towards showing that $x = t_\nu$ satisfies (1)--(4). The fact that $x$ satisfies (1)--(3) follows directly from the definition of $t_\nu$ and the fact that $\alpha_x = \alpha_\nu$ by Lemma~\ref{lemma:lowerindex}. So it remains to show that for every $\beta < \omega_1$ with $\alpha_\nu \le \beta$ there exists $f \in \mathcal{F}_{\alpha_\nu, \beta+1}$ and $q \in Q_{\beta+1}$ and $y \in q$ witnessing (4). Fix such a $\beta$.

Let $g \in \mathcal{F}_{\alpha_\nu, \beta+1}$ and $h\in\mathcal{F}_{\beta+1, \omega_1}$ be such that $f_\nu = h \circ g$. Since $Q_{\beta+1}$ is dense in $\mathbb{P}_{\beta+1}$ by Proposition~\ref{prop:Qdense} and belongs to $\mathsf{L}_{\delta_{\beta+1}}[A]$ (see Remark~\ref{rmk:Q}), we conclude by (C7) that $\hat{h}[Q_{\beta+1}]$ is predense in $\mathbb{P}_{\omega_1}$. Hence, there exists $q \in Q_{\beta+1}$ with $\hat{h}(q) \in G$. Let $y = x_G \circ h \in q$. Then, for every $n \in D_{o_\nu}$,
\begin{align*}
(x)_{n+1} &= (x_G \circ f_\nu \circ c_{(x)_0})(n)\\&= (y \circ g \circ c_{(x)_0})(n).
\end{align*}
Hence, the chosen $g$ and $q$ and $y$ witness (4) for $\beta$.

Now fix $x \not\in \mathbf{T}$ and suppose that $x$ satisfies (1)--(3). Denote $\lVert (x)_0\rVert$ by $\mu$. We now need to show that there exists $\beta < \omega_1$ with $\alpha_x \le \beta$ such that (4) fails for $\beta$. 

By Proposition~\ref{prop:continuousreading}, there are a $\mathbb{P}_{\omega_1}$-name $\dot{x}$ with $\dot{x}^G = x$, a maximal antichain $X \subseteq \mathbb{P}_{\omega_1}$ and a family $\{\psi_p : p\in X\}$ of continuous maps in $\mathsf{V}$ such that, for every $p \in X$:
\begin{enumerate}[label=(\alph*)]
\item $\psi_p\colon \mathfrak{C}^{\mathrm{s}(p)} \rightarrow \mathfrak{C}$,
\item $p \Vdash_{\mathbb{P}_{\omega_1}} \dot{x} = (\psi_p \circ \pi_{\mathrm{s}(p)})(\dot{x}_{\omega_1})$,
\item $p \Vdash_{\mathbb{P}_{\omega_1}} \dot{x} \not\in \dot{\mathbf{T}}$,
\end{enumerate}
where $\dot{\mathbf{T}}$ is the canonical $\mathbb{P}_{\omega_1}$-name for the set $\mathbf{T}$. 

Since $\mathbb{P}_{\omega_1}$ is ccc, $X$ is countable, and therefore, by Corollary~\ref{cor:countable-lift}, we can fix $\alpha < \omega_1$ and $f \in \mathcal{F}_{\alpha, \omega_1}$ such that $X \subseteq \hat{f}[\mathbb{P}_\alpha]$. For every $p \in X$, let $\bar{p} \in \mathbb{P}_\alpha$ be such that $p = \hat{f}(\bar{p})$ and let $\bar{X} = \hat{f}^{-1}(X)$. Moreover, let $\bar{\psi}_p = \psi_p \circ \pi_{\mathrm{s}(p)} \circ f_\star$. 

Now let $\beta < \omega_1$ with $\beta \ge \max(\alpha, \alpha_x)$ be such that $\bar{X}, (x)_0  \in \mathsf{L}_{\delta_\beta}[A]$, $\{\bar{\psi}_p : p \in X\} \subseteq \mathsf{L}_{\delta_\beta}[A]$. We claim that $\beta$ fails to satisfy (4).

Let $g \in \mathcal{F}_{\alpha, \beta+1}$ and $h \in \mathcal{F}_{\beta+1, \omega_1}$ be such that $f = h \circ g$. For every $p \in X$, let  $p' = \hat{g}(\bar{p})$ and define $\psi_p': \mathfrak{C}^{\theta_{\beta+1}} \rightarrow \mathfrak{C}$ by $\psi'_p(y) = \bar{\psi}_p(y \circ g)$ for every $y \in \mathfrak{C}^{\theta_{\beta+1}}$.  

For every $k \in \mathcal{F}_{\alpha_x, \beta+1}$, let $\chi_{k} : \mathfrak{C}^{\theta_{\beta+1}} \rightarrow \mathfrak{C}$ be the (continuous) map that associates to each $y \in \mathfrak{C}^{\theta_{\beta+1}}$ the real $\chi_{k}(y)$ satisfying
\[
(\chi_{k}(y))_0 = (x)_0 \text{ and } (\chi_{k}(y))_{n+1} = \begin{cases}
(y \circ k \circ c_{(x)_0 })(n) & \text{if } n \in D_{(x)_0},\\
\bar{0} & \text{otherwise}.
\end{cases}
\]
\begin{claim}
For every $p \in X$ and every $q \in \hat{\mathbb{P}}_{\beta+1}$ with $q \subseteq p'$ and every $k \in \mathcal{F}_{\alpha_x, \beta+1}$, $\psi'_p \upharpoonright q \neq \chi_{k} \upharpoonright q.$
\end{claim}
\begin{proof}
Suppose otherwise towards a contradiction and let $p,q,k$ be the witnesses. Note that 
\begin{equation}\label{eq:final1}
\begin{split}
\psi_p' \circ h_\star^{-1} \circ \pi_{h[\theta_{\beta+1}]} &= \psi_p \circ \pi_{\mathrm{s}(p) } \circ f_\star \circ g^{-1}_\star \circ \pi_{g[\theta_\alpha]} \circ h^{-1}_\star \circ \pi_{h[\theta_{\beta+1}]}\\&= \psi_p \circ \pi_{\mathrm{s}(p)} \circ \pi_{f[\theta_\alpha]} \\&= \psi_p \circ \pi_{\mathrm{s}(p)}.
\end{split}
\end{equation}
Then,
\begin{equation}\label{eq:final-a}
\hat{h}(q) \Vdash_{\mathbb{P}_{\omega_1}} (\psi_p \circ \pi_{\mathrm{s}(p)})(\dot{x}_{\omega_1}) = (\chi_{k} \circ h_\star^{-1} \circ \pi_{h[\theta_{\beta+1}]})(\dot{x}_{\omega_1}).
\end{equation}

By Lemma~\ref{lemma:morassidentity}, applied to $h \circ k \in \mathcal{F}_{\alpha_x, \omega_1}$ and $\mu$, there is $f^* \in \mathcal{F}_{\alpha_x, \omega_1}$ such that $f^* \upharpoonright \mu = (h \circ k) \upharpoonright \mu$ and $f^*(\mu) = \ssup((h \circ k)[\mu])$. Let $\nu^* = f^*(\mu)$, and note that $\mathrm{cof}(\nu^*) \le \omega$. Since, by hypothesis, $x$ satisfies clause (3), we have $\alpha_{\nu^*} = \alpha_x$. Indeed, if we had some $\alpha' < \alpha_x$ and $g_0 \in \mathcal{F}_{\alpha', \omega_1}$ and $\zeta < \theta_{\alpha'}$ with $g_0(\zeta)= \ssup(g_0[\zeta])= \nu^*$, then we could write $g_0 = g_1 \circ g_2$  with $g_2 \in \mathcal{F}_{\alpha', \alpha_x}$ by (P2); hence $g_2(\zeta) = \ssup(g_2[\zeta]) = \mu$ by Lemma~\ref{lemma:morasstree}(1), against clause (3) for $x$.

Hence $\overline{\nu^*} = \mu$ and $\rho_{l_{\nu^*}, u_{\nu^*}} = (h \circ k) \upharpoonright \mu$, so that
\begin{equation}\label{eq:final-b}
\Vdash_{\mathbb{P}_{\omega_1}} (\chi_{k} \circ h_\star^{-1} \circ \pi_{h[\theta_{\beta+1}]})(\dot{x}_{\omega_1}) = \dot{t}_{\nu^*} \in \dot{\mathbf{T}},
\end{equation}
where $\dot{t}_{\nu^*}$ is the canonical $\mathbb{P}_{\omega_1}$-name for $t_{\nu^*}$.
As $\hat{h}(q) \subseteq \hat{h}(p') = p$, we have 
\[
\hat{h}(q) \Vdash _{\mathbb{P}_{\omega_1}}\dot{x} = (\psi_p \circ \pi_{\mathrm{s}(p)})(\dot{x}_{\omega_1}).
\] 
By \eqref{eq:final-a} and \eqref{eq:final-b}, we conclude that $\hat{h}(q) \Vdash \dot{x} \in \dot{\mathbf{T}}$, which is a contradiction, as $\hat{h}(q) \subseteq p$ and $p \Vdash \dot{x} \not\in \dot{\mathbf{T}}$.
\end{proof}

Let $p \in X$ and $k \in \mathcal{F}_{\alpha_x, \beta+1}$. Then, $\psi'_p, \chi_{k} \in \mathsf{L}_{\delta_\beta}[A]$. Moreover, for every $y, y' \in \mathfrak{C}^{\theta_{\beta+1}}$, we have $\chi_{k}(y) = \chi_{k}(y')$ if and only if $\pi_{k[\mu]}(y) = \pi_{k[\mu]}(y')$. Hence, by the previous claim, we can apply (Q6) with $r_0 = p'$, $r_1 = \mathfrak{C}^{\theta_{\beta+1}}$, $\varphi_0 = \psi'_p$, $\varphi_1 = \chi_{k}$ and $I = k[\mu]$. Overall, we obtain that, for every $q_0, q_1 \in Q_{\beta+1}$, every $p \in X$ and every $k \in \mathcal{F}_{\alpha_x, \beta+1}$,
\begin{equation}\label{eq:final2}
\psi_p'[q_0 \cap p'] \cap  \chi_{k}[q_1] = \emptyset.
\end{equation}
We are left to prove that for every $k \in \mathcal{F}_{\alpha_x, \beta+1}$ and every $q \in Q_{\beta+1}$, $x \not\in \chi_{k}[q]$.

Since, as we already noted, $Q_{\beta+1}$ belongs to $\mathsf{L}_{\delta_{\beta+1}}[A]$, and it is dense in $\mathbb{P}_{\beta+1}$ by Proposition~\ref{prop:Qdense}, the set $\hat{h}[Q_{\beta+1}]$ is predense in $\mathbb{P}_{\omega_1}$ by (C7), and so we can fix $\tilde{q} \in Q_{\beta+1}$ with $\hat{h}(\tilde{q}) \in G$. Fix also $p \in X \cap G$. In particular, $x_G \in p \cap \hat{h}(\tilde{q})$ or, equivalently, $x_G \circ h \in p' \cap \tilde{q}$. Moreover, since $p \in G$, we have, by \eqref{eq:final1}, $x = \psi_p'(x_G \circ h)$. By \eqref{eq:final2}, for every $q_1 \in Q_{\beta+1}$ and $k\in\mathcal{F}_{\alpha_x, \beta+1}$, $x \not\in \chi_{k}[q_1]$, as we wanted to show.
\end{proof}

\begin{corollary}\label{cor:definability}
In $\mathsf{V}[G]$, the set $\mathbf{T}$ is $\Pi_1$ over $\langle H(\aleph_1), \in ,A\rangle$.
\end{corollary}
\begin{proof}
Note that, by choice of $A \subseteq \omega_1$, $\overline{\mathfrak{M}} $ is $\Delta_1$ over $\langle \mathsf{L}_{\omega_1}[A], \in, A\rangle$. Moreover, by construction, $\langle \mathbb{P}_\alpha : \alpha < \omega_1\rangle$ and $\langle Q_{\alpha+1} : \alpha < \omega_1\rangle$ are also $\Delta_1$-definable over $\langle \mathsf{L}_{\omega_1}[A], \in, A\rangle$. Since $\omega_1^\mathsf{V} = \omega_1^{\mathsf{V}[G]}$, they are $\Delta_1$-definable over $\langle H(\aleph_1), \in, A\rangle$ in $\mathsf{V}[G]$. We show that, in $\mathsf{V}[G]$, clauses (1)--(4) of Theorem~\ref{thm:mainT} are $\Pi_1$ over $\langle H(\aleph_1), \in, A\rangle$. 

Clause (1) is clearly $\Delta_1$. Clauses (2) and (3) are also easily seen to be $\Delta_1$. We are left to prove that clause (4) is $\Pi_1$.

For fixed $\beta$, $f$ and $q$, let $e = f \circ c_{(x)_0} \colon D_{(x)_0} \to \theta_{\beta+1}$, which is clearly $\Delta_1(x, f)$. The statement ``there is $y \in q$ such that $(x)_{n+1} = (y \circ e)(n)$ for every $n \in D_{(x)_0}$'' is $\Sigma^1_1(x,e,q)$, and hence $\Delta_1(x,f,q)$. Since $\mathcal{F}_{\alpha_x, \beta+1}$ and $Q_{\beta+1}$ are countable and $\Delta_1(\beta)$, we conclude that clause (4) is $\Pi_1$---roughly speaking, the essential universal quantification is over the countable ordinal $\beta$.
\end{proof}

\begin{lemma}\label{lemma:generictrans}
$\mathsf{V}[G] = \mathsf{V}(\mathbf{T})$.
\end{lemma}
\begin{proof}
Let $\mathbf{T}_s = \{x \in \mathbf{T} : \lVert (x)_0 \rVert \text{ is a successor ordinal}\}$. Then $\mathbf{T}_s = \{t_{\nu+1} : \nu < \omega_2\}$ and, for every $\nu < \omega_2$,
\begin{equation}\label{eq:sminimality}
x_G(\nu) = (t_{\nu+1})_{c_{o_{\nu+1}}^{-1}(\lVert (t_{\nu+1})_0 \rVert - 1)+1}.
\end{equation}
Moreover, $t_{\nu+1} \equiv_\mathsf{V} x_G(\nu)$ for every $\nu < \omega_2$, so $\le_\mathsf{V}$ well-orders $\mathbf{T}_s$ and the unique isomorphism $\epsilon \colon (\omega_2, \le) \to (\mathbf{T}_s, \le_\mathsf{V})$ satisfies $\epsilon(\nu) = t_{\nu+1}$. 

Now, certainly $\mathbf{T}_s$ belongs to $\mathsf{V}(\mathbf{T})$. We claim that $\epsilon$ also belongs to $\mathsf{V}(\mathbf{T})$. By Lemma~\ref{lemma:minimality} and the proof of Corollary~\ref{cor:wellorder}, for all reals $x, y \in \mathsf{V}[G]$ we have $x \le_\mathsf{V} y$ if and only if $x = \varphi(y)$ for some continuous $\varphi \colon \mathfrak{C} \to \mathfrak{C}$ in $\mathsf{V}$. Since every such continuous function has a code in $\mathbb{R} \cap \mathsf{V} \in \mathsf{V}(\mathbf{T})$, we have, in particular, that the restriction of $\le_{\mathsf{V}}$ to the reals is definable in $\mathsf{V}(\mathbf{T})$ using the parameter $\mathbb{R} \cap \mathsf{V}$, and hence so is $\epsilon$.

Overall, both $\mathbf{T}_s$ and $\epsilon$ belong to $\mathsf{V}(\mathbf{T})$, and therefore \eqref{eq:sminimality} yields $x_G \in \mathsf{V}(\mathbf{T})$, or, equivalently, $G \in \mathsf{V}(\mathbf{T})$.
\end{proof}

\begin{theorem}\label{thm:minimal}
$\mathsf{V}[G]$ is a minimal model of $\neg \mathsf{CH}$ over $\mathsf{V}$.
\end{theorem}
\begin{proof}
Fix a transitive model $M$ of $\mathsf{ZFC}$ with $\mathsf{V} \subseteq M \subseteq \mathsf{V}[G]$ such that $\neg \mathsf{CH}$ holds in $M$. We need to prove that $M = \mathsf{V}[G]$, or, equivalently, $G \in M$. 

Since $\neg \mathsf{CH}$ holds in $M$, it quickly follows from Corollary~\ref{cor:wellorder} that $\mathbb{R} \cap \mathsf{V}[G] \subseteq M$, i.e. $M$ contains all the reals of $\mathsf{V}[G]$. Equivalently, we have $H(\aleph_1)^M = H(\aleph_1)^{\mathsf{V}[G]}$.  By Corollary~\ref{cor:definability}, $\mathbf{T}$ is definable over $\langle H(\aleph_1)^{\mathsf{V}[G]}, \in ,A \rangle$. Hence, $\mathbf{T} \in M$. By Lemma~\ref{lemma:generictrans}, $G \in M$. 
\end{proof}

\begin{theorem}\label{thm:final}
Suppose that $\mathsf{V=L}$. Then, $A$ can be taken to be empty.
\end{theorem}
\begin{proof}
The classical definition of a $\diamondsuit$ sequence under $\mathsf{V=L}$ is $\Delta_1$ over $\mathsf{L}_{\omega_1}$. Moreover, by Theorem~\ref{thm:definablemorass}, under $\mathsf{V=L}$, there exists a simplified $(\omega_1, 1)$-morass $\mathfrak{M}$ such that $\overline{\mathfrak{M}} $ is $\Delta_1$-definable over $\mathsf{L}_{\omega_1}$. Since $H(\aleph_1) = \mathsf{L}_{\omega_1}$ and there is a surjection from $\omega_1$ onto $\mathsf{L}_{\omega_1}$ that is $\Delta_1$ over $\mathsf{L}_{\omega_1}$, we conclude that the empty set satisfies the requirements of $A$.
\end{proof}

We can now put everything together. Let $\mathbb{P} = \mathbb{P}_{\omega_1}$, which is ccc by Theorem~\ref{thm:ccc}, and let $A \subseteq \omega_1$ be as fixed at the beginning of Section~\ref{sec:construction}. Let $G \subseteq \mathbb{P}$ be a $\mathsf{V}$-generic filter. Clause (1) of our main theorem is Theorem~\ref{thm:minimal}. By Corollary~\ref{cor:wellorder}, the real $\mathsf{V}$-degrees of $\mathsf{V}[G]$ are well-ordered with order-type $\omega_2$, which gives (2). By the remarks following its definition, $\mathbf{T}$ is a transversal for $\equiv_\mathsf{V}$ on the reals of $\mathsf{V}[G]$, and by Corollary~\ref{cor:definability} it is $\Pi_1$-definable over $\langle H(\aleph_1), \in, A\rangle$, which gives (3). The ``Moreover'' part is Theorem~\ref{thm:final}. Finally, if $\mathsf{V=L}$ and $A = \emptyset$, then $\mathbf{T}$ is $\Pi_1$-definable over $\langle H(\aleph_1), \in\rangle$ without parameters, hence $\Pi^1_2$ (see, e.g., \cite[Lemma~25.25]{MR1940513}). This finishes the proof of our main result.

\appendix

\section{Proof of Theorem~\ref{thm:definablemorass}}\label{app:morass}

We use the notation of \cite[\S\S VIII.2 and VIII.4]{MR750828}, where Donder's construction is presented. Lemmas 4.1--4.10 refer to \cite[\S VIII.4]{MR750828}, and (M0)–(M7) refer to the morass axioms in \cite[\S VIII.2]{MR750828}. Our construction also corrects two problems in Donder's construction, which occur both in the original account \cite{MR791060} and in Devlin's presentation, which we follow. Both lie in the definition of the map $g^\delta_1$ \cite[p.~374]{MR750828}: with that definition, Lemmas 4.1(vi) and 4.3 are false. 
 
Let us start the construction. We assume that the reader has Devlin's book at hand and is familiar with Donder's construction, as making this argument self-contained would be beyond the scope of this appendix. Let $A, A_0, A_1$ be as in \cite[p.~372]{MR750828}. We also introduce the set 
\[
A_2 \coloneqq \big\{\alpha \in A : S_\alpha = \{\nu_\alpha\}\big\}.
\] 
In other words, $A_2$ consists of those $\alpha \in A$ for which $S_\alpha$ is a singleton. 

Next, we modify the definition of $S_\alpha^+$ and $\bar{S}_\alpha$ as follows.  For $\alpha \in A$, let $\bar{\nu}$ be such that $\bar{\nu} \mtree_* \nu_\alpha$, and let 
\[
\bar{\alpha} = \begin{cases}
\alpha_{\bar{\nu}} + 1 &\text{ if } \alpha_{\bar{\nu}} \in A_0 \cup A_1,\\\alpha_{\bar{\nu}} &\text{ otherwise}.
\end{cases}
\]
Let $\bar{S} = S^0 \cup \{\alpha + 1 : \alpha \in A_0 \cup A_1\}$, as in \cite[p.~373]{MR750828}. We define by simultaneous induction two sequences $\langle \bar{S}_\alpha : \alpha \in \bar{S}\rangle$ and $\langle S^+_\alpha : \alpha \in A\rangle$ as follows: for every $\alpha \in \bar{S}$,
\[
\bar{S}_\alpha = \begin{cases}
S_\alpha &\text{ if } \alpha \in S^0 \setminus A,\\ 
S_\alpha \cup S_\alpha^+ &\text{ if } \alpha \in A \setminus (A_0 \cup A_1),\\
S_\alpha \setminus \{\nu_\alpha\} &\text{ if } \alpha \in A_0 \cup A_1,\\
S_{\alpha-1} \cup S_{\alpha-1}^+ &\text{ if } \alpha \text{ is a successor and } \alpha-1 \in A_0 \cup A_1,
\end{cases}
\]
where, for $\alpha \in A$,
\[
S_\alpha^+ = \big\{\nu_\alpha + \tau : \tau \in \bar{S}_{\bar{\alpha}} \cup (S_\alpha \cap  \nu_\alpha)\big\}.
\]
This is the first point where our construction diverges from Donder's. Let us note that the sets $\bar{S}_{\bar{\alpha}}$ and $S_\alpha$ are disjoint, and that every ordinal in $\bar{S}_{\bar{\alpha}}$ is less than every ordinal in $S_\alpha$. This is a fairly direct consequence of $\alpha$ being an \emph{adequate} ordinal, i.e., an admissible ordinal or a limit of admissible ordinals (see \cite[pp. 339--340]{MR750828}).

We extend the tree ordering $\mtree$ to $\mtree'$ as in Donder's construction by setting, for every $\nu_\alpha + \tau \in S^+_\alpha$,
\[
\bar{\tau} \mtree' \nu_\alpha + \tau \iff \bar{\tau} \mtree' \tau,
\]
and then taking the transitive closure.

We define $\gamma_\nu$, $W_\nu$, $\theta_\nu$, $\alpha_\nu', \alpha_\nu''$, $\tilde{\pi}_{\bar{\nu}, \nu}$ as in \cite[p.~373]{MR750828}. Next, we modify the definition of the maps $\sigma_{\eta \nu}$. Suppose that $\eta \mfig \nu$, and let $\bar{\nu}$, $\bar{\eta}$, $\eta'$ and $\varrho$ be as in \cite[p.~373]{MR750828}. Then, we let 
\[
\sigma_{\eta \nu}(\langle \eta_0, \ldots, \eta_n\rangle) = \begin{cases}
\langle \pi_{\eta \eta'}(\eta_0), \eta_1, \ldots, \eta_n\rangle &\text{ if } \eta_0 < \eta \text{ or } (\eta_0 = \eta \text{ and } \eta_1 < \bar{\eta}),\\
\tilde{\pi}_{\bar{\nu} \nu}(\langle \eta_2, \ldots, \eta_n\rangle) &\text{ if } n > 1 \text{ and } \langle \eta_0, \eta_1\rangle = \langle \eta, \bar{\eta}\rangle,\\
\langle \nu, \bar{\nu}\rangle &\text{ if } n = 1 \text{ and } \langle \eta_0, \eta_1\rangle = \langle \eta, \bar{\eta}\rangle,\\
\langle \nu + \tau, \eta_1, \ldots, \eta_n\rangle &\text{ if } \eta_0 = \eta + \tau \text{ and } \tau \in \bar{S}_\varrho,\\
\langle \nu + \pi_{\eta \eta'}(\tau), \eta_1, \ldots, \eta_n\rangle &\text{ if } \eta_0 = \eta + \tau \text{ and } \tau \notin \bar{S}_\varrho.
\end{cases}
\]
Note that the fourth clause of the definition of $\sigma_{\eta \nu}$ is new. 

When $\gamma_\delta \in A_0 \cup A_1$, we let $g_0^\delta$ be the identity as in Devlin \cite[p.~374]{MR750828}. Next, we modify the definition of the map $g^\delta_1$ and introduce a new map $\iota$. \smallskip
 
\paragraph{\textbf{Case 1.}} $\alpha = \gamma_\delta \in A_0$. Denote $\nu_\alpha$ by $\nu$. Let $\bar{\nu}, \bar{\rho}, \rho', \rho$ be such that $\bar{\nu} \mtree_* \nu$, $\rho$ (resp. $\bar{\rho}$) is the immediate predecessor of $\nu$ in $S_\alpha$ (resp. of $\bar{\nu}$ in $S_{\alpha_{\bar{\nu}}}$), and $\bar{\rho} \mtree_* \rho' \mtree \rho$. Then, let
\[
g^\delta_1(\langle \eta_0, \ldots, \eta_n\rangle) = \begin{cases}
\langle \eta_0, \ldots, \eta_n\rangle &\text{if } \eta_0 < \rho \text{ or } (\eta_0 = \rho \text{ and } \eta_1 < \bar{\rho}),\\
\langle \nu, \eta_3, \ldots, \eta_n \rangle &\text{if } \eta_0 = \rho, \eta_1 = \bar{\rho}, \eta_2 = \bar{\nu},\\
\langle \nu, \bar{\nu}, \eta_2, \ldots, \eta_n\rangle &\text{if } \eta_0 = \rho, \eta_1 = \bar{\rho}, \text{ and } (n = 1 \text{ or } \eta_2 \neq \bar{\nu}),\\
\langle \nu + \tau, \eta_3, \ldots, \eta_n\rangle &\text{if } \eta_0 = \rho, \eta_1 = \rho', \eta_2 = \rho' + \tau, \tau \in \bar{S}_{\bar{\alpha}},\\
\langle \nu + \pi_{\rho' \rho}(\tau), \eta_3, \ldots, \eta_n\rangle &\text{if } \eta_0 = \rho, \eta_1 = \rho', \eta_2 = \rho' + \tau, \tau \notin \bar{S}_{\bar{\alpha}},\\
\langle \nu + \rho, \eta_1, \ldots, \eta_n\rangle &\text{otherwise.}
\end{cases}
\]
Note that there are two additional cases: the fourth and fifth ones. The fourth clause is essentially new. The fifth one instead is also necessary in Donder's original construction to make it work---this is the first instance of the corrections we were referring to at the beginning of the proof.\smallskip
 
\paragraph{\textbf{Case 2.}}$\alpha  = \gamma_\delta \in A_1$. Denote $\nu_\alpha$ by $\nu$. Let $\bar{\nu},\lambda', \lambda$ be such that $\bar{\nu} \mtree_* \nu$ and  $\bar{\nu} \mtree_* \lambda' \mtree \lambda = \sup (\pi_{\bar{\nu} \nu}[\bar{\nu}])$. Then, let
\[
g^\delta_1(\langle \eta_0,  \ldots, \eta_n\rangle) = \begin{cases}
\langle \eta_0, \ldots, \eta_n\rangle &\text{if } \eta_0 < \lambda,\\
\langle \nu, \eta_1, \ldots, \eta_n\rangle &\text{if } \eta_0 = \lambda, \eta_1 \le \bar{\nu},\\
\langle \nu + \tau, \eta_3, \ldots, \eta_n\rangle &\text{if } \eta_0 = \lambda, \eta_1 = \lambda', \eta_2= \lambda' + \tau, \tau \in \bar{S}_{\bar{\alpha}},\\
\langle \nu + \pi_{\lambda' \lambda}(\tau), \eta_3, \ldots, \eta_n\rangle &\text{if } \eta_0 = \lambda, \eta_1 = \lambda', \eta_2= \lambda' + \tau, \tau \notin \bar{S}_{\bar{\alpha}},\\
\langle \nu + \eta_0, \eta_1, \ldots, \eta_n\rangle &\text{otherwise.}
\end{cases}
\]
Here, too, there are two additional clauses, the third and the fourth, and the first two are slightly modified. The third clause is essentially new, whereas the fourth clause and the modification of the first two are also needed in Donder’s original construction: this is the second correction mentioned above. In particular, the new first two clauses guarantee that $\tilde{\pi}_{\bar{\nu} \nu} = g^\delta_1 \circ \tilde{\pi}_{\bar{\nu}\lambda}$, which is needed in the proof of Lemma 4.3.\smallskip
 
\paragraph{\textbf{Case 3.}}$\alpha  = \gamma_\delta \in A_2$. In particular, $\gamma_\delta$ is a successor in $\bar{S}$. Denote $\nu_\alpha$ by $\nu$. We define a map $\iota_\delta : W_{\delta-1} \rightarrow W_\delta$ as follows:
\[
\iota_\delta(\langle \eta_0, \eta_1, \ldots, \eta_n\rangle) = \langle \nu + \eta_0, \eta_1, \ldots, \eta_n\rangle.
\]
This map is new, and all the modifications made so far are needed to make room for it. We comment on its role before Lemma~\ref{lemma:cofinal}.\smallskip
 
This completes the definition of the maps.  As in \cite[p.~374]{MR750828}, let $\bar{\mathcal{F}}$ be the set of all the maps $\tilde{\pi}_{\bar{\nu} \nu}, \sigma_{\eta \nu}, g^\delta_i, \iota_\delta$ and let $\mathcal{F}$ be the closure of $\bar{\mathcal{F}}$ under finite compositions. Define $\mathcal{F}_{\alpha, \beta}$ and $\mathfrak{M}_0$ as in \cite[p.~374]{MR750828}.
 
Lemmas~4.1--4.3, 4.5 and 4.6 still hold, with essentially the same proofs. Note also that each $\iota_\delta$ is order-preserving. We call a set $\{\mathrm{id} \upharpoonright \theta_\alpha, f\}$ of order-preserving maps an \emph{amalgamation pair} if it is as in (P3), i.e., $f$ is the identity on a proper initial segment of $\theta_\alpha$ and maps the rest of $\theta_\alpha$ above $\theta_\alpha$. The following lemma replaces Lemma~4.4.

\begin{lemma}\label{lemma:succ}
For every $0 < \alpha < \omega_1$, $\mathcal{F}_{\alpha, \alpha+1}$ is an amalgamation pair.
\end{lemma}
\begin{proof}
If $\gamma_\alpha \in A_0 \cup A_1$, then we are done by Lemma~4.1(ii). Otherwise, $\gamma_{\alpha+1} \in A_2$ and, letting $\nu$, $\bar{\nu}$ be such that $S_{\gamma_{\alpha+1}} = \{\nu\}$ and $\bar{\nu} \mtree_* \nu$, we have $\mathcal{F}_{\alpha, \alpha+1} = \{\tilde{\pi}_{\bar{\nu} \nu}, \iota_{\alpha+1}\}$. It is easy to check that $\tilde{\pi}_{\bar{\nu} \nu} = \mathrm{id} \upharpoonright \theta_\alpha$ and that $\iota_{\alpha+1}[\theta_\alpha] \cap \theta_\alpha = \emptyset$.
\end{proof}
Note that, unlike in Donder's construction, where $\mathcal{F}_{\alpha, \alpha+1}$ can be a singleton, here it is always an amalgamation pair.
 
We are ready to finish the construction. For $0 < \alpha \le \omega_1$, let 
\[
S_\alpha' = \bigcup \big\{f[\theta_1] : f \in \mathcal{F}_{1, \alpha}\big\}.
\]
Hence, $S_1' = \theta_1$. Lemma 4.7 holds for $1 \le \beta < \alpha \le \omega_1$, with the same proof. 

The next lemma shows that the ordinal $1$ has the property of the ordinal $\gamma$ chosen in \cite[p.~376]{MR750828}; this is the reason for our modifications. Indeed, it is not clear to us whether $\gamma$ can be chosen in a sufficiently definable way in Donder's construction. Our modified construction is designed precisely to make this choice trivial, thus removing the step that is problematic for definability.

\begin{lemma}\label{lemma:cofinal}
For every $1 \le \alpha \le \omega_1$, $S'_\alpha$ is cofinal in $\theta_\alpha$. In particular, $|S_{\omega_1}'| = \aleph_2$.
\end{lemma}
\begin{proof}
By induction on $\alpha$. The base case $\alpha = 1$ is trivial. Note that if $f \in \mathcal{F}_{\alpha, \beta}$ is such that $\mathrm{ran}(f)$ is cofinal in $\theta_\beta$ and $S'_\alpha$ is cofinal in $\theta_\alpha$, then $f[S'_\alpha]$ is cofinal in $\theta_\beta$, as $f$ is order-preserving; moreover, $f[S'_\alpha] \subseteq S'_\beta$ by Lemma~4.7.

So suppose that $S'_\alpha$ is cofinal in $\theta_\alpha$, towards showing that $S'_{\alpha+1}$ is cofinal in $\theta_{\alpha+1}$. First, assume that $\gamma_\alpha \in A_0 \cup A_1$. By our remark above, we just need to prove that $\mathrm{ran}(g^\alpha_1)$ is cofinal in $W_{\alpha+1}$. If $\gamma_\alpha \in A_0$, let $\nu, \rho, \rho'$ be as in Case 1 (with $\delta = \alpha$). Then $\nu + \rho$ is the largest ordinal of $\bar{S}_{\gamma_\alpha + 1}$, so, for every $x \in W_{\alpha+1}$, 
\[
x \le_{\alpha+1} \langle \nu + \rho, \mu\rangle \text{ for some } \mu  \text{ with } \rho' \mtreeeq \mu \mtree \rho.
\]
By the last clause of $g^\alpha_1$, $\langle \nu + \rho, \mu\rangle = g^\alpha_1(\langle \rho, \mu\rangle)$. Hence, $\mathrm{ran}(g^\alpha_1)$ is cofinal in $W_{\alpha+1}$---actually, $\mathrm{ran}(g^\alpha_1)$  is a final segment of $W_{\alpha+1}$.

Now assume that $\gamma_\alpha \in A_1$, and let $\nu, \lambda$ be as in Case 2 (with $\delta = \alpha$). The ordinals $\nu + \tau$ with $\tau \in S_{\gamma_\alpha} \cap \nu$ and $\tau > \lambda$ are cofinal in $\bar{S}_{\gamma_\alpha+1}$. By the last clause of $g^\alpha_1$, for every $\langle \nu + \tau, \eta_1, \ldots, \eta_n\rangle \in W_{\alpha+1}$ with $\tau > \lambda$, we have
\[
\langle \nu + \tau, \eta_1, \ldots, \eta_n\rangle = g^\alpha_1(\langle \tau, \eta_1, \ldots, \eta_n\rangle).
\]
Hence, $\mathrm{ran}(g^\alpha_1)$ is again a final segment of $W_{\alpha+1}$.

The only case left is $\gamma_{\alpha+1} \in A_2$. Let $\nu = \nu_{\gamma_{\alpha+1}}$. It follows directly from the definition of $\iota_{\alpha+1}$ that $\mathrm{ran}(\iota_{\alpha+1})$ is a final segment of $W_{\alpha+1}$. This property of the map $\iota_{\alpha+1}$ is the only reason why it was introduced in the first place, i.e., to guarantee that, when $\gamma_{\alpha+1} \in A_2$, there is some map from $W_\alpha$ to $W_{\alpha+1}$ whose range is cofinal in $W_{\alpha+1}$. 

Now let $\lambda \le \omega_1$ be a limit ordinal, and assume that $S'_\alpha$ is cofinal in $\theta_\alpha$ for every $1 \le \alpha < \lambda$, towards showing that $S'_\lambda$ is cofinal in $\theta_\lambda$. By the induction hypothesis and the remark above, it suffices to show that $\bigcup\{f[\theta_\alpha] : \alpha < \lambda, f \in \mathcal{F}_{\alpha, \lambda}\}$ is cofinal in $\theta_\lambda$. For $\lambda = \omega_1$, this follows from Lemma~4.6. So let $\lambda < \omega_1$, and let $\gamma = \gamma_\lambda$, $\nu = \nu_\gamma$. As $\gamma$ is a limit point of $S^0$, $\gamma \notin A_2$.

Suppose first that $\gamma \not\in A$.  Then, $\bar{S}_\gamma = S_\gamma$, and either $\nu$ is $\mtree$-minimal, i.e., $\nu$ has no $\mtree$-predecessor, or $\nu$ is a $\mtree$-limit. In both cases, by (M4), every $\tau \in \bar{S}_\gamma$ which has a $\mtree$-predecessor is a $\mtree$-limit. From this observation, it quickly follows that
\begin{equation}\label{eq:cofinalmorass}
W_\lambda = \bigcup \big\{\tilde{\pi}_{\bar{\tau} \tau}[W_\alpha] : \alpha'_{\bar{\tau}} = \gamma_\alpha \text{ and } \tau \in \bar{S}_\gamma \text{ and } \bar{\tau} \mtree \tau\big\}.
\end{equation}

Suppose now that $\gamma \in A \setminus (A_0 \cup A_1)$, and let $\bar{\nu} \mtree_* \nu$. Then $\nu$ is a limit point of $S_\gamma$, and $\pi_{\bar{\nu}\nu}[\bar{\nu}]$ is cofinal in $\nu$. Since the ordinals $\nu + \tau$ with $\tau \in S_\gamma \cap \nu$ form a final segment of $\bar{S}_\gamma$, it suffices to show that for every sequence $x = \langle \nu + \tau, \eta_1\rangle \in W_\lambda$ with $\tau \in S_\gamma \cap \nu$, there exist $\alpha < \lambda$ and $f \in \mathcal{F}_{\alpha, \lambda}$ such that $x <_\lambda \sup f[\theta_\alpha]$. Given such $x$, pick $\bar{\eta} \in S_{\alpha_{\bar{\nu}}} \cap \bar{\nu}$ with $\pi_{\bar{\nu}\nu}(\bar{\eta}) > \tau$. Note that such an $\bar{\eta}$ exists because $\pi_{\bar{\nu}\nu}[\bar{\nu}]$ is cofinal in $\nu$. Now let $\bar{\zeta} \in S_{\alpha_{\bar{\nu}}} \cap \bar{\nu}$ be such  $\bar{\eta} < \bar{\zeta}$. Next, let $\zeta' = \pi_{\bar{\nu}\nu}(\bar{\zeta})$. By (M2), $\bar{\zeta} \mtree \zeta'$, and $\zeta'$ is a $\mtree$-limit by (M4), as $\zeta' < \nu$. So there is $\zeta$ with $\bar{\zeta} \mtree_* \zeta \mtree \zeta'$. By definition, $\zeta \mfig \nu$. 

By (M2), $\pi_{\zeta\zeta'} \circ \pi_{\bar{\zeta}\zeta} = \pi_{\bar{\zeta}\zeta'} = \pi_{\bar{\nu}\nu} \upharpoonright (\bar{\zeta} + 1)$. Hence, 
\[
\sigma_{\zeta\nu}(\langle \zeta + \pi_{\bar{\zeta}\zeta}(\bar{\eta}), \bar{\eta}\rangle) = \langle \nu + \pi_{\bar{\nu}\nu}(\bar{\eta}), \bar{\eta}\rangle,
\]
and therefore, by the way we chose $\bar{\eta}$, $\sigma_{\zeta\nu}(\langle \zeta + \pi_{\bar{\zeta}\zeta}(\bar{\eta}), \bar{\eta}\rangle) >_{\lambda} x$. We have thus shown that $\bigcup_{\eta \mfig \nu} \sigma_{\eta \nu}[W_\alpha]$, where $\gamma_\alpha = \alpha'_\eta$, is cofinal in $W_\lambda$, as we wanted to show. 

Finally, suppose that $\gamma \in A_0 \cup A_1$. Since $\bar{S}_\gamma = S_\gamma \setminus \{\nu\}$, the same argument used in the case $\gamma \not\in A$ shows that \eqref{eq:cofinalmorass} holds also in this case. 
\end{proof}
 
\begin{proof}[Proof of Theorem~\ref{thm:definablemorass}]
For $\xi \le \omega_1$, let $\theta'_\xi = \mathrm{otp}(S'_{1+\xi})$, and for $\xi < \zeta \le \omega_1$, let $\mathcal{F}'_{\xi, \zeta} = \{f \upharpoonright S'_{1+\xi} : f \in \mathcal{F}_{1+\xi, 1+\zeta}\}$, where $S'_{1+\xi}$ is identified with $\theta'_\xi$. Then 
\[
\mathfrak{M} = (\langle \theta'_\xi \mid \xi \le \omega_1\rangle, \langle \mathcal{F}'_{\xi, \zeta} \mid \xi < \zeta \le \omega_1\rangle)
\]
 is a simplified $(\omega_1, 1)$-morass. Indeed, (P1), (P2), (P4) and (P5) follow from Lemmas~4.2, 4.3, 4.5 and 4.7. As for (P0), note that $W_1$ is a singleton, so $\theta'_0 = \theta_1 = 1$, and that  $\theta'_{\omega_1} = \omega_2$ by Lemma~\ref{lemma:cofinal}. As for (P3), let $\xi < \omega_1$ and $\alpha = 1+\xi$, and let $f_\alpha$ be the map in $\mathcal{F}_{\alpha, \alpha+1}$ other than $\mathrm{id} \upharpoonright \theta_\alpha$. By Lemma~4.7, $S'_{\alpha+1} = S'_\alpha \cup f_\alpha[S'_\alpha]$, so, by Lemma~\ref{lemma:succ}, $S'_\alpha$ is an initial segment of $S'_{\alpha+1}$. Moreover, $f_\alpha \upharpoonright S'_\alpha \neq \mathrm{id} \upharpoonright S'_\alpha$, as $S'_\alpha$ is cofinal in $\theta_\alpha$ by Lemma~\ref{lemma:cofinal}. Hence, $\mathcal{F}'_{\xi, \xi+1}$ is an amalgamation pair.
 
Finally, let us argue that $\overline{\mathfrak{M}} $ is $\Delta_1$-definable over $\mathsf{L}_{\omega_1}$. Donder's construction and ours rely on a standard (non-simplified) $(\omega_1,1)$-morass $\mathcal{M} = (S, \mathcal{S}, \mtree, (\pi_{\tau \nu})_{\tau \mtree \nu})$. Let $\overline{\mathcal{M}}$ consist of the morass $\mathcal{M}$ without its top level:
\[
\overline{\mathcal{M}} = \big(S \cap \omega_1,\ \mathcal{S} \cap \omega_1^2,\ {\mtree} \cap \omega_1^2,\ (\pi_{\tau \nu})_{\tau \mtree \nu < \omega_1}\big).
\]
Then, it is not hard to see that our $\overline{\mathfrak{M}} $ is $\Delta_1$ over $\langle H(\aleph_1), \in, \overline{\mathcal{M}}\rangle$. Moreover, it quickly follows from Jensen's classical definition of $\mathcal{M}$ under $\mathsf{V = L}$ that the resulting $\overline{\mathcal{M}}$ is $\Delta_1$ over $\mathsf{L}_{\omega_1}$ (see \cite[\S VIII.2]{MR750828}). Hence, using this underlying morass, our construction yields a simplified $(\omega_1, 1)$-morass $\mathfrak{M}$ such that $\overline{\mathfrak{M}} $ is $\Delta_1$-definable over $\mathsf{L}_{\omega_1}$. 
\end{proof}
 
\section{Proof of Proposition~\ref{prop:Q}}\label{app:Q}

This appendix is devoted to the proof of Proposition~\ref{prop:Q}. Our
construction of $Q$ is very similar to that of the set $Q_{\alpha+1}$ in
\cite[proof of Theorem 28.1]{MR1940513}, with our fusion sequences $\vec{E}_n$ playing
the role of Jech's $T_n$. It is, however, considerably
longer and more technical, and the source of the additional difficulty is clause (Q4).
This clause has no counterpart in the construction of Jensen's forcing: for
subposets of $\mathbb{S}_1$, condition (C4) is trivial, and (Q4) reduces to the
requirement that every element of $\hat{\mathbb{P}}_{\alpha+1}$ includes an
element of $Q$. Roughly speaking, this additional technicality
is the price we pay for applying a Jensen-like construction to the iteration of Sacks forcings rather than to a single Sacks forcing.

We begin with the following basic fusion lemma \cite[Lemma 3.1.1]{MR2176267}. We include its proof, since we refer to it later.

\begin{lemma}[Fusion Lemma]\label{lemma:basicfusion}
Given $0 < \alpha < \omega_1$, a $\subseteq$-increasing sequence $\langle F_k : k \in\omega\rangle$ of finite subsets of $\alpha \times \omega$, and a sequence $\vec{E} = \langle E_s : s \in \bigcup_k {}^{F_k} 2\rangle$ of elements of $\mathbb{S}_\alpha$, if the following conditions hold:
\begin{enumerate}[label={\upshape (\roman*)}]
\item $\bigcup_k F_k = \alpha \times \omega$,
\item for every $s \in {}^{F_k} 2$ there exists $t \in {}^{F_k} 2$ such that $ E_s \subseteq N_t$,
\item if $s \subseteq t$, then $E_s \supseteq E_t$,
\item if $s \upharpoonright (\beta \times \omega) = t \upharpoonright (\beta \times \omega)$, then $\pi_\beta[E_s] = \pi_\beta[E_t]$,
\item if $s \upharpoonright (\beta \times \omega) \neq t \upharpoonright (\beta \times \omega)$, then $\pi_\beta[E_s] \cap \pi_\beta[E_t] = \emptyset$,
\end{enumerate} 
then, 
\[
\mathcal{F}(\vec{E})\coloneqq \bigcap_{k\in\omega} \bigcup_{s \in {}^{F_k} 2} E_s \in \mathbb{S}_\alpha.
\]
\end{lemma}
\begin{proof}
We treat elements of $\mathfrak{C}^\alpha$ as elements of ${}^{\alpha \times \omega} 2$. It quickly follows from (i)--(iii) and (v) that the map
\begin{align*}
h:\mathfrak{C}^\alpha &\longrightarrow \mathfrak{C}^\alpha\\x&\longmapsto r, \text{ where } \{r\} = \bigcap_{k\in\omega} E_{x \upharpoonright F_k}
\end{align*}
is well-defined and injective. It is also easy to see that $h$ is continuous and that $\mathcal{F}(\vec{E}) = \mathrm{ran}(h)$. So it remains to show that $h \in \Phi_\text{prism}(\alpha)$. Fix $\beta < \alpha$ and note that 
\begin{equation}\label{eq:fusionproj}
\begin{split}
\{h(x) \upharpoonright \beta\} &= \pi_\beta \left[\bigcap\{E_{x \upharpoonright F_k} : k \in\omega\}\right]\\&= \bigcap\{\pi_\beta[E_{x \upharpoonright F_k}] : k\in\omega\}\\&= \bigcap \{\pi_\beta[E_s] : s \in \textstyle\bigcup_i {}^{F_i} 2 \text{ and } s \subseteq x\}\\&=\bigcap \{\pi_\beta[E_s] : s \in \textstyle\bigcup_i {}^{F_i} 2 \text{ and } s \upharpoonright (\beta \times \omega) \subseteq x\},
\end{split}
\end{equation}
where the second equality follows from (ii) and the last one holds by (iv). It quickly follows that, if $x \upharpoonright \beta = y \upharpoonright \beta$, then $h(x) \upharpoonright \beta = h(y) \upharpoonright \beta$. Moreover, if $x \upharpoonright \beta \neq y \upharpoonright \beta$, then it follows from (v) that $h(x) \upharpoonright \beta \neq h(y) \upharpoonright \beta$. 
\end{proof}

We call a sequence $\vec{E}$ satisfying (i)--(v) a \emph{fusion sequence}, and we call $\mathcal{F}(\vec{E})$ its \emph{fusion}. From now on, $\alpha < \omega_1$ is fixed and $\theta = \theta_{\alpha+1}$. Recall that $\hat{\mathbb{P}}_{\alpha+1}$ is a countable subset of $\mathbb{S}_\theta$ satisfying (C1)--(C5) (Proposition~\ref{prop:hat-properties}), and that $\hat{\mathbb{P}}_{\alpha+1} \in \mathsf{L}_{\delta_\alpha}[A]$. 

We also fix a strictly $\subseteq$-increasing sequence $\langle F_k : k \in \omega\rangle$ of finite subsets of $\theta \times \omega$ such that  $\bigcup_k F_k = \theta \times \omega$ and $F_0 = \emptyset$.  Let us denote the set ${}^{F_k} 2$ by $I_k$ and the set $\bigcup_{k} {}^{F_k} 2$ by $I$. Moreover, for every $s \in I$, let $|s| \in \omega$ be such that $s \in I_{|s|}$, and for every $k \le |s|$, let $s \upharpoonright k $ denote the sequence $s \upharpoonright F_k$. Also, given $s,t \in I_k$, we let $\Delta(s,t)$ be the greatest $\beta \le \theta$ such that $s \upharpoonright (\beta \times \omega) = t \upharpoonright (\beta \times \omega)$.

The following notion, which abstracts the properties of the map $\Delta$ just defined, allows us to deal with the fusion argument. This notion and the map $\Lambda$ below are needed only to take care of (Q4), through (E4). 

\begin{definition}
Let $R$ be a linear order with a maximum $1$. A map $\Gamma: X^2 \rightarrow R$ is an \emph{anti-ultrametric} if, for every $x,y, z \in X$:
\begin{enumerate}[label={(\alph*)}]
\item $\Gamma(x, y) = \Gamma(y, x)$,
\item $\Gamma(x,y) = 1$ if and only if $x = y$,
\item $\Gamma(x,y) \ge \min(\{\Gamma(x,z), \Gamma(y,z)\})$.
\end{enumerate}
\end{definition}

As the name suggests, an anti-ultrametric is just an ultrametric when the ordering of the codomain is reversed. Note that the map $\Delta$ defined above is an anti-ultrametric. Moreover, if $\Gamma:X^2 \rightarrow R$ and $\Gamma':Y^2 \rightarrow R$ are anti-ultrametrics, then it is easy to see that the map $((x,y), (x',y')) \mapsto \min(\Gamma(x,x'), \Gamma'(y,y'))$ is an anti-ultrametric on $X \times Y$.

In order to construct the set $Q$ satisfying (Q1)--(Q6), we define inductively a sequence $\langle E(n, s) : n\in\omega, s \in I, |s| \ge n\rangle$ and a map $\Lambda:\omega \times \omega \rightarrow \theta+1$ such that:
\begin{enumerate}[label=(E\arabic*)]
\item $\Lambda$ is an anti-ultrametric.
\item For every $n, n' \in \omega$ and $s,t \in I$ with $|s| = |t|$, let \[
\Delta_\star((n, s), (n', t)) \coloneqq \min(\Delta(s,t), \Lambda(n, n')).
\]
 Then,  for every $n,n' \in \omega$ and $s,t \in I$:
\begin{enumerate}[label={(\alph*)}]
\item if $|s| \ge n$, then there is $u \in I$ with $|u| = |s|$ such that $E(n, s) \subseteq N_u$,
\item if $s \subseteq t$ and $|s| \ge n$, then $E(n, s) \supseteq E(n, t)$,
\item if $|s| = |t| \ge \max(n,n')$, then, letting $a = (n,s)$ and $b = (n', t)$,
\[
\pi_{\Delta_\star(a,b)}[E(a)] = \pi_{\Delta_\star(a,b)}[E(b)],
\]
\item if $s,t,a,b$ are as in (c) and $a \neq b$, then
\[
\pi_{\Delta_\star(a,b)+1}[E(a)] \cap \pi_{\Delta_\star(a,b)+1}[E(b)] = \emptyset.
\]
\end{enumerate}
\item For every $n\in\omega$ and every open dense $D\subseteq \hat{\mathbb{P}}_{\alpha+1}$ with $D \in \mathsf{L}_{\delta_\alpha}[A]$, there exists $k \ge n$ such that $E(n, s) \in D$ for every $s \in I_k$.
\item For every $n, m \in \omega$ with $m \ge n$, $r \in \hat{\mathbb{P}}_{\alpha+1}$, and $\mu < \theta$, there exists $n' \ge m$ such that
\begin{enumerate}
\item $\Lambda(n, n') = \mu$,
\item $E(n', s) \subseteq r$ for every $s \in I_{n'}$ such that $\pi_\mu[E(n, s)] \subseteq \pi_\mu[r]$.
\end{enumerate}
\item For every $r \in \hat{\mathbb{P}}_{\alpha+1}$, every continuous map $\varphi: \mathfrak{C}^\theta \rightarrow \mathfrak{C}$ with $\varphi \in \mathsf{L}_{\delta_\alpha}[A]$, and $\nu_\varphi$ as in (Q5), there exists $n\in\omega$ such that $E(n, s) \subseteq r$ for every $s \in I_n$ and such that, for every $m \ge n$, there exists $k \ge m$ such that, for every $s,t \in I_k$,
\[
\Delta(s,t) < \nu_\varphi \Longrightarrow \varphi[E(n, s)] \cap \varphi[E(n, t)] = \emptyset.
\]
\item For every $n, m \in \omega$, every $r_0, r_1 \in \hat{\mathbb{P}}_{\alpha+1}$ with $r_0 \subseteq r_1$ and every pair of continuous functions $\varphi_0, \varphi_1 : \mathfrak{C}^\theta \rightarrow \mathfrak{C}$ satisfying (Q6)(i)--(iii), there exists $k \ge n,m$ such that, for every $s, t \in I_k$,
\[
\varphi_0[E(n, s) \cap r_0] \cap \varphi_1[E(m, t) \cap r_1] = \emptyset.
\]
\end{enumerate}

Suppose for the moment that we have such $\vec{E}$ and $\Lambda$, and let us define $Q$. First note that properties (E2)(a)--(d) when $n = n'$ imply that 
\[
 \vec{E}_n = \langle E(n, s) : s \in I, |s| \ge n\rangle
 \]
  is a fusion sequence for every $n\in\omega$ (with respect to $\langle F_k : k \ge n \rangle$). Then, by Lemma~\ref{lemma:basicfusion}, $q_n = \mathcal{F}(\vec{E}_n) \in \mathbb{S}_\theta$ for every $n\in\omega$. We can now define $Q$ as follows:
\[
Q \coloneqq \big\{q_n \cap U : n\in\omega \text{ and } U \subseteq \mathfrak{C}^\theta \text{ is clopen and } q_n \cap U \neq \emptyset \big\}.
\]

\begin{lemma}\label{lemma:sameproj}
For every $n,m\in\omega$, $\pi_{\Lambda(n,m)}[q_n] = \pi_{\Lambda(n,m)}[q_m]$.
\end{lemma}
\begin{proof}
Let $\nu = \Lambda(n,m)$ and let $h_n, h_m \in \Phi_\text{prism}(\theta)$ be the maps associated to the fusions $q_n$ and $q_m$ as in the proof of Lemma~\ref{lemma:basicfusion}. Then, for every $x \in \mathfrak{C}^\theta$, we have
\begin{align*}
\{h_n(x) \upharpoonright \nu\} &= \bigcap \{\pi_\nu[E(n,s)] : s \in I \text{ and } |s| \ge \max(n,m) \text{ and } s \upharpoonright (\nu \times \omega) \subseteq x\}\\&=\bigcap \{\pi_\nu[E(m,s)] : s \in I \text{ and } |s| \ge \max(n,m) \text{ and } s \upharpoonright (\nu \times \omega) \subseteq x\} \\&= \{h_m(x) \upharpoonright \nu\},
\end{align*}
where the first and last equalities follow from \eqref{eq:fusionproj}, while the second equality follows from (E2)(c)---note that for every $s \in I$, $\Delta_\star((n, s), (m, s)) = \nu$. Hence, $\pi_\nu[q_n] = \pi_\nu[q_m]$.
\end{proof}

\begin{lemma}\label{lemma:Q-construction}
$Q$ satisfies \upshape (Q1)--(Q6).
\end{lemma}
\begin{proof}
Clearly, $Q$ is nonempty, countable, and it is a subset of  $\mathbb{S}_\theta$. Clause (Q1) holds by definition of $Q$. Note that, by the proof of Lemma~\ref{lemma:basicfusion}, for all $k \ge n$ and $s \in I_k$, the set $q_n \cap E(n, s)$ is a nonempty relatively clopen subset of $q_n$, and so it belongs to $Q$.

\smallskip\noindent\textit{(Q2).} Let $q = q_n \cap U \in Q$, and let $D$ be as in (Q2). Since $D$ is predense in $\hat{\mathbb{P}}_{\alpha+1}$, the set
\[
D' = \{p \in \hat{\mathbb{P}}_{\alpha+1} : p \subseteq d \text{ for some } d \in D\}
\]
is open dense in $\hat{\mathbb{P}}_{\alpha+1}$, and it belongs to $\mathsf{L}_{\delta_\alpha}[A]$. By (E3), there exists $k \ge n$ such that $E(n, s) \in D'$ for every $s \in I_k$. Then, the following clopen partition of $q$
\[
\{q \cap E(n, s) : s \in I_k \text{ and } q \cap E(n, s) \neq \emptyset\}
\]
satisfies the desired property.

\smallskip\noindent\textit{(Q3).} Fix $n, m \in \omega$, $\nu \le \theta$, and $U, V \subseteq \mathfrak{C}^\theta$ clopen such that both $q_n \cap U$ and $q_m \cap V$ are nonempty. If $\Lambda (n, m) < \nu$, then, by (E2)(d), $\pi_\nu[q_n] \cap \pi_\nu[q_m] = \emptyset$. So suppose $\nu \le \Lambda(n, m)$. By Lemma~\ref{lemma:sameproj}, $\pi_\nu[q_n] = \pi_\nu[q_m]$. By Lemma~\ref{lem:clopen-shadow}, there are  $U', V'$ clopen subsets of $\mathfrak{C}^\nu$ such that $\pi_\nu[q_n \cap U] = \pi_\nu[q_n] \cap U'$ and $\pi_\nu[q_m \cap V] = \pi_\nu[q_m] \cap V'$. Hence, 
\[
\pi_\nu[q_n \cap U] \cap \pi_\nu[q_m \cap V] = \pi_\nu[q_n] \cap U' \cap V' = \pi_\nu[q_n \cap U] \cap V'
\]
and so $W = V'$ is as required.

\smallskip\noindent\textit{(Q4).} Let $q = q_n \cap U \in Q$, $r \in \hat{\mathbb{P}}_{\alpha+1}$ and $\mu \le \theta$ be such that $\pi_\mu[q] \subseteq \pi_\mu[r]$. If $\mu = \theta$, then $q \subseteq r$, and $q' = q$ is as desired. So suppose that $\mu < \theta$. Consider the set
\[
D = \{p \in \hat{\mathbb{P}}_{\alpha+1} : \pi_\mu[p] \subseteq \pi_\mu[r] \text{ or } \pi_\mu[p] \cap \pi_\mu[r] = \emptyset\}.
\] 
The set $D$ is open and dense. Hence, by (E3), there exists $k \ge n$ such that $E(n,s) \in D$ for every $s \in I_k$.  Now, by (E2)(a), we can pick $m \ge k$ large enough that there exists $u \in I_m$ with $E(n, u) \subseteq U$. Fix $n'$ satisfying (E4)(a)--(b) for $n, m, r$, and $\mu$, and let $q' = q_{n'} \cap E(n', t) \in Q$ for some $t \supseteq u$ with $|t| = n'$. As, by hypothesis, $\pi_\mu[q] \subseteq \pi_\mu[r]$, and $E(n, u) \in D$ and $E(n, u) \subseteq U$, we have that $\pi_\mu[E(n, u)] \subseteq \pi_\mu[r]$. By (E2)(b), $\pi_\mu[E(n, t)] \subseteq \pi_\mu[r]$. Hence, by (E4)(b), $E(n', t) \subseteq r$, and, a fortiori, $q' \subseteq r$. Moreover,  by the proof of Lemma~\ref{lemma:sameproj} and (E4)(a),  $\pi_\mu[q'] = \pi_\mu[q_n \cap E(n, t)]\subseteq \pi_\mu[q]$.

\smallskip\noindent\textit{(Q5).} Let $r$, $\varphi$, and $\nu_\varphi$ be as in (Q5). Let $n$ be as in (E5). Then, $q_n \subseteq r$. Let $h$ be the map associated to the fusion $q_n$ as in the proof of Lemma~\ref{lemma:basicfusion}. Then, for every $x,y \in \mathfrak{C}^\theta$,
\[
(\varphi \circ h)(x) = (\varphi \circ h)(y) \Rightarrow x \upharpoonright \nu_\varphi = y \upharpoonright \nu_\varphi \Rightarrow h(x) \upharpoonright \nu_\varphi = h(y) \upharpoonright \nu_\varphi,
\]
where the first implication follows directly from the property of $n$, and the second implication follows from \eqref{eq:fusionproj}. Overall, for every $x',y' \in q_n$, if $\varphi(x') = \varphi(y')$, then $x' \upharpoonright \nu_\varphi = y' \upharpoonright \nu_\varphi$.

\smallskip\noindent\textit{(Q6).} Let $q = q_n \cap U$ and $q' = q_m \cap V$ be elements of $Q$, and let $r_0, r_1, \varphi_0, \varphi_1$ be as in (Q6). Fix $k \ge n,m$ as in (E6). By the property of $k$, $\varphi_0[q_n \cap r_0] \cap \varphi_1[q_m \cap r_1] = \emptyset$, and a fortiori $\varphi_0[q \cap r_0] \cap \varphi_1[q' \cap r_1] = \emptyset$. 
\end{proof}

\subsection{Refinements}
In this subsection, $J$ is a fixed nonempty finite set and $\Gamma: J \times J \rightarrow \theta+1$ is an anti-ultrametric. Given a family $\mathcal{E} = \langle E_a : a \in J\rangle$ of elements of $\hat{\mathbb{P}}_{\alpha+1}$, we say that $\mathcal{E}$ satisfies $(\dagger)$ if:
\begin{equation}\tag{$\dagger$}
\text{for all } a,b\in J,\quad \pi_{\Gamma(a,b)}[E_a] = \pi_{\Gamma(a,b)}[E_b].
\end{equation}
Now, given two families $\mathcal{E} = \langle E_a : a \in J\rangle, \mathcal{E}' = \langle E'_a : a \in J\rangle$ satisfying $(\dagger)$, we say that $\mathcal{E}'$ is a \emph{refinement} of $\mathcal{E}$ if $E'_a \subseteq E_a$ for every $a \in J$.

The following lemma is a variant of \cite[Lemma 3.1.2]{MR2176267}.

\begin{lemma}\label{lemma:refinement}
Let $\mathcal{E} = \langle E_a : a \in J\rangle$ satisfy $(\dagger)$. The following hold:
\begin{enumerate}[label={\upshape (\arabic*)}]
\item Let $b \in J$ and $p \in \hat{\mathbb{P}}_{\alpha+1}$ with $p \subseteq E_b$. For every $a \in J$, let
\[
E'_a \coloneqq E_a \cap \pi_{\Gamma(a,b)}^{-1}(\pi_{\Gamma(a,b)}[p]).
\]
Then $\langle E'_a : a \in J\rangle$ is a refinement of $\mathcal{E}$, and $E'_b = p$.
\item Let $c,d \in J$ be distinct, and let $p_0, p_1 \in \hat{\mathbb{P}}_{\alpha+1}$ be such that $p_0 \subseteq E_c$, $p_1 \subseteq E_d$ and $\pi_{\Gamma(c,d)}[p_0] = \pi_{\Gamma(c,d)}[p_1]$. Then $\mathcal{E}$ has a refinement $\langle E'_a : a \in J\rangle$ such that $E'_c = p_0$ and $E'_d = p_1$.
\item Let $D \subseteq \hat{\mathbb{P}}_{\alpha+1}$ be open dense. Then $\mathcal{E}$ has a refinement all of whose elements belong to $D$.
\end{enumerate}
\end{lemma}
\begin{proof}
$(1)$ For every $a \in J$, let $\mu_a = \Gamma(a, b)$. By $(\dagger)$, $\pi_{\mu_a}[p] \subseteq \pi_{\mu_a}[E_b] = \pi_{\mu_a}[E_a]$. Hence $E'_a \in \hat{\mathbb{P}}_{\alpha+1}$ by (C4), and $\pi_{\mu_a}[E'_a] = \pi_{\mu_a}[p]$. Clearly $E'_b = p$, as $\mu_b = \theta$. To check $(\dagger)$, let $c,d \in J$ and $\nu = \Gamma(c,d)$. If $\nu \le \min\{\mu_c, \mu_d\}$, then $\pi_\nu[E'_c] = \pi_\nu[p] = \pi_\nu[E'_d]$. Otherwise, we may assume that $\mu_c < \nu$ and $\mu_c \le \mu_d$. Since $\Gamma$ is anti-ultrametric, $\mu_c \ge \min\{\nu, \mu_d\}$, and hence $\mu_d = \mu_c$. As $\pi_\nu[E_c] = \pi_\nu[E_d]$ by $(\dagger)$, we conclude that
\begin{align*}
\pi_\nu[E'_c] &= \{y \in \pi_\nu[E_c] : y \upharpoonright \mu_c \in \pi_{\mu_c}[p]\}\\ &= \{y \in \pi_\nu[E_d] : y \upharpoonright \mu_d \in \pi_{\mu_d}[p]\} = \pi_\nu[E'_d].
\end{align*}

$(2)$ Let $\mu = \Gamma(c,d)$. Applying $(1)$ to $c$ and $p_0$, we obtain a refinement $\langle E'_a : a \in J\rangle$ with $E'_c = p_0$ and $E'_d = E_d \cap \pi_\mu^{-1}(\pi_\mu[p_0])$. Since $\pi_\mu[p_0] = \pi_\mu[p_1]$, we have $p_1 \subseteq E'_d$. Hence, we can apply $(1)$ again to $\langle E'_a : a \in J\rangle$, $d$ and $p_1$, and obtain a refinement $\langle E''_a : a \in J\rangle$ such that $E''_d = p_1$ and
\[
E''_c = E'_c \cap \pi_\mu^{-1}(\pi_\mu[p_1]) = p_0 \cap \pi_\mu^{-1}(\pi_\mu[p_1]) = p_0.
\]

$(3)$ Apply $(1)$ to each $a \in J$ in turn, each time with some $p \in D$ included in the current $a$-th element. 
\end{proof}

\begin{lemma}\label{lemma:normal}
Let $k \in \omega$, and let $\mathcal{E} = \langle E_a : a \in J\rangle$ satisfy $(\dagger)$. Then it has a refinement $\langle E'_a : a \in J\rangle$ such that:
\begin{enumerate}[label={\upshape (\arabic*)}]
\item for every $a \in J$ there exists $s \in I_k$ such that $E'_a \subseteq N_s$,
\item for every distinct $a,b \in J$, $\pi_{\Gamma(a,b)+1}[E'_a] \cap \pi_{\Gamma(a,b)+1}[E'_b] = \emptyset$.
\end{enumerate}
\end{lemma}
\begin{proof}
Let $a_0, a_1\in J$ be distinct, and let $\nu = \Gamma(a_0, a_1)$, so that $\nu < \theta$. Pick $x_1 \in E_{a_1}$. By $(\dagger)$, there is $x \in E_{a_0}$ with $x \upharpoonright \nu = x_1 \upharpoonright \nu$, and then, by ($\ast$) (see Section~\ref{sec:geometric}), there is $x_0 \in E_{a_0}$ such that $x_0 \upharpoonright \nu = x_1 \upharpoonright \nu$ and $x_0(\nu) \neq x_1(\nu)$. Fix $j \in \omega$ with $x_0(\nu)(j) \neq x_1(\nu)(j)$, and let $U_i = N_{\{((\nu, j), x_i(\nu)(j))\}}$ for $i = 0,1$, so that $x_i \in U_i$ and $\pi_{\nu+1}[U_0] \cap \pi_{\nu+1}[U_1] = \emptyset$. 

By Lemma~\ref{lem:clopen-shadow} there are $V_0, V_1$ clopen subsets of $\mathfrak{C}^\nu$ such that $\pi_\nu[E_{a_i} \cap U_i] = \pi_\nu[E_{a_i}] \cap V_i$. Pick a basic clopen $W \subseteq V_0 \cap V_1$ such that $x_0 \upharpoonright \nu \in W$. Let $p_i = E_{a_i} \cap U_i \cap \pi_\nu^{-1}(W)$. Then, by (C5), $p_0,p_1$ belong to $\hat{\mathbb{P}}_{\alpha+1}$. Moreover,
\[
\pi_\nu[p_0] = \pi_\nu[E_{a_0}] \cap W = \pi_\nu[E_{a_1}] \cap W = \pi_\nu[p_1].
\]
Hence, by Lemma~\ref{lemma:refinement}(2), $\mathcal{E}$ has a refinement $\langle E'_a : a \in J\rangle$ such that $E'_{a_0} = p_0$ and $E'_{a_1} = p_1$. In particular, $\pi_{\nu+1}[E'_{a_0}] \cap \pi_{\nu+1}[E'_{a_1}] = \emptyset$. By iteratively applying this refinement for every distinct pair in $J$ we construct a refinement satisfying (2). 

Finally, the set of all $p \in \hat{\mathbb{P}}_{\alpha+1}$ such that $p \subseteq N_t$ for some $t \in I_k$ is open, and it is dense by (C5). So, by Lemma~\ref{lemma:refinement}(3), we obtain a further refinement satisfying (1).
\end{proof}

\subsection{The construction}
Now we construct $\vec{E}$ and $\Lambda$ satisfying (E1)--(E6). We first encode all instances of clauses (E3)--(E6) via finite tuples. Let $\mathcal{R}$ be the set consisting of: 
\begin{enumerate}[label={(R\arabic*)}]
\item all $D \in \mathsf{L}_{\delta_\alpha}[A]$ that are open dense subsets of $\hat{\mathbb{P}}_{\alpha+1}$ (clause (E3));
\item all tuples $(n, \mu, r)$ where $n\in\omega$, $\mu < \theta$ and $r \in \hat{\mathbb{P}}_{\alpha+1}$ (clause (E4));
\item all pairs $(r, \varphi)$ where $r \in \hat{\mathbb{P}}_{\alpha+1}$ and $\varphi \in \mathsf{L}_{\delta_\alpha}[A]$ is a continuous map from $\mathfrak{C}^\theta$  to $\mathfrak{C}$ (clause (E5));
\item all tuples $(r_0, r_1, \varphi_0, \varphi_1)$ satisfying (Q6)(i)--(iii) (clause (E6)).
\end{enumerate}

Since $\mathsf{L}_{\delta_\alpha}[A]$ is countable, so is $\mathcal{R}$, and hence we can fix an enumeration $\langle R_k : k \in \omega\rangle$ of $\mathcal{R}$ such that every entry appears infinitely often and if $R_k = (n, \mu, r)$, then $n \le k$. The sequence $\langle R_k : k \in \omega\rangle$ will be our bookkeeping device that allows us to deal with every instance of (E3)--(E6).

By induction on $k\in\omega$, we define a sequence $\mathcal{E}_k = \langle E(n, s) : n \le k, s \in I_k\rangle$ and the restriction $\Lambda \upharpoonright ((k+1) \times (k+1)): (k+1) \times (k+1) \rightarrow \theta+1$. For every $a,b\in \omega \times I$ with $a = (n, s), b = (m, t)$, and $|s| = |t|$, let $\Delta_\star(a,b) = \min(\Delta(s,t), \Lambda(n,m))$.

We construct the sequence and the map so that $\vec{E} = \bigcup_k \mathcal{E}_k$ and $\Lambda = \bigcup_k (\Lambda \upharpoonright (k \times k))$ satisfy (E1)--(E6).

For $k = 0$, we let $\Lambda(0,0) = \theta$ and $E(0, \emptyset) = \mathfrak{C}^\theta$. Now suppose that $\mathcal{E}_k$ and $\Lambda \upharpoonright ((k+1) \times (k+1))$ are defined. Our induction hypotheses are that $\Lambda \upharpoonright ((k+1) \times (k+1))$ is an anti-ultrametric and that $\mathcal{E}_k$ satisfies $(\dagger)$ with respect to $\Delta_\star$. 

 First, for every $s \in I_{k+1}$ and $n \le k$, let $E(n,s) = E(n, s \upharpoonright k)$. To define $E(k+1, s)$ and $\Lambda(m, k+1)$ for $m \le k$, we distinguish two cases:
\begin{description}
\item[Case 1] $R_k = (n, \mu, r)$ and, for every $s \in I_{k+1}$, $\pi_\mu[E(n, s)]$ is either included in or disjoint from $\pi_\mu[r]$. We let for every $s \in I_{k+1}$
\[
E(k+1, s) = \begin{cases}
r \cap \pi_\mu^{-1}(\pi_\mu[E(n, s)]) &\text{ if } \pi_\mu[E(n, s)] \subseteq \pi_\mu[r]\\ E(n, s) &\text{ otherwise}.
\end{cases}
\]
Moreover, we let  $\Lambda(k+1, k+1) = \theta$ and  $\Lambda(m, k+1) = \min(\mu, \Lambda(m, n))$ for every  $m \le k$.
\item[Case 2] otherwise. We let $E(k+1, s) = \mathfrak{C}^\theta$ for every $s \in I_{k+1}$, $\Lambda(k+1, k+1) = \theta$, and $\Lambda(m, k+1) = 0$ for every $m \le k$.
\end{description}
Let $\tilde{\mathcal{E}}_{k+1} = \langle E(n, s) : n \le k+1, s \in I_{k+1}\rangle$. 
\begin{claim*}
$\Lambda \upharpoonright ((k+2) \times (k+2))$ is an anti-ultrametric.
\end{claim*}
\begin{proof}
If Case 2 holds, then the claim is trivial. So let us assume that Case 1 holds. Then, for every $m,m' \le k$, we have
\begin{align*}
\Lambda(m, m') &\ge \min\{\Lambda(m, n), \Lambda(m', n)\}\\ &\ge \min\{\mu, \Lambda(m, n), \Lambda(m', n)\} \\&= \min\{\Lambda(k+1, m), \Lambda(k+1, m')\},
\end{align*}
where the first inequality follows from $\Lambda \upharpoonright ((k+1) \times (k+1))$ being an anti-ultrametric by the induction hypothesis, and the equality follows from the definition of $\Lambda \upharpoonright ((k+2) \times (k+2))$.
\end{proof}

\begin{claim*}
$\tilde{\mathcal{E}}_{k+1}$ satisfies $(\dagger)$ with respect to $\Delta_\star$.
\end{claim*}
\begin{proof}
Pick $a,b \in (k+2) \times I_{k+1}$ towards showing $\pi_{\Delta_\star(a,b)}[E(a)] = \pi_{\Delta_\star(a,b)}[E(b)]$. First suppose that $a,b \in (k+1) \times I_{k+1}$. Let $m,l,s,t$ be such that $a = (m,s)$ and $b = (l, t)$. By definition, $E(a) = E(m, s \upharpoonright k)$ and $E(b) = E(l, t \upharpoonright k)$. By induction hypothesis, 
\[
\pi_{\min(\Lambda(m,l), \Delta(s \upharpoonright k, t \upharpoonright k))}[E(m, s \upharpoonright k)] = \pi_{\min(\Lambda(m,l), \Delta(s \upharpoonright k, t \upharpoonright k))}[E(l, t \upharpoonright k)].
\]
Since $\Delta(s, t) \le \Delta(s \upharpoonright k, t \upharpoonright k)$, we conclude that $\pi_{\Delta_\star(a,b)}[E(a)] = \pi_{\Delta_\star(a,b)}[E(b)]$ as we wanted to show. 

Now assume that at least one of $a$ or $b$ does not belong to $(k+1) \times I_{k+1}$. If Case 2 of the definition of $\tilde{\mathcal{E}}_{k+1}$ holds, then our claim holds trivially. So suppose that Case 1 holds. Let $\nu = \Delta_\star(a,b)$. First suppose that $a = (k+1, s)$ and $b = (m, t)$ with $m \le k$. Then $\nu = \min (\mu, \Delta(s,t), \Lambda(m, n))$. We have
\[
\pi_\nu[E(a)] = \pi_\nu[E(n, s)] = \pi_\nu[E(b)],
\]
where the first equality follows from the definition of $E(a)$ and from $\nu \le \mu$, while the second equality follows from $\nu \le \Delta_\star((n, s), b)$ and the first paragraph of the proof. So this case is settled. 

Finally, suppose that $a = (k+1, s)$ and $b = (k+1, t)$. Then, $\nu = \Delta_\star(a,b) = \Delta(s,t)$. If $\nu \le \mu$, then we directly have \[
\pi_\nu[E(a)] = \pi_\nu[E(n, s)] = \pi_\nu[E(n, t)] = \pi_\nu[E(b)].
\]
So suppose $\nu > \mu$. Since $\pi_\nu[E(n,s)] = \pi_\nu[E(n, t)]$ by the first paragraph of the proof, either both $\pi_\mu[E(n, s)]$ and $\pi_\mu[E(n, t)]$ are included in $\pi_\mu[r]$ or they are both disjoint from $\pi_\mu[r]$---this is where we use the second hypothesis of Case 1.  In the latter case, $E(a) = E(n, s)$ and $E(b) = E(n, t)$, so the claim follows directly. In the former case we have
\begin{align*}
\pi_\nu[E(a)] &= \{y \in \pi_\nu[r] : y \upharpoonright \mu \in \pi_\mu[E(n, s)]\}\\ &= \{y \in \pi_\nu[r] : y \upharpoonright \mu \in \pi_\mu[E(n, t)]\} = \pi_\nu[E(b)].\qedhere
\end{align*}
\end{proof}

Apply a first refinement to $\tilde{\mathcal{E}}_{k+1}$ as given by Lemma~\ref{lemma:normal}, so as to ensure that $\vec{E}$ satisfies (E2)(a) and (E2)(d) for elements of $I_{k+1}$. We now refine $\tilde{\mathcal{E}}_{k+1}$ again so as to take care of $R_k$ in case $R_k$ is not as in (R2), since this case has already been dealt with in the definition of $\tilde{\mathcal{E}}_{k+1}$.

\smallskip\noindent\textit{Case $R_k = D$.} By Lemma~\ref{lemma:refinement}(3), we refine $\tilde{\mathcal{E}}_{k+1}$ so that each of its elements is included in an element of $D$.

\smallskip\noindent\textit{Case $R_k = (r, \varphi)$.} Fix $n \le k+1$ such that $E(n, s) \subseteq r$ for every $s \in I_{k+1}$ (if it exists). Let $\nu_\varphi$ be the least ordinal $\nu \le \theta$ for which there is $r' \in \hat{\mathbb{P}}_{\alpha+1}$ with $r' \subseteq r$ such that $\varphi(x) = \varphi(y)$ for all $x, y \in r'$ with $\pi_\nu(x) = \pi_\nu(y)$. Pick $s,t \in I_{k+1}$ with $\mu = \Delta(s, t) < \nu_\varphi$. We claim that there are $x_0 \in E(n, s)$ and $x_1 \in E(n, t)$ such that $\pi_\mu(x_0) = \pi_\mu(x_1)$ and $\varphi(x_0) \neq \varphi(x_1)$. Otherwise, given $x, x' \in E(n, s)$ with $\pi_\mu(x) = \pi_\mu(x')$, we could pick, by $(\dagger)$, some $y \in E(n, t)$ with $\pi_\mu(y) = \pi_\mu(x)$, and we would get $\varphi(x) = \varphi(y) = \varphi(x')$; as $E(n, s) \subseteq r$, this would contradict the minimality of $\nu_\varphi$. So, arguing as in the proof of Lemma~\ref{lemma:normal}, we can refine $\tilde{\mathcal{E}}_{k+1}$ so that $\varphi[E(n, s)] \cap \varphi[E(n, t)] = \emptyset$. Doing this for all such $n$, $s$ and $t$, one after the other, we obtain that $\varphi[E(n, s)] \cap \varphi[E(n, t)] = \emptyset$ whenever $n \le k+1$ and $E(n, u) \subseteq r$ for every $u \in I_{k+1}$ and $\Delta(s,t) < \nu_\varphi$.

\smallskip\noindent\textit{Case $R_k = (r_0, r_1, \varphi_0, \varphi_1)$.} Fix $I \subseteq \theta$ as in (Q6)(ii). For $j = 0,1$, the set of all $p \in \hat{\mathbb{P}}_{\alpha+1}$ such that either $p \subseteq r_j$ or $p \cap r_j = \emptyset$ is open, and it is dense by (C5). So, by Lemma~\ref{lemma:refinement}(3), we may assume that every element of $\tilde{\mathcal{E}}_{k+1}$ is either included in or disjoint from $r_0$, and either included in or disjoint from $r_1$. Now fix $n,m \le k+1$ and $s,t \in I_{k+1}$  such that $E(n,s) \subseteq r_0$ and $E(m, t) \subseteq r_1$ (if they exist), and let $\mu = \Delta_\star(a,b)$, where $a = (n, s)$ and $b = (m,t)$. Note that $\pi_\mu[E(a)] = \pi_\mu[E(b)]$ by $(\dagger)$.

We claim that there are $x_0 \in E(a)$ and $x_1 \in E(b)$ such that $\pi_\mu(x_0) = \pi_\mu(x_1)$ and $\varphi_0(x_0) \neq \varphi_1(x_1)$. Suppose otherwise towards a contradiction. If $y, y' \in E(b)$ and $\pi_\mu(y) = \pi_\mu(y')$, then, picking $x \in E(a)$ with $\pi_\mu(x) = \pi_\mu(y)$, we get $\varphi_1(y) = \varphi_0(x) = \varphi_1(y')$, and hence $\pi_{I}(y) = \pi_{I}(y')$, as $E(b) \subseteq r_1$. Thus,
\[
\forall y,y' \in E(b) \ (\pi_\mu(y) = \pi_\mu(y') \Longrightarrow \pi_{I}(y) = \pi_I(y')).
\]
From this and ($\ast$), it quickly follows that $I \subseteq \mu$. Now, for every $x \in E(a)$, by picking $y \in E(b)$ with $\pi_\mu(y) = \pi_\mu(x)$, we get
\[
\varphi_1(x) = \varphi_1(y) = \varphi_0(x).
\]
The first equality follows from $\pi_{I}(x) = \pi_{I}(y)$, which holds since $I \subseteq \mu$, and from $x \in r_1$, which holds because $x \in E(a) \subseteq r_0 \subseteq r_1$; the second equality holds by our assumption. Thus, we have obtained $\varphi_0 \upharpoonright E(a) = \varphi_1 \upharpoonright E(a)$, which contradicts (Q6)(iii), as $E(a) \subseteq r_0$. This proves the claim.

By the claim and arguing as in the proof of Lemma~\ref{lemma:normal} there are $p_0, p_1 \in \hat{\mathbb{P}}_{\alpha+1}$ such that $p_0 \subseteq E(a)$, $p_1 \subseteq E(b)$, $\pi_\mu[p_0] = \pi_\mu[p_1]$ and $\varphi_0[p_0] \cap \varphi_1[p_1] = \emptyset$. If $a \neq b$, we refine $\tilde{\mathcal{E}}_{k+1}$ by Lemma~\ref{lemma:refinement}(2), so that its $a$-th and $b$-th elements become $p_0$ and $p_1$, respectively. If $a = b$, then $\mu = \theta$, so that $p_0 = p_1$, and we refine the family by Lemma~\ref{lemma:refinement}(1), so that its $a$-th element becomes $p_0$. Doing this for all such pairs $(a,b)$, one after the other, we obtain that $\varphi_0[E(a) \cap r_0] \cap \varphi_1[E(b) \cap r_1] = \emptyset$ for all $a,b \in (k+2) \times I_{k+1}$.

Let $\mathcal{E}_{k+1}$ be the resulting refinement of $\tilde{\mathcal{E}}_{k+1}$. 
This finishes the construction. Proving that the constructed $\vec{E}$ and $\Lambda$ satisfy (E1)--(E6) is straightforward, given our construction above. Together with Lemma~\ref{lemma:Q-construction}, this completes the proof of Proposition~\ref{prop:Q}.

\printbibliography

\end{document}